%% file: 00-main.tex
\documentclass[11pt,a4paper]{article}

\input{01-preamble.tex}
\input{02-theoremstyles.tex}
\input{03-macros.tex}
\input{10-title.tex}

\begin{document}

\maketitle

\input{11-abstract.tex}
\input{12-contents.tex}
\input{14-introduction.tex}
\input{13-acknowledgements.tex}
\input{21-complex-analysis.tex}
\input{22-generalised-trigonometric-functions.tex}
\input{23-model-family.tex}
\input{31-analytic-continuation.tex}
\input{32-candidate-singularities.tex}
\input{33-lower-bounds.tex}
\input{34-boundary-convergence-and-endpoint-expansions.tex}
\input{35-taylor-radii-at-positive-centres.tex}
\input{40-trigonometric-and-hyperbolic-functions.tex}

\ifradiusbibliographyentries
    \phantomsection
    \printbibliography[heading=bibintoc]
\fi

\end{document}

%% file: 01-preamble.tex
\usepackage[british]{babel}

\usepackage[T1]{fontenc}

\usepackage[utf8]{inputenc}

\usepackage{csquotes}

\usepackage[backend=biber, maxbibnames=10, maxcitenames=4, maxalphanames=4, bibencoding=utf8, safeinputenc, style=alphabetic, isbn=false, url=false, doi=true, giveninits=true]{biblatex}
\DeclareSourcemap{
    \maps[datatype=bibtex]{
        \map{
            \step[fieldsource=title, match=\regexp{\\Bbb\b}, replace=\regexp{\\mathbb}]
        }
        \map[overwrite]{
            \step[fieldsource=entrykey, match=\regexp{^borza-normal-forms$}, final]
            \step[fieldset=year, fieldvalue={2025}]
            \step[fieldset=isbn, fieldvalue={978-1-4704-7301-3}]
        }
        \map[overwrite]{
            \step[fieldsource=entrykey, match=\regexp{^ConradFlajolet2006$}, final]
            \step[fieldset=year, fieldvalue={2006}]
        }
    }
}

\newif\ifradiusbibliographyentries
\AtDataInput{\global\radiusbibliographyentriestrue}
\renewbibmacro{in:}{}
\renewbibmacro*{doi+eprint+url}{%
	\printfield{doi}%
	\newunit\newblock%
	\iftoggle{bbx:eprint}{%
		\usebibmacro{eprint}%
	}{}%
	\newunit\newblock%
	\iffieldundef{doi}{%
		\usebibmacro{url+urldate}}%
	{}%
}
\AtEveryBibitem{\clearfield{month}}
\AtEveryBibitem{\clearfield{note}}

\usepackage{setspace}

\usepackage{lmodern}

\usepackage[indentafter]{titlesec}
\titleformat{name=\section}{}{\thesection.}{0.8em}{\centering\scshape}
\titleformat{name=\subsection}[runin]{}{\thesubsection.}{0.5em}{\bfseries}[.]
\titleformat{name=\subsubsection}[runin]{}{\thesubsubsection.}{0.5em}{\itshape}[.]
\titleformat{name=\paragraph,numberless}[runin]{}{}{0em}{}[.]
\titlespacing{\paragraph}{0em}{0em}{0.5em}
\titleformat{name=\subparagraph,numberless}[runin]{}{}{0em}{}[.]
\titlespacing{\subparagraph}{0em}{0em}{0.5em}

\usepackage{xurl}
\usepackage{mathtools}

\usepackage{amssymb}

\usepackage{amsthm}

\usepackage{enumitem}
\setlist[enumerate]{noitemsep, partopsep=0pt, topsep=0pt, parsep=0pt, itemsep=0pt}
\setlist[itemize]{noitemsep, partopsep=0pt, topsep=0pt, parsep=0pt, itemsep=0pt}

\usepackage[stretch=10]{microtype}

\usepackage[affil-it, noblocks]{authblk}

\usepackage[dvipsnames]{xcolor}
\usepackage[normalem]{ulem}

\usepackage[draft=false]{hyperref}
\hypersetup{
	colorlinks = true,
	urlcolor   = blue,
	linkcolor  = blue,
	citecolor  = ForestGreen
}
\newcommand{\linkunderline}[1]{%
	{\renewcommand{\ULthickness}{0.35pt}\ULdepth=1.6pt\relax\uline{#1}}}
\let\templatehref\href
\renewcommand{\href}[2]{\templatehref{#1}{\linkunderline{#2}}}
\ExplSyntaxOn
\NewDocumentCommand{\bibbreakablehref}{mm}{%
	\begingroup
	\ttfamily
	\tl_map_inline:nn {#2} {%
		\templatehref{#1}{\linkunderline{##1}}%
		\penalty\UrlBreakPenalty
	}%
	\endgroup
}
\ExplSyntaxOff
\DeclareFieldFormat{doi}{%
	\mkbibacro{DOI}\addcolon\space
	\bibbreakablehref{https://doi.org/#1}{#1}}
\DeclareFieldFormat{url}{%
	\mkbibacro{URL}\addcolon\space
	\bibbreakablehref{#1}{#1}}
\makeatletter
\DeclareFieldFormat{eprint:arxiv}{%
	arXiv\addcolon\space
	\ifhyperref
	{\bibbreakablehref{https://arxiv.org/\abx@arxivpath/#1}{#1}%
		\iffieldundef{eprintclass}
		{}
		{\templatehref{https://arxiv.org/\abx@arxivpath/#1}{\linkunderline{\texttt{ }}}%
			\penalty\UrlBreakPenalty
			\templatehref{https://arxiv.org/\abx@arxivpath/#1}{\linkunderline{\texttt{\mkbibbrackets{\thefield{eprintclass}}}}}}}
	{\texttt{#1}%
		\iffieldundef{eprintclass}
		{}
		{\addspace\texttt{\mkbibbrackets{\thefield{eprintclass}}}}}}
\DeclareFieldAlias{eprint:arXiv}{eprint:arxiv}
\makeatother
\renewbibmacro*{cite}{%
	\printtext[bibhyperref]{%
		\linkunderline{%
			\textbf{%
				\printfield{labelprefix}%
				\printfield{labelalpha}%
				\printfield{extraalpha}%
				\ifbool{bbx:subentry}
				{\printfield{entrysetcount}}
				{}}}}}

\usepackage{aliascnt}
\usepackage[nameinlink,noabbrev,capitalize]{cleveref}
\crefname{equation}{}{}
\crefname{condition}{condition}{conditions}
\Crefname{condition}{Condition}{Conditions}

\usepackage[plain]{fullpage}

\usepackage{tocloft}

\usepackage{titlefoot}

\usepackage{colortbl}
\usepackage{tabularray}
\usepackage{placeins}
\SetTblrInner{
    stretch=0, rowsep=3.5pt, hlines,
    cells={valign=m, mode=text, cmd={\raisebox{\dimexpr(\depth-\height)/2\relax}}},
    row{1}={bg=black!6,font=\bfseries\boldmath}
}

%% file: 02-theoremstyles.tex
\theoremstyle{plain}
\newtheorem{theorem}{Theorem}[section]

\newaliascnt{proposition}{theorem}
\newtheorem{proposition}[proposition]{Proposition}
\aliascntresetthe{proposition}
\crefname{proposition}{Proposition}{Propositions}
\Crefname{proposition}{Proposition}{Propositions}

\newaliascnt{corollary}{theorem}
\newtheorem{corollary}[corollary]{Corollary}
\aliascntresetthe{corollary}
\crefname{corollary}{Corollary}{Corollaries}
\Crefname{corollary}{Corollary}{Corollaries}

\newaliascnt{lemma}{theorem}
\newtheorem{lemma}[lemma]{Lemma}
\aliascntresetthe{lemma}
\crefname{lemma}{Lemma}{Lemmas}
\Crefname{lemma}{Lemma}{Lemmas}

\theoremstyle{definition}
\newaliascnt{definition}{theorem}
\newtheorem{definition}[definition]{Definition}
\aliascntresetthe{definition}
\crefname{definition}{Definition}{Definitions}
\Crefname{definition}{Definition}{Definitions}

\theoremstyle{remark}

\newaliascnt{remark}{theorem}
\newtheorem{remark}[remark]{Remark}
\aliascntresetthe{remark}
\crefname{remark}{Remark}{Remarks}
\Crefname{remark}{Remark}{Remarks}

\crefname{theorem}{Theorem}{Theorems}
\Crefname{theorem}{Theorem}{Theorems}

%% file: 03-macros.tex
\renewcommand{\exp}{\mathrm{exp}}

\let\originalleft\left
\let\originalright\right
\renewcommand{\left}{\mathopen{}\mathclose\bgroup\originalleft}
\renewcommand{\right}{\aftergroup\egroup\originalright}

%% file: 10-title.tex
\title{Radii of convergence of generalised trigonometric and hyperbolic functions}

\author{Samu\"el Borza}

\date{}

\makeatletter
\def\@maketitle{%
  \newpage
  {\centering
    {\large\bfseries\MakeUppercase{\@title}\par}%
    \vskip 1.5em%
      {\large
        \lineskip .5em%
        \begin{tabular}[t]{c}%
          \@author
        \end{tabular}\par}%
    \ifx\@date\@empty\else
      \vskip 1em%
        {\large \@date}%
    \fi
    \par}%
  \vskip 1.5em%
}

\let\template@maketitle\maketitle
\renewcommand{\maketitle}{%
  \begingroup
  \template@maketitle
  \long\def\@makefntext##1{%
    \parindent 0pt%
    \noindent ##1%
  }%
  \footnotetext[0]{Date: 9 December 2026.}%
  \footnotetext[0]{Faculty of Mathematics, University of Vienna, Oskar-Morgenstern-Platz 1, 1090 Vienna, Austria}%
  \footnotetext[0]{\textit{E-mail}: %
    \href{mailto:samuel.borza@univie.ac.at}{\nolinkurl{samuel.borza@univie.ac.at}}}%
  \endgroup
}
\makeatother

%% file: 11-abstract.tex
\providecommand{\keywords}[1]
{
    \par\noindent\textbf{\textit{Keywords---}} #1\par
}

\providecommand{\msc}[1]
{
    \noindent\textbf{\textit{MSC (2020)---}} #1\par
}

\begin{abstract}
    For all real \(p\ne0\) and \(q>0\), we determine the radii of convergence of the generalised \((p,q)\)-trigonometric and hyperbolic functions at every real centre of expansion.
    We do so by studying a single four-parameter family that contains them all.
    When the expansion centred at the origin has finite radius, we give criteria for absolute convergence, conditional convergence or divergence at each point of the circle of convergence.
    We review the results obtained in the literature for particular values of \(p\) and \(q\) and show how our formulas recover and extend them.
    We also settle several conjectures and give counterexamples to others.
    For example, when \(q=p\), we disprove the conjecture that the radius of convergence of \(\sin_p\) equals \(\pi_p/2\) for every \(p>1\).
    We answer the question of convergence of the series for \(\sin_p\) at \(\pi_p/2\) by showing that the expansion centred at the origin converges absolutely there for \(p\geq6/5\) and diverges for \(1<p<6/5\).
\end{abstract}

\keywords{Generalised trigonometric and hyperbolic functions, radius of convergence, analytic continuation, inverse incomplete beta function}

\msc{33B10, 30B10, 30B30, 30B40}

%% file: 12-contents.tex
\setcounter{tocdepth}{2}
{\renewcommand{\contentsname}{\large Contents}%
  \small
  \tableofcontents
}

%% file: 14-introduction.tex
\section{Introduction}

For real \(p\ne0\) and \(q>0\), the generalised sine \(\sin_{p,q}\) is defined as the inverse of the strictly increasing function \(F_{p,q}\colon [0,1) \to \mathbb{R}\) given by
\begin{equation}\label{eq:intro-defining-integral}
    F_{p,q}(y)
    \coloneqq \int_0^y (1-t^q)^{-1/p}\,dt
    = \frac{1}{q}B_{y^q}\left(\frac{1}{q},1-\frac{1}{p}\right),
\end{equation}
where \(B_z(a,b)\) denotes the incomplete beta function. For \(p=q=2\), the integral is \(\arcsin(y)\), so \(\sin_{2,2}\) is the ordinary sine. The role of \(\pi\) is played by the constant \(\pi_{p,q}\), defined by
\begin{equation}\label{eq:intro-generalised-pi}
    \pi_{p,q}\coloneqq 2\lim_{y\uparrow1}F_{p,q}(y)
    =
    \begin{cases}
        \displaystyle\frac{2}{q}B\left(\frac{1}{q},1-\frac{1}{p}\right), & p<0 \text{ or } p>1, \\
        +\infty,                                                         & 0<p\leq1,
    \end{cases}
\end{equation}
where \(B\) denotes the complete beta function. When \(\pi_{p,q}\) is finite, \(\sin_{p,q}\) extends to a \(2\pi_{p,q}\)-periodic function on \(\mathbb R\) by symmetry. The \((p,q)\)-trigonometric functions (\(\tan_{p,q}\), \(\cot_{p,q}\), etc.) are obtained in the usual way from \(\sin_{p,q}\) and its derivative \(\cos_{p,q}\). The \((p,q)\)-hyperbolic functions arise from the same construction with \(1+t^q\) instead of \(1-t^q\) in \cref{eq:intro-defining-integral}.
When \(q=p\), we write the common subscript only once, as in \(\sin_p=\sin_{p,p}\) and \(\pi_p=\pi_{p,p}\).

These functions have a long history. For \((p,q)=(2,4)\), the integral $F_{2,4}$ appears in the work of Fagnano and Euler on lemniscate arcs~\cite{fagnano1718,euler1761}. In 1796, Gauss recorded the first terms of the power series of \(\sin_{2,n}\)~\cite{gauss-diary1901}.
These functions reappeared in various forms in the nineteenth century~\cite{dillner1873,lundberg1879,gunther1881}, and later in work on integral inequalities~\cite{levin1938,schmidt1940} and on generalisations of the circular functions~\cite{grammel1948,shelupsky1959,kaufman1960}.
For modern treatments of the diagonal family \(\sin_p\), see~\cite{elbert1981,del-pino-elgueta-manasevich1989,lindqvist1995}, and for the two-parameter family \(\sin_{p,q}\), see~\cite{otani1984,drabek-manasevich1999}.
Research on these functions remains active, with work on inequalities~\cite{bhayo-vuorinen2012,klen-vuorinen-zhang2014,wang-et-al2020}, the \(p\)-Laplacian~\cite{takeuchi2012}, generalised elliptic integrals~\cite{takeuchi-elliptic2016}, and duality between the trigonometric and hyperbolic functions~\cite{miyakawa-takeuchi2021}.
Applications include bases of \(L^r(0,1)\)~\cite{binding-et-al2006,edmunds2012,boulton-lord2015}, Sobolev embeddings~\cite{edmunds-lang2012,boulton-lang2023}, and sharp \(p\)-spectral gap estimates~\cite{valtorta2012,cavalletti-mondino2017}.

Generalised trigonometric functions also appear in the study of non-holonomic structures. In sub-Riemannian geometry, they describe the geodesics of various Grushin spaces~\cite{calin-chang2005,chang-li2012,chang-li2014,sachkov-sachkova2025,borza2022,borza-normal-forms,albert-borza-gordina,albert-borza2026}. For certain parameters, these functions have been identified as a particular case of the trigonometry associated with a planar convex body and its polar~\cite{berestovskii1994,lok,lok2}. This construction is used to parametrise sub-Finsler and Finsler geodesics~\cite{ardentov-lokutsievskiy-sachkov2021,berestovskii-zubareva-engel,berestovskii-zubareva-cartan,magnabosco-rossi2026}, including those on the Heisenberg groups~\cite{bmrt-measure-contraction,bmrt-curvature-exponent,borza-tashiro}, and isoperimetric curves~\cite{myrikova2023}. In sub-Lorentzian geometry, it is the generalised hyperbolic functions that arise naturally~\cite{ladeishchikov-lokutsievskiy-prilepin2025, petukhov-sachkov2026}.

For \(p>0\), Peetre~\cite[\S\S~4, 6]{peetre1994} obtained a convergent expansion of \(\sinh_p(x)/x\) in powers of \(x^p\) for sufficiently small \(x>0\). For \(p,q>1\), Paredes and Uchiyama~\cite[Theorem~1.1]{paredes-uchiyama} showed that \(\sin_{p,q}(x)/x\) has a convergent expansion in powers of \(\lvert x\rvert^q\) near \(0\). In our normalisation,
\begin{equation}\label{eq:intro-sine-expansion}
    \sin_{p,q}(x)
    = x-\frac{x\lvert x\rvert^q}{p(q+1)}
    +\frac{3q+1-p(q+1)}{2p^2(q+1)(2q+1)}x\lvert x\rvert^{2q}+\cdots.
\end{equation}
The other $(p,q)$-functions have expansions analogous to \cref{eq:intro-sine-expansion}. The \emph{radius of convergence} of a \((p,q)\)-trigonometric or hyperbolic function at the origin is the supremum of the numbers \(r>0\) for which its series at 0 converges absolutely whenever \(0<\lvert x\rvert<r\).

In this work, we determine the radii of convergence of all the \((p,q)\)-trigonometric and hyperbolic functions. For \(a\in\mathbb R\) and \(b>0\), put \(a^*=1+b-a\) and define
\begin{equation}\label{eq:intro-candidate-distances}
    A_{a,b}\coloneqq\frac12\pi_{1/a,\,1/b}, \qquad
    L_{a,b}\coloneqq\frac{4\pi a a^*}{(1+b)\,\pi_{-1/a^*,\,1/a}}\quad (0<a<1+b).
\end{equation}
At \(a=0\) the first formula is understood by continuity, with \(\pi_{\infty,1/b}=2\) and hence \(A_{0,b}=1\). For \(a\geq1\), \cref{eq:intro-generalised-pi} gives \(A_{a,b}=+\infty\).

\begin{theorem}\label{thm:named-radii}\label{cor:named-radii}\label{subsec:exact-radii}
    Let \(p\in\mathbb R\setminus\{0\}\) and \(q>0\), and set \(a=1/p\), \(b=1/q\) and \(a^*=1+b-a\). For each function in \cref{tab:named-radii}, the radius of convergence is the minimum of at most three quantities, \(A_{a,b}\), \(A_{a^*,b}\) and \(L_{a,b}\).
    Include a quantity precisely when the conditions in its column heading and in the row for the function both hold. An entry marked \textup{always} means that the column condition alone suffices.
    If none of the three is included, the radius of convergence is \(+\infty\) and the series converges absolutely.
    For each \((a,b)\), \cref{tab:radius-candidate-order} lists in increasing order the candidates whose column conditions in \cref{tab:named-radii} hold.
\end{theorem}

\begin{table}[!htbp]
    \centering
    \begin{tblr}{
            colspec={|c|c|c|c|c|},
            row{2}={bg=black!6,font=\bfseries\boldmath},
        }
        \SetCell[r=2]{c,m} Trigonometric & \SetCell[r=2]{c,m} Hyperbolic     & \(A_{a,b}\)          & \(A_{a^*,b}\)                       & \(L_{a,b}\)                       \\
                                         &                                   & \(a<1\)              & \(a>b\)                             & \(\tfrac12\leq a\leq b+\tfrac12\) \\
        \(\sin_{p,q}(x)/x\)              & \(\sinh_{p,q}(x)/x\)              & \(m\notin\mathbb N\) & always                              & \(q\notin\mathbb N\)              \\
        \(\cos_{p,q}(x)\)                & \(\cosh_{p,q}(x)\)                & \(m\notin\mathbb N\) & always                              & \(q\notin\mathbb N\)              \\
        \(\tan_{p,q}(x)/x\)              & \(\tanh_{p,q}(x)/x\)              & always               & \(\beta\notin\mathbb N\)            & \(q\notin\mathbb N\)              \\
        \(x\cot_{p,q}(x)\)               & \(x\coth_{p,q}(x)\)               & \(m\notin\mathbb N\) & always                              & always                            \\
        \(\sec_{p,q}(x)\)                & \(\operatorname{sech}_{p,q}(x)\)  & always               & \((\alpha,\beta)\notin\mathbb N^2\) & \(q\notin\mathbb N\)              \\
        \(x\csc_{p,q}(x)\)               & \(x\operatorname{csch}_{p,q}(x)\) & \(m\notin\mathbb N\) & \((\alpha,\beta)\notin\mathbb N^2\) & always                            \\
    \end{tblr}
    \caption{Radii of convergence of the generalised trigonometric and hyperbolic functions.
        For \(a<1\) we put \(m\coloneqq 1/(1-a)\), and for \(a>b\) we put \(\beta\coloneqq 1/(a-b)\) and \(\alpha\coloneqq b/(a-b)\).
        In each row, take the least value for which both the column and row conditions hold. An entry marked \emph{always} means that the column condition alone suffices.}
    \label{tab:named-radii}
    \par\addvspace{\floatsep}

    \begin{tblr}{colspec={|c|c|c|}}
        Range of \(a\)       & Range of \(b\)                  & Order of the candidates               \\
        \SetCell[r=2]{} \(a<\tfrac12\)
                             & \(b<a\)                         & \(A_{a,b}\leq A_{a^*,b}\)             \\
                             & \(b\geq a\)                     & \(A_{a,b}\)                           \\
        \(\tfrac12\leq a<1\) & \(b<a-\tfrac12\)                & \(A_{a^*,b}\leq A_{a,b}\)             \\
        \SetCell[r=4]{} \(\tfrac12\leq a<\tfrac56\)
                             & \(a-\tfrac12\leq b<2a-1\)       & \(A_{a^*,b}\leq A_{a,b}\leq L_{a,b}\) \\
                             & \(2a-1\leq b<a-\tfrac16\)       & \(A_{a,b}\leq A_{a^*,b}\leq L_{a,b}\) \\
                             & \(a-\tfrac16\leq b<a\)          & \(A_{a,b}\leq L_{a,b}\leq A_{a^*,b}\) \\
                             & \(b\geq a\)                     & \(A_{a,b}\leq L_{a,b}\)               \\
        \SetCell[r=4]{} \(\tfrac56\leq a<1\)
                             & \(a-\tfrac12\leq b<a-\tfrac16\) & \(A_{a^*,b}\leq L_{a,b}\leq A_{a,b}\) \\
                             & \(a-\tfrac16\leq b<2a-1\)       & \(L_{a,b}\leq A_{a^*,b}\leq A_{a,b}\) \\
                             & \(2a-1\leq b<a\)                & \(L_{a,b}\leq A_{a,b}\leq A_{a^*,b}\) \\
                             & \(b\geq a\)                     & \(L_{a,b}\leq A_{a,b}\)               \\
        \SetCell[r=4]{} \(a\geq1\)
                             & \(b<a-\tfrac12\)                & \(A_{a^*,b}\)                         \\
                             & \(a-\tfrac12\leq b<a-\tfrac16\) & \(A_{a^*,b}\leq L_{a,b}\)             \\
                             & \(a-\tfrac16\leq b<a\)          & \(L_{a,b}\leq A_{a^*,b}\)             \\
                             & \(b\geq a\)                     & \(L_{a,b}\)                           \\
    \end{tblr}
    \caption{Order of the candidates in \cref{tab:named-radii} for \(a\in\mathbb R\) and \(b>0\).}
    \label{tab:radius-candidate-order}
\end{table}
\FloatBarrier

Let us give a few examples. When \(p=q=3\), only \(A_{1/3,1/3}\) contributes in the sine row, so \(\sin_3\) and \(\sinh_3\) both have radius of convergence \(2\pi/(3\sqrt{3})\approx1.2092\). Peetre's numerical estimate for \(\sinh_3\) was about \(1.5\)~\cite{peetre1994}. When \((p,q)=(1,2)\), we recover \(\sin_{1,2}(x)=\tanh x\) with radius \(A_{a^*,b}=\pi/2\). For \(p=q=3/2\), we have \(m=3\) and \(a=b\), so only \(L_{a,b}=4\pi/3\) contributes. Finally, when \(p=q=2\), none of the three quantities is included in the minimum, and we recover the infinite radius of convergence of the ordinary sine.

The radius of convergence of the generalised trigonometric and hyperbolic functions has been studied for several families of parameters. Let \(R_{p,q}\) denote the radius of convergence of the \((p,q)\)-sine.
Kotrla~\cite[\S~1]{kotrla2018} attributes to Peetre the conjecture that \(R_p=\pi_p/2\) for every \(p>1\). For \(p>1\) with \(p\ne2\), Lindqvist suggested that the sine, cosine, tangent and their hyperbolic counterparts all should have this radius of convergence~\cite{lindqvist1995}.
Our theorem gives counterexamples for each of the six functions. For example, \(R_{8/7}=7\pi/4<\pi_{8/7}/2\) and \(R_{3/2}=4\pi/3>\pi_{3/2}/2\).
The equality \(R_p=\pi_p/2\) was proved for every integer \(p>2\)~\cite{girg-kotrla2014}, and the same radius was obtained for \(\sinh_p\) when \(p\geq3\) is odd or \(p=6,10,14,\ldots\)~\cite{girg-kotrla2016}. By our theorem, \(\sin_p\) and \(\sinh_p\) both have radius \(\pi_p/2\) for every real \(p>2\). For noninteger \(p>1\), Girg and Kotrla~\cite[Open Problem~6.3]{girg-kotrla2014} ask whether the series converges to \(\sin_p(x)\) for every \(\lvert x\rvert<\pi_p/2\). \Cref{thm:named-radii} shows that this is the case if and only if \(p\geq6/5\).
For integers \(n>2\) and \(1\leq k<n\), the study of \(\sin_{n/k,n}\) in~\cite{ding2022} gives an independent proof of \(R_n=\pi_n/2\) for \(k=1\) and the bound \(R_{n/k,n}\leq\pi_{n/(n-k+1),n}/2\) for \(k>1\), with equality when \(k\geq n/2+1\). For \(1<k<n\), \cref{thm:named-radii} shows that this bound is sharp if and only if \(k\geq n/2\), and that \(R_{n/k,n}=\pi_{n/k,n}/2\) when \(k<n/2\).
For example, \cref{thm:named-radii} recovers the value \(R_{6/5,6}=\pi_{3,6}/2\) from~\cite[Proposition~3]{ding2022} and improves the upper bound \(R_{3,6}\leq\pi_{6/5,6}/2\) from the same proposition to the exact value \(R_{3,6}=\pi_{3,6}/2\). For these two sines, expressions in terms of Weierstrass elliptic functions were used in~\cite{RobinsonWeierstrass2024} to derive duplication formulas.
Our theorem also recovers the radii \(\sqrt{2}\,\pi_{2,4}/2\) for the lemniscatic sine~\cite{RobinsonLemniscatic2019} and \(\pi_{3/2,3}/2\) for the Dixonian sine~\cite{Dixon1890,ConradFlajolet2006,RobinsonDixonian2019}.
For the area sine \(\sin_{n/(n-1),n}\) of integer order \(n\geq3\), a lower bound for the radius was obtained in~\cite{RobinsonHigher2019}. Our theorem recovers the exact value \(\pi_{n/(n-1),n}/(4\cos(\pi/n))\) given in~\cite{PoodiackWood2022,ding-chebolu2023,van-lith2025}. At the noninteger order \(n=5/2\), this expression exceeds the actual radius \(R_{5/3,5/2}=\pi_{5/3,5/2}/2\).

To prove \cref{thm:named-radii}, we consider a family containing all twelve functions. For \(a,\varepsilon,d\in\mathbb R\) and \(b>0\), define \(h_{a,b,\varepsilon,d}\colon(0,A_{a,b})\to(0,\infty)\) by
\begin{equation}\label{eq:intro-h}
    h_{a,b,\varepsilon,d}(x)=\sin_{1/a,\,1/b}(x)^\varepsilon
    \bigl(1-\sin_{1/a,\,1/b}(x)^{1/b}\bigr)^d,\qquad 0<x<A_{a,b}.
\end{equation}
When \(a=0\), we read \(\sin_{1/a,q}\) as \(\sin_{\infty,q}\), where \(\sin_{\infty,q}(x)=x\) for \(0<x<1\). For \(a=1/p\) and \(b=1/q\), the choices of \((\varepsilon,d)\) in \cref{tab:model-family} give the six trigonometric functions on their initial positive intervals. By \cref{lem:model-duality}, their hyperbolic partners are \(h_{a^*,b,\varepsilon,-b\varepsilon-d}\). For example, \(\sin_{p,q}=h_{a,b,1,0}\) and \(\sinh_{p,q}=h_{a^*,b,1,-b}\).
For sufficiently small \(x>0\), the function \(h_{a,b,\varepsilon,d}\) has an expansion in real powers of \(x\) of the form
\begin{equation}\label{eq:intro-h-expansion}
    h_{a,b,\varepsilon,d}(x)=\sum_{n\geq0}c_n x^{\varepsilon+n/b},\qquad c_0=1.
\end{equation}
We say that \((a,b,\varepsilon,d)\) satisfies the \emph{origin criterion} if \(\varepsilon\) is a nonnegative integer and at least one of the following conditions holds.
\begin{enumerate}[label=\normalfont(\roman*)]
    \item\label[condition]{item:origin-integer} \(1/b\in\mathbb N\).
    \item\label[condition]{item:origin-constant} \((\varepsilon,d)=(0,0)\), or \(a=d=0\), or \(a=1+b\) and \(d=-b\varepsilon\).
    \item\label[condition]{item:origin-symmetry} \(2a=1+b\), \(2d=-b\varepsilon\), and \(2/b\in\mathbb N\).
\end{enumerate}

\begin{theorem}\label{thm:main}
    Let \(b>0\) and \(a,\varepsilon,d\in\mathbb R\). Consider the set
    \begin{equation}\label{eq:radius-retained-distances}
        \begin{aligned}
            \mathcal D_{a,b,\varepsilon,d}
            \coloneqq{} & \left\{A_{a,b}: a<1,\ \left(1-b,1-a,\frac{d}{1-a},b\varepsilon\right)
            \text{ fails the origin criterion}\right\}                                                           \\
                        & \qquad {}\cup \left\{A_{a^*,b}: a>b,\ \left(a,a-b,-\frac{b\varepsilon+d}{a-b},d\right)
            \text{ fails the origin criterion}\right\}                                                           \\
                        & \qquad  {}\cup \left\{L_{a,b}: \tfrac12\leq a\leq b+\tfrac12,\ (a,b,\varepsilon,d)
            \text{ fails the origin criterion}\right\}.
        \end{aligned}
    \end{equation}
    Then the radius of convergence at \(x=0\) of the expansion \cref{eq:intro-h-expansion} is
    \[
        R_{a,b,\varepsilon,d}=\min\mathcal D_{a,b,\varepsilon,d},\qquad \min\varnothing=+\infty.
    \]
    The series converges absolutely for \(0<\lvert x\rvert<R_{a,b,\varepsilon,d}\) and diverges for \(\lvert x\rvert>R_{a,b,\varepsilon,d}\). It is a Taylor series at \(0\) precisely when \((a,b,\varepsilon,d)\) satisfies the origin criterion. In this case, \(h_{a,b,\varepsilon,d}\) extends to an entire function precisely when \(\mathcal D_{a,b,\varepsilon,d}=\varnothing\).
\end{theorem}

The expansion of \(h_{a^*,b,\varepsilon,-b\varepsilon-d}\) at \(0\) has coefficients \((-1)^n c_n\), so the same radius of convergence, the same convergence and divergence statements, and the same criteria for a Taylor series at \(0\) and for an entire extension apply. The first two quadruples in \cref{eq:radius-retained-distances} determine whether \(h_{a,b,\varepsilon,d}\) extends holomorphically through finite \(A_{a,b}\) and whether its hyperbolic partner extends holomorphically through finite \(A_{a^*,b}\), respectively. Reflection across the line containing the boundary values of the incomplete beta integral on \((1,\infty)\) sends \(0\) to a point of modulus \(L_{a,b}\). For \(\tfrac12\leq a\leq b+\tfrac12\), this point contributes \(L_{a,b}\) precisely when \(h_{a,b,\varepsilon,d}\) fails to extend holomorphically through \(0\). We establish \cref{thm:main} in \cref{subsec:local-behaviour,subsec:reflection}.

We prove much more than just the formula for the radius of convergence at \(0\) of the model family \(h_{a,b,\varepsilon,d}\). We classify all cases of infinite radius of convergence and, when the radius is finite, decide at every point of the circle whether the series converges absolutely, converges conditionally or diverges. Furthermore, we establish the radius of convergence of the expansion of \(h_{a,b,\varepsilon,d}\) centred at any interior point or at a finite endpoint.

Firstly, when \(R_{a,b,\varepsilon,d}=+\infty\), we determine in \cref{subsec:reflection} whether \(h_{a,b,\varepsilon,d}\) is singular at \(0\), extends to a polynomial, or extends to a transcendental entire function.
For every integer \(p>2\), our results show that the restriction of \(\sin_p\) to \((0,\pi_p/2)\) has no entire extension, as already noted in~\cite[\S~5]{girg-kotrla2015}.

Secondly, we study convergence on the circle, see \cref{thm:boundary-convergence}. For each \(\theta\in\mathbb R\), we determine in \cref{subsec:boundary-convergence} whether the series \cref{eq:intro-h-expansion} converges absolutely, converges conditionally or diverges at \(x=R_{a,b,\varepsilon,d}e^{i\theta}\), assuming \(R_{a,b,\varepsilon,d}<\infty\). If it does converge, its sum there is the limit \(\lim_{t\uparrow1}\sum_{n\geq0}c_n(tx)^{\varepsilon+n/b}\). For every integer \(p>2\), the series of \(\sin_p\) converges absolutely and uniformly on \(\lvert x\rvert=\pi_p/2\), confirming the first conjecture in~\cite[Figure~3]{girg-kotrla2015}, which asserts convergence at every point of this circle (see \cref{rem:sine-boundary-limits} for the solution to the second conjecture).
When the first maximum \(X=\pi_{p,q}/2\) is finite, the real sine series \cref{eq:intro-sine-expansion} converges absolutely at \(X\) if \(X<R_{p,q}\), diverges there if \(X>R_{p,q}\), and satisfies the criterion of \cref{thm:boundary-convergence} if \(X=R_{p,q}\). By oddness the same type of convergence holds at \(-X\). On the diagonal this answers the endpoint question of Girg and Kotrla~\cite[Open Problem~6.4]{girg-kotrla2014}. The series converges absolutely to \(\pm1\) at \(x=\pm\pi_p/2\) for \(p\geq6/5\) and diverges at both endpoints for \(1<p<6/5\). Off the diagonal, the series can converge conditionally at the first maximum. For example, the series for \(\sin_{8/5,4}\) diverges at the four points of its circle of convergence where \(e^{4i\theta}=-1\) and converges conditionally at every other point. At the first maximum \(x=\pi_{8/5,4}/2=R_{8/5,4}\), we have \(\theta=0\), so the series converges conditionally to \(1\).

Thirdly, we change the centre of expansion. For \(a<1\), we first consider the expansion of \(h_{a,b,\varepsilon,d}\) centred at \(A_{a,b}\). \cref{subsec:boundary-convergence} gives the radius of convergence of the expansion in powers \((A_{a,b}-x)^{(d+n)/(1-a)}\), \(n\geq0\), and a criterion for it to be an ordinary Taylor series. When \(p,q>1\), this recovers and extends \cite[Theorem~1.2]{paredes-uchiyama} and \cite[Theorem~2 and Corollary~3]{bognar2008}. For \(p>1\) and every real \(q>0\), the sine expansion from the left at \(\pi_{p,q}/2\) is a Taylor series precisely when \(p/(p-1)\in\mathbb N\). At integer \(q>1\) we recover the criterion and radius of convergence \(\int_1^\infty(t^q-1)^{-1/p}\,dt\) for that Taylor series from \cite[Theorem~1.1]{ding2023}. In the Dixonian case, the series of \(\sin_{3/2,3}\) centred at \(0\) diverges at \(X=\pi_{3/2,3}/2\), and the Taylor series about \(X\) from the left has radius of convergence \(X\).

In \cref{subsec:positive-centre-radii}, we then take an interior point \(x_0\in(0,A_{a,b})\) as the centre of expansion, at which the model family \(h_{a,b,\varepsilon,d}\) always has an ordinary Taylor series. Its radius of convergence \(R_{a,b,\varepsilon,d}(x_0)\) is given by \cref{thm:positive-centre-radius}. For example,  our formula gives
\[
    R_{2/3,1/3,1,0}(x_0)=\left|x_0-\frac{\pi_{3/2,3}}{2}e^{i\pi/3}\right|
    =\sqrt{x_0^2-\frac{\pi_{3/2,3}}{2}x_0+\frac{\pi_{3/2,3}^2}{4}},
    \qquad 0<x_0<\frac{\pi_{3/2,3}}{2},
\]
for the Dixonian sine \(\sin_{3/2,3}\). For Shelupsky's sine \(\sin_{q/(q-1),q}\), \(q>1\), our formula gives the exact radius of convergence throughout the initial interval, substantially improving the crude lower bound \(\lvert x_0\rvert/(q+1)\) obtained in~\cite[Lemma~13]{borza-tashiro} for \(0<\lvert x_0\rvert<\pi_{q/(q-1),q}/4\). For \(q=3\), this bound tends to \(0\) as \(x_0\downarrow0\), while the exact radius tends to \(\pi_{3/2,3}/2\).

Finally, in \cref{sec:trigonometric-hyperbolic} we specialise our results to the twelve \((p,q)\)-trigonometric and hyperbolic functions. For each function, we give the radius of convergence of its expansion centred at \(0\), at a finite endpoint, or at any interior point of its initial interval. For the expansion centred at \(0\), we classify all cases of infinite radius of convergence and determine whether the series converges absolutely, converges conditionally or diverges at each point of a finite circle of convergence and at each finite real endpoint. We also determine when the expansion at an endpoint is an ordinary Taylor series and when it represents the function on both sides after reflection. For example, the sine defined by reflection is real analytic at \(0\) precisely when \(q\in2\mathbb N\), and at finite \(\pi_{p,q}/2\) precisely when \(p/(p-1)\in2\mathbb N\).

Although we focus on the twelve functions in \cref{tab:named-radii}, the model family \(h_{a,b,\varepsilon,d}\) also covers the modified cosine \(h_{a,b,0,b}\)~\cite{takeuchi2014-basis}, the associated tangent~\cite{miyakawa-takeuchi2022}, cotangent and secant, their hyperbolic counterparts, and the periodic and hyperbolic Ateb functions~\cite{rosenberg1963,senik1968} discussed at the end of \cref{sec:trigonometric-hyperbolic}.

%% file: 13-acknowledgements.tex
\section*{Acknowledgements}

The author's research was supported by \textbf{SUBLOR}, a research project funded by the European Union under the Horizon Europe programme's Marie Skłodowska-Curie Actions Postdoctoral Fellowships, grant agreement No.\@ \href{https://cordis.europa.eu/project/id/101282277}{101282277}.

\textbf{AI statement.} The author developed all the mathematical ideas and proofs in this work and takes full responsibility for its content. OpenAI's GPT-6.2 Astra model was used in the final stages of manuscript preparation to check arguments and references and refine the exposition. It also helped improve the language, edit the \LaTeX{} source, and enhance the clarity and readability of the manuscript.

%% file: 21-complex-analysis.tex
\section{Preliminaries}\label{sec:preliminaries}

\subsection{Complex-analytic tools}\label{subsec:complex-analytic-tools}

We refer to \cite{ahlfors1979, remmert1991} for basic facts in complex analysis.
A complex number \(z=x+iy\), with \(x,y\in\mathbb R\), has real part \(\operatorname{Re}z=x\) and imaginary part \(\operatorname{Im}z=y\). We denote the upper half-plane by \(\mathbb H \coloneqq \{z\in\mathbb C:\operatorname{Im}z>0\}\) and the unit disk by \(\mathbb D \coloneqq \{z\in\mathbb C:|z|<1\}\).
By Schwarz's lemma, if \(f\colon\mathbb D\to\mathbb D\) is holomorphic and \(f(0)=0\), then \(|f(z)|\leq|z|\) for every \(z\in\mathbb D\).

When \(z\in\mathbb C\setminus(-\infty,0]\), the principal argument \(\operatorname{Arg}z\) is the unique angle in \((-\pi,\pi)\) for which \(z=|z|e^{i\operatorname{Arg}z}\). We measure angles in radians counterclockwise from the positive real axis, so \(\operatorname{Arg}(i)=\pi/2\). The principal logarithm is \(\operatorname{Log}z=\log|z|+i\operatorname{Arg}z\), with \(\operatorname{Log}(1)=0\). On \(\mathbb H\), its imaginary part \(\operatorname{Arg}z\) lies in \((0,\pi)\). The exponential maps the strip \(0<\operatorname{Im}z<\pi\) biholomorphically onto \(\mathbb H\) with inverse \(\operatorname{Log}\), thus \(\operatorname{Log}(e^z)=z\) on the strip and \(e^{\operatorname{Log}w}=w\) on \(\mathbb H\).

Unless another logarithm is specified, \(z^\alpha \coloneqq \exp(\alpha\operatorname{Log}z)\) for \(\alpha\in\mathbb C\). This power is holomorphic on \(\mathbb C\setminus(-\infty,0]\). Writing \(F(s\pm i0) \coloneqq \lim_{\eta\downarrow0}F(s\pm i\eta)\) whenever the limit exists, we have, for \(s>0\),
\begin{equation}\label{eq:ca-power-boundary-values}
    \operatorname{Log}(-s\pm i0)=\log s\pm i\pi,\qquad
    (-s\pm i0)^\alpha=e^{\pm i\pi\alpha}s^\alpha.
\end{equation}

By the identity theorem, two holomorphic functions on a domain \(D\) agree throughout \(D\) if they agree on a set with an accumulation point in \(D\). Likewise, two real-analytic functions on an open interval agree throughout the interval if they agree on a nonempty open subinterval. Two holomorphic functions on \(D\) with the same derivative differ by a constant, so it suffices in this case to check equality at one point.

If \(D\) is simply connected and \(f\) is holomorphic on \(D\), then \(P(v) \coloneqq \int_{v_0}^v f(z)\,dz\) is independent of the piecewise \(C^1\) path in \(D\) from \(v_0\) to \(v\), and \(P'=f\) on \(D\).
\label{prop:ca-logarithms-powers}A holomorphic logarithm of \(f\) on \(D\) is a holomorphic function \(L\colon D\to\mathbb C\) such that \(e^{L(z)}=f(z)\) for every \(z\in D\).
When \(f\) is nonvanishing, fix \(z_0\in D\) and choose \(\ell_0\) with \(e^{\ell_0}=f(z_0)\). Then the unique holomorphic logarithm satisfying \(L(z_0)=\ell_0\) is given by
\begin{equation}\label{eq:ca-logarithm-primitive}
    L(z)=\ell_0+\int_{z_0}^z\frac{f'(\zeta)}{f(\zeta)}\,d\zeta,\qquad L'=\frac{f'}{f}.
\end{equation}
Suppose that \(L_0\) is a holomorphic logarithm of \(f\) on a nonempty connected open subset \(U\subseteq D\). For any \(z_0\in U\), the function \(L\) given by \cref{eq:ca-logarithm-primitive} with \(\ell_0=L_0(z_0)\) is the unique holomorphic extension of \(L_0\) to \(D\).
Given \(\alpha\in\mathbb C\), a choice of holomorphic logarithm \(L\) for \(f\) on \(D\) defines a holomorphic, nonvanishing power \(f^\alpha\) by
\begin{equation}\label{eq:ca-power-derivative}
    f^\alpha \coloneqq \exp(\alpha L),\qquad (f^\alpha)'=\alpha f^\alpha\frac{f'}{f}.
\end{equation}
When \(L\) extends \(L_0\), the power \(f^\alpha\) is the unique holomorphic extension of \(\exp(\alpha L_0)\) from \(U\) to \(D\). Every holomorphic logarithm of \(f\) on \(D\) has the form \(L+2\pi ik\) for some \(k\in\mathbb Z\). Replacing \(L\) by \(L+2\pi ik\) multiplies \(f^\alpha\) by \(e^{2\pi ik\alpha}\). In particular, on a disk \(D\) avoiding \(0\), the restriction of the principal power \(z^\alpha\) to any one component of \(D\setminus(-\infty,0]\) extends uniquely to a holomorphic function on \(D\).
If \(f\) is holomorphic near \(0\) and \(f(0)=1\), we write \(\log f\) for the logarithm that vanishes at \(0\). With this normalisation, the following identities hold for any two such functions \(f\) and \(g\) and all \(\alpha,\beta\in\mathbb C\).
\begin{equation}\label{eq:ca-power-algebra}
    \log(fg) =\log f+\log g, \quad (fg)^\alpha  =f^\alpha g^\alpha, \quad \log(f^\alpha) =\alpha\log f, \quad (f^\alpha)^\beta =f^{\alpha\beta}.
\end{equation}
We also have \(f^\alpha f^\beta=f^{\alpha+\beta}\). If \(\phi\) is holomorphic near \(0\) and \(\phi(0)=0\), then \(\log(f\circ\phi)=(\log f)\circ\phi\) and \((f\circ\phi)^\alpha=f^\alpha\circ\phi\). If both sides of any of these identities extend holomorphically to a common domain containing \(0\), they continue to hold throughout that domain. On a simply connected domain \(D\) invariant under conjugation, suppose that \(f\) is holomorphic and nonvanishing, that \(f(\overline z)=\overline{f(z)}\), and that \(f(z_0)>0\) at some \(z_0\in D\cap\mathbb R\). Taking \(L(z_0)=\log f(z_0)\in\mathbb R\) in \cref{eq:ca-logarithm-primitive} gives
\begin{equation}\label{eq:ca-power-conjugation}
    L(\overline z)=\overline{L(z)},\qquad
    f^\alpha(\overline z)=\overline{f^\alpha(z)},
\end{equation}
for all \(\alpha\in\mathbb R\).
On a simply connected domain avoiding \(0\), fix a logarithm \(L\) of \(z\) and write \(z^\alpha=e^{\alpha L(z)}\). A primitive of \(z^\alpha\) is then
\begin{equation}\label{eq:ca-power-primitives}
    \begin{cases}
        z^{\alpha+1}/(\alpha+1), & \alpha\neq-1, \\
        L(z),                    & \alpha=-1.
    \end{cases}
\end{equation}

We write \([v^n]f(v)\) for the coefficient of \(v^n\) in the Taylor expansion of a holomorphic function \(f\) about \(0\). If \(\gamma\) is a positively oriented piecewise \(C^1\) simple closed curve surrounding \(0\) and \(f\) is holomorphic on a neighbourhood of \(\gamma\) and its interior, Cauchy's formula gives
\[
    [v^n]f(v)=\frac{f^{(n)}(0)}{n!}
    =\frac{1}{2\pi i}\int_\gamma\frac{f(v)}{v^{n+1}}\,dv,\qquad n\geq0.
\]
For \(f(z)=\sum_{n\geq0}a_nz^n\) on \(B(0,R)\), integration over \(|z|=r\) gives \(|a_n|\leq r^{-n}\max_{|z|=r}|f(z)|\) for \(0<r<R\). If \(R<\infty\) and \(|f''|\leq M\) on \(B(0,R)\), applying this estimate to \(f''\) and letting \(r\uparrow R\) gives \(R^n|a_n|\leq MR^2/(n(n-1))\) for \(n\geq2\).

The Taylor coefficients of \((1+z)^\alpha\) are the generalised binomial coefficients, so
\begin{equation}\label{eq:ca-power-taylor}
    (1+z)^\alpha=\sum_{n=0}^\infty\binom{\alpha}{n}z^n,\qquad |z|<1,
\end{equation}
which converges uniformly on compact subsets of \(\mathbb D\), and \((1+z)^\alpha=1+\alpha z+O(z^2)\) as \(z\to0\).

Suppose that \(f(z)=\sum_{n\geq0}a_nz^n\) has finite positive radius of convergence \(R\). If \(\sum_{n\geq0}|a_n|R^n<\infty\), the Weierstrass \(M\)-test gives uniform convergence on \(|z|\leq R\). If the series converges at a point \(z_0\) with \(|z_0|=R\), Abel's theorem gives \(\sum_{n\geq0}a_nz_0^n=\lim_{t\uparrow1}f(tz_0)\). For \(b_n\downarrow0\), Dirichlet's test gives convergence of \(\sum_{n\geq0}b_nz^n\) whenever \(|z|=1\) and \(z\ne1\).

A holomorphic function \(f\) on an open set \(D\) \emph{extends holomorphically through} a boundary point \(z_0\in\partial D\) if a holomorphic function on some disk \(B(z_0,\delta)\) agrees with \(f\) throughout \(B(z_0,\delta)\cap D\).
\label{lem:ca-real-power-extension}\label{eq:ca-real-power-extension}Let \(F(\zeta)=\sum_{n=0}^\infty c_n\zeta^n\) for \(|\zeta|<R\), with \(R>0\), and fix \(\lambda\in\mathbb R\) and \(\sigma>0\). On a sector \(0<|z|<R^{1/\sigma}\), we use a single logarithm to define \(h(z) \coloneqq z^\lambda F(z^\sigma)\). Substituting \(z^\sigma\) into the Taylor series of \(F\) and multiplying by \(z^\lambda\) gives \(h(z)=\sum_{n=0}^\infty c_n z^{\lambda+n\sigma}\). By the uniqueness of convergent expansions in real powers~\cite[Proposition~2.7, Remark~3.2 and Example~5.1]{mueller-strohmaier2014}, \(h\) extends holomorphically through \(0\) if and only if \(\lambda+n\sigma\) is a nonnegative integer for every \(n\) with \(c_n\neq0\).
In this case the series for \(h\) converges on the disk \(|z|<R^{1/\sigma}\) and gives the same extension for every choice of logarithm. In particular, if \(u\) is holomorphic near \(0\) and \(u(0)\neq0\), then \(z^\lambda u(z)\) extends through \(0\) precisely when \(\lambda\) is a nonnegative integer.

Let \(D\subseteq\mathbb C\) be open and let \(f\colon D\to\mathbb C\) be holomorphic. If \(z_0\in D\) and \(f'(z_0)\neq0\), the holomorphic inverse function theorem gives open neighbourhoods \(U\subseteq D\) of \(z_0\) and \(V\subseteq\mathbb C\) of \(f(z_0)\) such that the restriction \(f|_U\colon U\to V\) is bijective and its inverse \(g\colon V\to U\) is holomorphic.
Let \(\nu\colon I\to D\) be a continuous path on an interval \(I\) with \(f(\nu(t))=\gamma(t)\in V\) for every \(t\in I\). If \(\nu(t)=g(\gamma(t))\) at one point of \(I\), the equality holds throughout \(I\). Indeed, the set of such \(t\) is closed in \(I\) by continuity and equals the open set \(\nu^{-1}(U)\) by injectivity of \(f|_U\).

\label{lem:ca-fractional-inverse}Fix \(\sigma>0\) and let \(\Phi\) be holomorphic on a disk \(B(0,R)\), with \(\Phi(0)=1\). Let \(S\subseteq B(0,R^{1/\sigma})\) be an open sector with vertex at \(0\) and opening less than \(2\pi\), and choose a holomorphic logarithm \(L\colon S\to\mathbb C\). With \(u^\sigma=\exp(\sigma L(u))\), consider the holomorphic map
$T\colon S\to\mathbb C : u\mapsto u\Phi(u^\sigma)$.
To describe the local inverse of \(T\), we use the same logarithm to define \(z^\sigma=\exp(\sigma L(z))\) for \(z\in S\). Series reversion gives the convergent expansion \(T^{-1}(z)=z+\sum_{n=1}^\infty b_n z^{1+n\sigma}\)~\cites[Theorem~6.4]{lyness-lottes2009}[\S1.10(vii), (1.10.15)--(1.10.17), with \(X=u^\sigma\) and \(\mu=1/\sigma\)]{nist-dlmf}. Its coefficients determine the holomorphic function \(W(w)\coloneqq 1+\sum_{n=1}^\infty b_n w^n\) near \(0\). Choose a narrower sector \(S'\) with the same vertex \(0\) so that both boundary rays of \(S'\) lie strictly inside \(S\). For sufficiently small \(\delta>0\), the inverse of \(T\) on \(S'\cap B(0,\delta)\) is
\begin{equation}\label{eq:ca-fractional-inverse}
    T^{-1}\colon S'\cap B(0,\delta)\to S : z\mapsto zW(z^\sigma).
\end{equation}
Writing \(u=T^{-1}(z)\), we have \(u/z=W(z^\sigma)\to1\) as \(z\to0\) in \(S'\). Since \(z=u\Phi(u^\sigma)\), the chosen logarithms satisfy
\begin{equation}\label{eq:ca-fractional-logarithms}
    L(z)=L(u)+\log\Phi(u^\sigma),\qquad \log\Phi(0)=0.
\end{equation}

\label{lem:ca-boundary-singularity}If a power series about \(z_0\) has finite positive radius of convergence \(R\), its sum has at least one singularity on \(|z-z_0|=R\), that is, a point through which it has no holomorphic extension.
\label{thm:ca-pringsheim}If all the coefficients are nonnegative, Pringsheim's theorem gives a singularity at \(z=z_0+R\)~\cite[Theorems~IV.5 and~IV.6]{flajolet-sedgewick2009}.

Reflection across the line \(\Lambda=z_*+e^{i\theta}\mathbb R\) is given by \(\sigma_\Lambda(z)=z_*+e^{2i\theta}\overline{z-z_*}\). If \(\Lambda\) strictly separates \(x_0\) and \(\zeta\), that is, if they lie in opposite open half-planes bounded by \(\Lambda\), then \(|x_0-\sigma_\Lambda(\zeta)|<|x_0-\zeta|\), since \(\Lambda\) is the perpendicular bisector of the segment joining \(\zeta\) to \(\sigma_\Lambda(\zeta)\).

%% file: 22-generalised-trigonometric-functions.tex
\subsection{Generalised trigonometric functions}

We now introduce the \((p,q)\)-trigonometric functions considered in this work. For \(q>0\) and \(p\in\mathbb{R}\setminus\{0\}\), define
\[
    F_{p,q}\colon [0,1)\to\mathbb{R},
    \qquad
    y\mapsto \int_0^y (1-t^q)^{-1/p}\,dt.
\]
The literature most often assumes \(p,q>1\). The base \(1-t^q\) is positive for every \(0<t<1\) if and only if \(q>0\).
For \(0\le t<1\), the integrand \((1-t^q)^{-1/p}\) is positive and continuous, so that \(F_{p,q}(0)=0\), \(F_{p,q}'(y)=(1-y^q)^{-1/p}>0\), and therefore \(F_{p,q}\) is strictly increasing on \([0,1)\). For \(p<0\), the integrand tends to \(0\) and \(F_{p,q}\) extends continuously to \(1\), while for \(p>1\), it tends to \(+\infty\) but remains integrable, so \(F_{p,q}(1)<\infty\), and for \(0<p\le1\), one has \(F_{p,q}(y)\to+\infty\) as \(y\uparrow1\). Define
\[
    \pi_{p,q}
    \coloneqq
    2\lim_{y\uparrow1}F_{p,q}(y)
    =
    \begin{cases}
        \displaystyle \frac{2}{q}B\left(\frac1q,1-\frac1p\right),
         & p<0 \text{ or } p>1, \\
        \infty,
         & 0<p\le1,
    \end{cases}
\]
where \(B(x,y) \coloneqq \int_0^1 t^{x-1}(1-t)^{y-1}\,dt\) is the complete beta function.
Accordingly, when \(p<0\) or \(p>1\), \(\sin_{p,q}\colon [0,\pi_{p,q}/2]\to[0,1]\) is defined as the inverse of the continuous extension of \(F_{p,q}\) to \([0,1]\), while for \(0<p\le1\), \(\sin_{p,q}\colon [0,\infty)\to[0,1)\) is defined as the inverse of \(F_{p,q}\). One has \(\sin_{p,q}(0)=0\), and, when \(p<0\) or \(p>1\), \(\sin_{p,q}(\pi_{p,q}/2)=1\), while for \(0<p\le1\), one has \(\pi_{p,q}=\infty\) and \(\lim_{x\to\infty}\sin_{p,q}(x)=1\). If \(p<0\) or \(p>1\), then for \(x\in[\pi_{p,q}/2,\pi_{p,q}]\) we set \(\sin_{p,q}(x) \coloneqq \sin_{p,q}(\pi_{p,q}-x)\), extend \(\sin_{p,q}\) to \([-\pi_{p,q},\pi_{p,q}]\) by oddness, and then to \(\mathbb{R}\) by \(2\pi_{p,q}\)-periodicity, while if \(0<p\le1\), we extend \(\sin_{p,q}\) from \([0,\infty)\) to \(\mathbb{R}\) by \(\sin_{p,q}(-x) \coloneqq -\sin_{p,q}(x)\) for \(x\ge0\).
For \(p<0\), we have \(F_{p,q}'(1^-)=0\). At \(x=F_{p,q}(y)\), the left difference quotient of \(\sin_{p,q}\) at \(F_{p,q}(1)=\pi_{p,q}/2\) equals \((1-y)/(F_{p,q}(1)-F_{p,q}(y))\), which tends to \(+\infty\) as \(y\uparrow1\). By symmetry and periodicity, the extension is continuous but fails to be differentiable at every \((2k+1)\pi_{p,q}/2\), \(k\in\mathbb Z\).

We define the \((p,q)\)-cosine by $\cos_{p,q}(x) \coloneqq \sin_{p,q}'(x)$
at every point at which \(\sin_{p,q}\) is differentiable.
Thus, if \(p>0\), the function \(\cos_{p,q}\) is defined on all of \(\mathbb{R}\), while if \(p<0\), it is defined on \(\mathbb{R}\setminus\{(2k+1)\pi_{p,q}/2:k\in\mathbb{Z}\}\), since \(\sin_{p,q}\) is not differentiable at these points. Differentiation of \(F_{p,q}(\sin_{p,q}(x))=x\) gives the generalized Pythagorean identity
\[
    \lvert\cos_{p,q}(x)\rvert^p+\lvert\sin_{p,q}(x)\rvert^q=1
\]
holds at every point where \(\cos_{p,q}\) is defined. Moreover, \(\cos_{p,q}(0)=1\) and \(\cos_{p,q}\) is even. If \(p>1\), it is \(2\pi_{p,q}\)-periodic and vanishes precisely at \(x=(2k+1)\pi_{p,q}/2\), \(k\in\mathbb{Z}\). If \(p<0\), it is \(2\pi_{p,q}\)-periodic on its domain and is undefined at those points, with \(\lvert\cos_{p,q}(x)\rvert\to\infty\) as \(x\) approaches them. If \(0<p\le1\), it is positive on \(\mathbb{R}\) and satisfies \(\cos_{p,q}(x)\to0\) as \(\lvert x\rvert\to\infty\).

The remaining standard \((p,q)\)-trigonometric functions are defined in the usual way by
\[
    \tan_{p,q}(x) \coloneqq \frac{\sin_{p,q}(x)}{\cos_{p,q}(x)}, \, \,
    \cot_{p,q}(x) \coloneqq \frac{\cos_{p,q}(x)}{\sin_{p,q}(x)}, \, \,
    \sec_{p,q}(x) \coloneqq \frac{1}{\cos_{p,q}(x)}, \, \,
    \csc_{p,q}(x) \coloneqq \frac{1}{\sin_{p,q}(x)}.
\]
Each quotient is defined wherever its numerator and denominator are defined and its denominator is nonzero.

The \((p,q)\)-hyperbolic functions are constructed from
\[
    H_{p,q}(y)
    \coloneqq
    \int_0^y (1+t^q)^{-1/p}\,dt,
    \qquad y\ge0.
\]
Since \(H_{p,q}'(y)=(1+y^q)^{-1/p}>0\), the function \(H_{p,q}\) is strictly increasing on \([0,\infty)\). Define
\[
    M_{p,q}
    \coloneqq
    \lim_{y\to\infty}H_{p,q}(y)
    =
    \begin{cases}
        \displaystyle \frac{1}{q}B\left(\frac{1}{q},\frac{1}{p}-\frac{1}{q}\right),
         & 0<p<q,                  \\
        \infty,
         & p<0 \text{ or } p\ge q.
    \end{cases}
\]
Equivalently, for \(0<p<q\) and \(p\neq q/(q+1)\), if \(r\) is defined by \(1/r=1+1/q-1/p\), then \(M_{p,q}=\pi_{r,q}/2\), while for \(p=q/(q+1)\) one has \(M_{p,q}=1\).
We define \(\sinh_{p,q}\) as the inverse of \(H_{p,q}\), with domain \([0,M_{p,q})\) when \(0<p<q\) and \([0,\infty)\) otherwise, and extend it to negative arguments by oddness. Thus \(\sinh_{p,q}(0)=0\), and \(\sinh_{p,q}(x)\to\infty\) as \(x\uparrow M_{p,q}\) when \(0<p<q\), or as \(x\to\infty\) when \(p<0\) or \(p\ge q\).

The \((p,q)\)-hyperbolic cosine is defined by \(\cosh_{p,q}(x) \coloneqq \sinh_{p,q}'(x)\). Differentiating the inverse relation and using the odd extension gives
\[
    \cosh_{p,q}(x)^p-\lvert\sinh_{p,q}(x)\rvert^q=1.
\]
In particular, \(\cosh_{p,q}\) is positive and even, with \(\cosh_{p,q}(0)=1\). If \(p>0\), then \(\cosh_{p,q}(x)\to\infty\) as \(\lvert\sinh_{p,q}(x)\rvert\to\infty\), while if \(p<0\), then \(\cosh_{p,q}(x)\to0\) as \(\lvert x\rvert\to\infty\). The remaining standard \((p,q)\)-hyperbolic functions are \(\tanh_{p,q} \coloneqq \sinh_{p,q}/\cosh_{p,q}\), \(\coth_{p,q} \coloneqq \cosh_{p,q}/\sinh_{p,q}\), \(\operatorname{sech}_{p,q} \coloneqq 1/\cosh_{p,q}\), and \(\operatorname{csch}_{p,q} \coloneqq 1/\sinh_{p,q}\), each on its natural domain.

%% file: 23-model-family.tex
\subsection{The normalised model family}\label{subsec:normalised-model-family}

We now show that all the \((p,q)\)-trigonometric and hyperbolic functions introduced above can be represented as special cases of a single model family, whose radius of convergence will be determined in \cref{sec:radius}. We fix \(q>0\) and put \(b=1/q\). For \(a\in\mathbb{C}\), define
\begin{equation}\label{eq:model-H-series}
    H_{a,b}(v)
    \coloneqq
    \sum_{n=0}^{\infty}
    \frac{(a)_n b}{n!(b+n)}v^n,
\end{equation}
where \((a)_0 \coloneqq 1\) and \((a)_n \coloneqq a(a+1)\cdots(a+n-1)\) for \(n\ge1\). The series has radius of convergence \(1\) unless \(a\in\{0,-1,-2,\ldots\}\), in which case it terminates and hence has infinite radius of convergence. In particular, \(H_{a,b}(0)=1\). For \(a\in\mathbb R\), its Taylor coefficients are real, so
\begin{equation}\label{eq:model-H-conjugation}
    H_{a,b}(\overline v)=\overline{H_{a,b}(v)},
    \qquad |v|<1.
\end{equation}
Termwise differentiation and the binomial series give
\begin{equation}\label{eq:model-H-differential-identity}
    H_{a,b}(v)+qvH_{a,b}'(v)=(1-v)^{-a},
    \qquad |v|<1.
\end{equation}
The motivation for introducing \(H_{a,b}\) is the following. If \(a=1/p\), then for \(0\le t<1\) the binomial series gives \((1-t^q)^{-a}=\sum_{n=0}^{\infty}(a)_n t^{qn}/n!\). For each fixed \(0\le y<1\), this series converges uniformly on \([0,y]\), so termwise integration gives
\[
    F_{p,q}(y)
    =\int_0^y(1-t^q)^{-a}\,dt
    =\sum_{n=0}^{\infty}\frac{(a)_n}{n!(qn+1)}y^{qn+1}
    =y\sum_{n=0}^{\infty}\frac{(a)_n}{n!(qn+1)}(y^q)^n
    =yH_{a,b}(y^q).
\]
This identity motivates the definition
\begin{equation}\label{eq:model-r-definition}
    r_{a,b}(v) \coloneqq v^bH_{a,b}(v),
    \qquad v\in\mathbb D\setminus(-\infty,0].
\end{equation}
For \(0<y<1\) and \(a=1/p\), we have \(r_{a,b}(y^q)=F_{p,q}(y)\). Thus \(r_{a,b}\) expresses the original variable \(x=F_{p,q}(y)\) in terms of \(v=y^q\). Differentiating and using \cref{eq:model-H-differential-identity}, we obtain
\begin{equation}\label{eq:model-r-derivative}
    r_{a,b}'(v)=bv^{b-1}(1-v)^{-a},
    \qquad v\in\mathbb D\setminus(-\infty,0].
\end{equation}
For \(a\in\mathbb R\), \cref{eq:model-r-definition,eq:model-H-conjugation,eq:ca-power-conjugation} also give
\begin{equation}\label{eq:model-r-conjugation}
    r_{a,b}(\overline v)=\overline{r_{a,b}(v)},
    \qquad v\in\mathbb D\setminus(-\infty,0].
\end{equation}

We next construct the corresponding map in the variable \(w=x^q\). Since \(H_{a,b}(0)=1\), \cref{eq:ca-power-derivative} defines the normalised power \(H_{a,b}^q\) near \(0\). We set
\begin{equation}\label{eq:model-Psi-definition}
    \Psi_{a,b}(v) \coloneqq vH_{a,b}(v)^q.
\end{equation}
Since \(H_{a,b}(0)=1\), one has \(\Psi_{a,b}(0)=0\) and \(\Psi_{a,b}'(0)=1\), so the complex inverse function theorem gives a neighborhood of \(0\) on which \(\Psi_{a,b}\) has a unique holomorphic inverse \(V_{a,b}\) with \(V_{a,b}(0)=0\) and \(V_{a,b}'(0)=1\). Thus, for \(v\) and \(w\) sufficiently close to \(0\),
\begin{equation}\label{eq:model-inverse-identities}
    V_{a,b}(\Psi_{a,b}(v))=v,
    \qquad
    \Psi_{a,b}(V_{a,b}(w))=w.
\end{equation}
Since \(a=1/p\) and \(F_{p,q}(\sin_{p,q}(x))=x\), the identity \(F_{p,q}(y)=yH_{a,b}(y^q)\) gives, for sufficiently small \(x\ge0\),
\[
    V_{a,b}(x^q)
    =
    V_{a,b}\left(\sin_{p,q}(x)^q H_{a,b}\left(\sin_{p,q}(x)^q\right)^q\right)
    =
    V_{a,b}\left(\Psi_{a,b}\left(\sin_{p,q}(x)^q\right)\right)
    =
    \sin_{p,q}(x)^q.
\]
For \(w\) in a sufficiently small neighborhood of \(0\), define
\begin{equation}\label{eq:model-S-definition}
    S_{a,b}(w) \coloneqq \frac{1}{H_{a,b}(V_{a,b}(w))}.
\end{equation}
Then, for sufficiently small \(x>0\), we obtain
\[
    S_{a,b}(x^q)
    =
    \frac{1}{H_{a,b}(V_{a,b}(x^q))}
    =
    \frac{1}{H_{a,b}(\sin_{p,q}(x)^q)}
    =
    \frac{\sin_{p,q}(x)}{x},
\]
as well as
\[
    V_{a,b}(w)=wS_{a,b}(w)^q.
\]
Moreover, \cref{eq:model-H-differential-identity} gives
\begin{equation}\label{eq:model-Psi-derivative}
    \Psi_{a,b}'(v)=H_{a,b}(v)^{q-1}(1-v)^{-a}.
\end{equation}
Differentiating \(\Psi_{a,b}(V_{a,b}(w))=w\) and \(V_{a,b}(w)=wS_{a,b}(w)^q\) therefore gives
\[
    S_{a,b}(w)+qwS_{a,b}'(w)=(1-V_{a,b}(w))^a.
\]
Since \(S_{a,b}(0)=1-V_{a,b}(0)=1\), their powers use the same normalisation. For sufficiently small \(x\ge0\), we may therefore write
\[
    \cos_{p,q}(x)
    =
    \left(1-\sin_{p,q}(x)^q\right)^{1/p}
    =
    \left(1-\sin_{p,q}(x)^q\right)^a
    =
    \left(1-V_{a,b}(x^q)\right)^a.
\]
This motivates the following definition.

\begin{definition}\label{def:normalised-model-family}
    Let \(b>0\) and \(a,\varepsilon,d\in\mathbb{R}\), with \(q=1/b\). For sufficiently small \(\delta>0\), define the holomorphic map \(G_{a,b,\varepsilon,d}\colon B(0,\delta)\subseteq\mathbb C\to\mathbb C\setminus\{0\}\) by
    \[
        G_{a,b,\varepsilon,d}(w)
        \coloneqq
        S_{a,b}(w)^\varepsilon(1-V_{a,b}(w))^d.
    \]
    Let \(r>0\) satisfy \(r^q<\delta\), \(0<\theta<\pi\), and $S_{r,\theta} \coloneqq \{te^{i\phi}:0<t<r,\ -\theta<\phi<\theta\}$.
    The holomorphic extension \(h_{a,b,\varepsilon,d}\colon S_{r,\theta}\to\mathbb C\setminus\{0\}\) of \cref{eq:intro-h} from \(0<x<r\) is given by
    \[
        h_{a,b,\varepsilon,d}(x)
        \coloneqq x^\varepsilon G_{a,b,\varepsilon,d}(x^q).
    \]
\end{definition}

Indeed, for sufficiently small \(x>0\), substituting \(xS_{a,b}(x^q)=\sin_{1/a,q}(x)\) and \(V_{a,b}(x^q)=\sin_{1/a,q}(x)^q\) gives \cref{eq:intro-h}. By construction, \(G_{a,b,\varepsilon,d}\) is holomorphic near \(0\) with \(G_{a,b,\varepsilon,d}(0)=1\). We denote by \(\rho_{a,b,\varepsilon,d}\in(0,\infty]\) the radius of convergence of its Taylor series about \(w=0\). The function \(h_{a,b,\varepsilon,d}\) need not extend holomorphically through \(x=0\).

The hyperbolic functions are obtained from the same model by replacing \(w\) with \(-w\). Indeed, if \(a=1/p\), then for sufficiently small \(y\ge0\),
\[
    H_{p,q}(y)
    =
    \int_0^y(1+t^q)^{-a}\,dt
    =
    yH_{a,b}(-y^q).
\]
Since \(H_{p,q}(\sinh_{p,q}(x))=x\), it follows for sufficiently small \(x>0\) that
\[
    V_{a,b}(-x^q)=-\sinh_{p,q}(x)^q,
    \qquad \text{ and } \qquad
    S_{a,b}(-x^q)=\frac{\sinh_{p,q}(x)}{x},
\]
and hence
\[
    \cosh_{p,q}(x)
    =
    \left(1+\sinh_{p,q}(x)^q\right)^a
    =
    \left(1-V_{a,b}(-x^q)\right)^a.
\]
Taking \(a=1/p\), the identities above show that the six normalized trigonometric functions are obtained by evaluating \(G_{a,b,\varepsilon,d}\) at \(w=x^q\). The hyperbolic functions are obtained by evaluating the same model at \(w=-x^q\). \Cref{tab:model-family} records these identities for sufficiently small \(x>0\).

\begin{table}[htbp]
    \centering
    \begin{tblr}{colspec={|c|c|c|},colsep=1.4em,rowsep=5pt}
        \((\varepsilon,d)\)
                   & \(G_{a,b,\varepsilon,d}(x^q)\)
                   & \(G_{a,b,\varepsilon,d}(-x^q)\)   \\
        \((1,0)\)  & \(\dfrac{\sin_{p,q}(x)}{x}\)
                   & \(\dfrac{\sinh_{p,q}(x)}{x}\)     \\
        \((0,a)\)  & \(\cos_{p,q}(x)\)
                   & \(\cosh_{p,q}(x)\)                \\
        \((1,-a)\) & \(\dfrac{\tan_{p,q}(x)}{x}\)
                   & \(\dfrac{\tanh_{p,q}(x)}{x}\)     \\
        \((-1,a)\) & \(x\cot_{p,q}(x)\)
                   & \(x\coth_{p,q}(x)\)               \\
        \((0,-a)\) & \(\sec_{p,q}(x)\)
                   & \(\operatorname{sech}_{p,q}(x)\)  \\
        \((-1,0)\) & \(x\csc_{p,q}(x)\)
                   & \(x\operatorname{csch}_{p,q}(x)\) \\
    \end{tblr}
    \caption{Normalised trigonometric and hyperbolic functions, with \(a=1/p\) and \(b=1/q\).}
    \label{tab:model-family}
\end{table}

When \(q\in\mathbb N\), multiplying the functions in \cref{tab:model-family} by \(x^\varepsilon\) gives a Taylor series at \(0\) for \(\varepsilon\in\{0,1\}\) and a Laurent series with leading term \(x^{-1}\) for \(\varepsilon=-1\), since \(G_{a,b,\varepsilon,d}(0)=1\).
The radii of convergence of the normalised trigonometric and hyperbolic functions are determined by those of \(G_{a,b,\varepsilon,d}\) at \(w=0\), which we compute in \cref{prop:model-radius}. We first express the Taylor coefficients of \(G_{a,b,\varepsilon,d}\) in terms of \(H_{a,b}\).

\begin{lemma}\label{lem:model-taylor-coefficients}
    Let \(b>0\) and \(a,\varepsilon,d\in\mathbb R\).
    For every integer \(n\geq0\), we have
    \begin{equation}\label{eq:model-taylor-coefficients}
        [w^n]G_{a,b,\varepsilon,d}(w)
        =[v^n]\left((1-v)^{d-a}
        H_{a,b}(v)^{-(n/b+\varepsilon+1)}\right).
    \end{equation}
    In particular, the first coefficients are given by
    \[
        G_{a,b,\varepsilon,d}(w)
        =1-\left(\frac{\varepsilon ab}{1+b}+d\right)w+O(w^2),
        \qquad w\to0.
    \]
\end{lemma}

\begin{proof}
    Put \(q=1/b\). Choose \(r>0\) sufficiently small that \(\Psi_{a,b}\) is injective on a neighbourhood of the closed disk \(\{v:|v|\leq r\}\), and that its image lies in the neighbourhood where \(G_{a,b,\varepsilon,d}\) is defined. Let \(\gamma\) be the image under \(\Psi_{a,b}\) of the positively oriented circle \(|v|=r\). Since \(\Psi_{a,b}(0)=0\), the curve \(\gamma\) is a positively oriented simple closed curve surrounding \(0\).

    By \cref{eq:model-inverse-identities,eq:model-S-definition,eq:ca-power-algebra} and \cref{def:normalised-model-family}, we have
    \[
        G_{a,b,\varepsilon,d}(\Psi_{a,b}(v))
        =H_{a,b}(v)^{-\varepsilon}(1-v)^d.
    \]
    We now apply Cauchy's coefficient formula and make the change of variable \(w=\Psi_{a,b}(v)\). Using \cref{eq:model-Psi-definition,eq:model-Psi-derivative}, we obtain
    \[
        \begin{aligned}
            [w^n]G_{a,b,\varepsilon,d}(w)
             & =\frac{1}{2\pi i}\int_\gamma
            \frac{G_{a,b,\varepsilon,d}(w)}{w^{n+1}}\,dw \\
             & =\frac{1}{2\pi i}\int_{|v|=r}
            \frac{H_{a,b}(v)^{-\varepsilon}(1-v)^d
                H_{a,b}(v)^{q-1}(1-v)^{-a}}
            {v^{n+1}H_{a,b}(v)^{q(n+1)}}\,dv        \\
             & =\frac{1}{2\pi i}\int_{|v|=r}
            \frac{(1-v)^{d-a}H_{a,b}(v)^{-(qn+\varepsilon+1)}}
            {v^{n+1}}\,dv.
        \end{aligned}
    \]
    A second application of Cauchy's coefficient formula proves \cref{eq:model-taylor-coefficients}.

    Finally, by the defining series \cref{eq:model-H-series}, we have \(H_{a,b}(v)=1+abv/(1+b)+O(v^2)\). Substituting this expansion into \cref{eq:model-taylor-coefficients} for \(n=0\) and \(n=1\), we obtain
    \[
        [w^0]G_{a,b,\varepsilon,d}(w) =1, \qquad
        [w]G_{a,b,\varepsilon,d}(w)=a-d-\left(\frac1b+\varepsilon+1\right)\frac{ab}{1+b}
        =-\frac{\varepsilon ab}{1+b}-d,
    \]
    as required.
\end{proof}

\begin{remark}\label{rem:sine-integral-coefficient}
    For \(p,q>1\), put \(b=1/q\) and \(\lambda=p(q+1)\). The problem posed in~\cite[open question~(a)]{melkonian-takeuchi2021} is to compute the coefficient \(\gamma_2\) in the asymptotic expansion
    \[
        m^b\int_0^\infty\left|\frac{\sin_{p,q}(x)}{x}\right|^m\,dx
        \sim b\sum_{j\geq0}\Gamma(b+j)\frac{\gamma_j}{m^j},
        \qquad m\to\infty.
    \]
    By \cref{lem:model-taylor-coefficients}, we may write \(-\log G_{1/p,b,1,0}(\lambda z)=z+u z^2+v z^3+O(z^4)\) as \(z\to0\). In the Laplace expansion at \(x=0\), set \(t=mx^q/\lambda\). The coefficient of \(m^{-2}\) in \(G_{1/p,b,1,0}(\lambda t/m)^m\) is \(e^{-t}(u^2t^4/2-vt^3)\). Integrating this term against \(b\lambda^b t^{b-1}\,dt\) on \((0,\infty)\) and substituting the coefficients from \cref{eq:model-H-series,eq:model-taylor-coefficients}, we obtain
    \[
        \begin{aligned}
            \gamma_2
             & =\lambda^b(b+2)\left(\frac{b+3}{2}u^2-v\right) \\
             & =\frac{\lambda^b(2q+1)(3q+1)}{6q}
            \left(1+\frac{3\bigl(p(q+1)^2+q^2\bigr)^2}{4q(2q+1)^2}
            -\frac{(p+1)(2p+1)(q+1)^3}{(3q+1)^2}\right).
        \end{aligned}
    \]
    For each \(j\geq0\), the same calculation gives \(\gamma_j\) using only the coefficients of \(w,w^2,\ldots,w^{j+1}\) in the Taylor series of \(G_{1/p,b,1,0}(w)\).
\end{remark}

In the expansion of \(h_{a,b,\varepsilon,d}\) at \(0\), the coefficient of \(x^{\varepsilon+n/b}\) is \([w^n]G_{a,b,\varepsilon,d}(w)\). We now determine its limit for fixed \(n\) as \((a,b)\to(0,0)\).

\begin{theorem}\label{thm:model-coefficient-limits}
    Fix an integer \(n\geq1\) and \(\varepsilon\in\mathbb R\). Suppose that \((a,b)\to(0,0)\) with \(a\in\mathbb R\) and \(b>0\). If \(d\to d_0\in\mathbb R\), then
    \[
        [w^n]G_{a,b,\varepsilon,d}(w)\to(-1)^n\binom{d_0}{n}.
    \]
    If \(d\to0\), then
    \[
        [w^n]G_{a,b,\varepsilon,d}(w)
        =-\frac{d}{n}-\frac{\varepsilon ab}{n^2}
        +o\bigl(|d|+|a|b\bigr).
    \]
\end{theorem}

\begin{proof}
    We consider only the coefficients through degree \(n\). For \(1\leq j\leq n\), \cref{eq:model-H-series} gives
    \[
        [v^j]H_{a,b}(v)=\frac{(a)_j b}{j!(b+j)}
        =\frac{ab}{j^2}+O_n\bigl(|a|b(|a|+b)\bigr).
    \]
    Since \(H_{a,b}(0)=1\), expanding \(\log H_{a,b}(v)\) about \(v=0\) gives
    \[
        [v^j]\bigl(b^{-1}\log H_{a,b}(v)\bigr)=O_n(|a|),
        \qquad 1\leq j\leq n.
    \]
    Hence \(\Psi_{a,b}(v)=vH_{a,b}(v)^{1/b}\) tends to \(v\) coefficient by coefficient. Comparing coefficients successively in \(\Psi_{a,b}(V_{a,b}(w))=w\) gives \(V_{a,b}(w)\to w\) in the same sense. By \cref{eq:model-S-definition,def:normalised-model-family},
    \[
        G_{a,b,\varepsilon,d}(w)
        =H_{a,b}(V_{a,b}(w))^{-\varepsilon}(1-V_{a,b}(w))^d.
    \]
    Thus if \(d\to d_0\), the coefficients converge to those of \((1-w)^{d_0}\), which proves the first assertion.

    Suppose \(d\to0\). For \(1\leq j\leq n\), the binomial expansions give
    \[
        [v^j](1-v)^d=-\frac{d}{j}+O_n(d^2),
        \qquad
        [v^j]H_{a,b}(v)^{-\varepsilon}=-\frac{\varepsilon ab}{j^2}+o(|a|b).
    \]
    Both constant terms are \(1\), so the coefficient of \(v^j\) in the product is \(-d/j-\varepsilon ab/j^2+o(|d|+|a|b)\). Since \([w^n]V_{a,b}(w)^n=1\) and \([w^n]V_{a,b}(w)^j\to0\) for \(1\leq j<n\), substituting \(v=V_{a,b}(w)\) gives the second assertion.
\end{proof}

\begin{remark}\label{rem:hyperbolic-sine-coefficient-limits}
    By \cref{tab:model-family}, \(\sinh_{p,q}(x)=xG_{1/p,1/q,1,0}(-x^q)\) for sufficiently small \(x>0\). For each fixed \(n\geq1\), applying \cref{thm:model-coefficient-limits} to the coefficient of \(x^{nq+1}\) gives
    \[
        \lim_{p,q\to+\infty}pq\,[w^n]G_{1/p,1/q,1,0}(-w)
        =\frac{(-1)^{n-1}}{n^2}.
    \]
    For \(\sinh_p\), setting \(q=p\) gives \(p^2[w^n]G_{1/p,1/p,1,0}(-w)\to(-1)^{n-1}/n^2\).
    \cite[(4) and Table~3]{peetre1994} writes the coefficient of \(x^{np+1}\) as a quotient of polynomials in \(p\) and suggests that the leading coefficient of the numerator alternates in sign with \(n\) and is divisible by \((n!)^2\). Multiplying the diagonal limit by the leading coefficient of his denominator, we find that the numerator has leading coefficient
    \[
        \frac{(-1)^{n-1}}{n^2}\,n\,n!\prod_{j=1}^{n-1}j^{\lfloor(n-1)/j\rfloor}
        =(-1)^{n-1}(n-1)!\prod_{j=1}^{n-1}j^{\lfloor(n-1)/j\rfloor}.
    \]
    The signs therefore alternate, and \(\bigl((n-1)!\bigr)^2\) divides this integer since \(\lfloor(n-1)/j\rfloor\geq1\) for \(1\leq j<n\). For \(n=2\) the numerator is \(1+2p-p^2\)~\cite[Table~3]{peetre1994}, so its leading coefficient \(-1\) disproves the proposed divisibility by \((n!)^2\).
    The coefficient asymptotics for the other \((p,q)\)-functions follow in the same way from the choices of \((\varepsilon,d)\) in \cref{tab:model-family}.
\end{remark}

By \cref{lem:model-taylor-coefficients}, the Taylor coefficients of \(G_{a,b,\varepsilon,d}\) are real. Its Taylor sum therefore satisfies
\begin{equation}\label{eq:model-G-conjugation}
    G_{a,b,\varepsilon,d}(\overline w)
    =\overline{G_{a,b,\varepsilon,d}(w)},
    \qquad |w|<\rho_{a,b,\varepsilon,d}.
\end{equation}

We next show that replacing \(w\) by \(-w\) relates two members of the model family with the same value of \(b\).

\begin{lemma}[Duality]\label{lem:model-duality}
    Let \(b>0\) and \(a,\varepsilon,d\in\mathbb R\), and put \(a^*=1+b-a\). For \(w\) sufficiently close to \(0\), we have
    \begin{equation}\label{eq:model-duality}
        G_{a,b,\varepsilon,d}(w)
        =G_{a^*,b,\varepsilon,-b\varepsilon-d}(-w).
    \end{equation}
    In particular,
    \[
        \rho_{a,b,\varepsilon,d}
        =\rho_{a^*,b,\varepsilon,-b\varepsilon-d}.
    \]
\end{lemma}

\begin{proof}
    For sufficiently small \(z>0\), set \(y=z/(1+z^q)^b\). We make the substitution \(t=s/(1+s^q)^b\), for which \(1-t^q=(1+s^q)^{-1}\) and \(dt/ds=(1+s^q)^{-b-1}\).
    By termwise integration of \cref{eq:model-H-series}, we obtain
    \[
        yH_{a,b}(y^q)
        =\int_0^y(1-t^q)^{-a}\,dt
        =\int_0^z(1+s^q)^{-a^*}\,ds
        =zH_{a^*,b}(-z^q) =: x.
    \]
    By \cref{eq:model-Psi-definition,eq:model-inverse-identities}, we have \(V_{a,b}(x^q)=y^q\) and \(V_{a^*,b}(-x^q)=-z^q\), while \cref{eq:model-S-definition} gives \(S_{a,b}(x^q)=y/x\) and \(S_{a^*,b}(-x^q)=z/x\).
    Since \(x,z>0\) and \(0<y<1\), all the powers below are taken in the usual real sense. Using \(y/z=(1+z^q)^{-b}\) and \(1-y^q=(1+z^q)^{-1}\) in \cref{def:normalised-model-family}, we obtain
    \[
        G_{a,b,\varepsilon,d}(x^q)
        =\left(\frac{y}{x}\right)^\varepsilon(1-y^q)^d
        =\left(\frac{z}{x}\right)^\varepsilon(1+z^q)^{-b\varepsilon-d}
        =G_{a^*,b,\varepsilon,-b\varepsilon-d}(-x^q).
    \]
    As \(z\to0^+\), we have \(x\to0^+\). Both sides of \cref{eq:model-duality} are holomorphic near \(w=0\), so the identity theorem proves their equality throughout a neighbourhood of \(0\). Finally, replacing \(w\) by \(-w\) multiplies the coefficient of \(w^n\) by \((-1)^n\), which does not change the radius of convergence.
\end{proof}

We now determine when \(G_{a,b,\varepsilon,d}\) is constant and when \(h_{a,b,\varepsilon,d}\) extends holomorphically to a neighbourhood of \(0\).

\begin{lemma}\label{lem:model-origin-criterion}
    Let \(b>0\) and \(a,\varepsilon,d\in\mathbb R\), with \(q=1/b\). The function \(G_{a,b,\varepsilon,d}\) is identically \(1\) near \(0\) if and only if
    \begin{equation}\label{eq:model-constant-cases}
        (\varepsilon,d)=(0,0),
        \quad\text{or}\quad
        a=0,\ d=0,
        \quad\text{or}\quad
        a=1+b,\ d=-b\varepsilon.
    \end{equation}
    The function \(h_{a,b,\varepsilon,d}\) extends holomorphically to a neighbourhood of \(0\) if and only if \((a,b,\varepsilon,d)\) satisfies the origin criterion.
    The existence of this extension is independent of the logarithm of \(x\) used to define \(h_{a,b,\varepsilon,d}\).
\end{lemma}

\begin{proof}
    For simplicity, we write \(G=G_{a,b,\varepsilon,d}\) and \(h=h_{a,b,\varepsilon,d}\). By \cref{lem:model-taylor-coefficients}, we have \(G'(0)=-\varepsilon ab/(1+b)-d\). We also need the next two derivatives when \(G'(0)=0\), that is, when \(d=-\varepsilon ab/(1+b)\). The defining series \cref{eq:model-H-series} gives
    \[
        H_{a,b}(v)
        =1+\frac{ab}{1+b}v
        +\frac{a(a+1)b}{2(b+2)}v^2
        +\frac{a(a+1)(a+2)b}{6(b+3)}v^3+O(v^4).
    \]
    Substituting this expansion and \(d=-\varepsilon ab/(1+b)\) into \cref{eq:model-taylor-coefficients} for \(n=2\) and \(n=3\), we obtain
    \begin{equation}\label{eq:model-derivatives-linear-cancellation}
        G''(0)=\frac{\varepsilon ab(1+b-a)}{(1+b)^2(b+2)},
        \qquad
        G'''(0)=\frac{4\varepsilon ab(1+b-a)(1+b-2a)}{(1+b)^3(b+3)}.
    \end{equation}

    Suppose first that \(G\equiv1\). Then \(G'(0)=G''(0)=0\), so \(d=-\varepsilon ab/(1+b)\) and \(\varepsilon a(1+b-a)=0\). These are precisely the alternatives in \cref{eq:model-constant-cases}. Conversely, \(\varepsilon=d=0\) gives \(G\equiv1\) by \cref{def:normalised-model-family}. When \(a=0\), \cref{eq:model-H-series,eq:model-Psi-definition,eq:model-S-definition} give \(H_{0,b}=S_{0,b}=1\) and \(V_{0,b}(w)=w\). Together with \cref{lem:model-duality}, this gives
    \[
        G_{0,b,\varepsilon,d}(w)=(1-w)^d,
        \qquad
        G_{1+b,b,\varepsilon,d}(w)=(1+w)^{-b\varepsilon-d}.
    \]
    The remaining two alternatives in \cref{eq:model-constant-cases} therefore also give \(G\equiv1\).

    Suppose now that \(h\) extends holomorphically through \(0\). By the condition on the exponents in \cref{subsec:complex-analytic-tools} and \(G(0)=1\), we have \(\varepsilon\in\{0,1,2,\ldots\}\). Moreover, for every \(n\geq1\) with \([w^n]G(w)\neq0\), \(nq\) is a positive integer.
    If \(G\equiv1\), \cref{item:origin-constant} of the origin criterion holds. Suppose therefore that \(G\) is nonconstant. If \(G'(0)\neq0\), then \(q\) is a positive integer, as in \cref{item:origin-integer}. If \(G'(0)=0\), \cref{eq:model-constant-cases,eq:model-derivatives-linear-cancellation} show that \(G''(0)\neq0\), so \(2q\) is a positive integer. Either \(q\) is an integer, giving \cref{item:origin-integer}, or \(3q\) is not an integer, which requires \(G'''(0)=0\). In the latter case, \cref{eq:model-derivatives-linear-cancellation} and \(G''(0)\neq0\) imply \(2a=1+b\), while \(G'(0)=0\) gives \(2d=-b\varepsilon\). This is \cref{item:origin-symmetry}.

    Conversely, suppose that \((a,b,\varepsilon,d)\) satisfies the origin criterion. Then \(\varepsilon\) is a nonnegative integer. Under \cref{item:origin-integer}, \(x^\varepsilon G(x^q)\) is holomorphic near \(0\). Under \cref{item:origin-constant}, it is simply \(x^\varepsilon\). Under \cref{item:origin-symmetry}, \cref{lem:model-duality} gives \(G(w)=G(-w)\), so all nonzero Taylor coefficients of \(G\) have even degree. Since \(2q\) is a positive integer, \(h\) again satisfies the condition on the exponents in \cref{subsec:complex-analytic-tools}. In all three cases the resulting power series is independent of the chosen logarithm.
\end{proof}

%% file: 31-analytic-continuation.tex
\section{Radii of convergence of the model family}\label{sec:radius}

To prove \cref{thm:main} for \(h_{a,b,\varepsilon,d}(x)=x^\varepsilon G_{a,b,\varepsilon,d}(x^{1/b})\), we first determine the radius of convergence of the Taylor series of \(G_{a,b,\varepsilon,d}\) at \(0\).

\begin{proposition}\label{prop:model-radius}
    Let \(b>0\) and \(a,\varepsilon,d\in\mathbb R\). With \(\mathcal D_{a,b,\varepsilon,d}\) as in \cref{eq:radius-retained-distances}, the radius of convergence of the Taylor series of \(G_{a,b,\varepsilon,d}\) at \(w=0\) is
    \begin{equation}\label{eq:main-radius-formula}
        \rho_{a,b,\varepsilon,d}=\left(\min\mathcal D_{a,b,\varepsilon,d}\right)^{1/b},
        \qquad \min\varnothing=+\infty.
    \end{equation}
    In particular, \(G_{a,b,\varepsilon,d}\) is entire precisely when \(\mathcal D_{a,b,\varepsilon,d}=\varnothing\). The Taylor series of \(w\mapsto G_{a,b,\varepsilon,d}(-w)\) at \(0\) has the same radius of convergence.
\end{proposition}

We prove \cref{prop:model-radius} by continuing \(G_{a,b,\varepsilon,d}\) analytically and determining its possible singularities. In \cref{subsec:boundary-convergence}, the local expansions determine convergence on the circle and the radii of convergence at finite \(A_{a,b}\) and \(A_{a^*,b}\) for \(h_{a,b,\varepsilon,d}\) and its hyperbolic counterpart, respectively. In \cref{subsec:positive-centre-radii}, we compute the radius of convergence at each \(x_0\in(0,A_{a,b})\).

\subsection{Analytic continuation of the normalised model family}\label{subsec:analytic-continuation}

Throughout this subsection, we assume \(b>0\) and \(0<a<1+b\), unless a wider range is stated. We write \(a^* \coloneqq 1+b-a\).
We first extend \(H_{a,b}\) holomorphically from \(\mathbb D\) to \(\mathbb C\setminus[1,\infty)\) and use this continuation to construct a domain on which \(\Psi_{a,b}\) has a holomorphic inverse.

\begin{lemma}\label{lem:model-H-integral}
    For \(a\in\mathbb R\) and \(b>0\), the function \(H_{a,b}\) extends holomorphically to \(\mathbb C\setminus[1,\infty)\) by
        \begin{equation}\label{eq:model-H-integral}
            H_{a,b}(v)=b\int_0^1t^{b-1}(1-vt)^{-a}\,dt.
        \end{equation}
        On this domain, \cref{eq:model-H-conjugation} continues to hold. Consequently, the function \(r_{a,b}\) defined in \cref{eq:model-r-definition} extends holomorphically to \(\mathbb C\setminus\bigl((-\infty,0]\cup[1,\infty)\bigr)\), where \cref{eq:model-r-derivative,eq:model-r-conjugation} continue to hold.
\end{lemma}

\begin{proof}
    On each compact subset of \(\mathbb C\setminus[1,\infty)\), the quantity \(|1-vt|\) is bounded away from zero uniformly for \(t\in[0,1]\). The integrand in \cref{eq:model-H-integral} and its derivatives with respect to \(v\) are therefore bounded by constant multiples of the integrable function \(t^{b-1}\). Consequently, the integral is holomorphic.
    For \(|v|<1\), we may integrate the binomial series term by term to obtain
    \[
        b\int_0^1t^{b-1}(1-vt)^{-a}\,dt
        =\sum_{n=0}^{\infty}\frac{(a)_n b}{n!(b+n)}v^n
        =H_{a,b}(v),
    \]
    by \cref{eq:model-H-series}. The function \(v\mapsto\overline{H_{a,b}(\overline v)}\) is holomorphic on \(\mathbb C\setminus[1,\infty)\) and agrees with \(H_{a,b}\) on \(\mathbb D\), so \cref{eq:model-H-conjugation} holds throughout this domain. Substitution into \cref{eq:model-r-definition} extends \(r_{a,b}\) holomorphically to \(\mathbb C\setminus\bigl((-\infty,0]\cup[1,\infty)\bigr)\), and \cref{eq:ca-power-conjugation} gives \cref{eq:model-r-conjugation} there.
\end{proof}

To continue the power of \(H_{a,b}\) in \cref{eq:model-Psi-definition}, we need to know that \(H_{a,b}\) has no zeros. The following representation proves this and provides the estimates needed to determine the image of \(\Psi_{a,b}\).

\begin{lemma}\label{lem:model-positive-representation}
    Define
    \begin{equation}\label{eq:model-beta-measure}
        d\mu_{a,b}(t) \coloneqq \frac{t^{a^*-1}(1-t)^{a-1}}{B(a^*,a)}\,dt,
        \qquad 0<t<1.
    \end{equation}
    This is a positive probability measure, and
    \begin{equation}\label{eq:model-positive-representation}
        H_{a,b}(v)=(1-v)^{1-a}J_{a,b}(v),
        \qquad
        J_{a,b}(v) \coloneqq \int_0^1\frac{d\mu_{a,b}(t)}{1-vt},
        \qquad v\in\mathbb C\setminus[1,\infty).
    \end{equation}
    Moreover, for \(v\in\mathbb H\),
    \begin{equation}\label{eq:model-positive-imaginary-parts}
        \operatorname{Im}J_{a,b}(v)>0,
        \qquad
        \operatorname{Im}\bigl(H_{a,b}(v)(1-v)^a\bigr)<0.
    \end{equation}
    In particular, \(H_{a,b}\) has no zeros on the simply connected domain \(\mathbb C\setminus[1,\infty)\).
\end{lemma}

\begin{proof}
    The assumptions \(a,a^*>0\) ensure that the density in \cref{eq:model-beta-measure} is integrable and integrates to \(1\).
    For \(|v|<1\), the geometric series for \((1-vt)^{-1}\) converges uniformly for \(t\in(0,1)\). Termwise integration therefore gives
    \[
        J_{a,b}(v)
        =\int_0^1\frac{d\mu_{a,b}(t)}{1-vt}
        =\sum_{n=0}^{\infty}v^n\int_0^1t^n\,d\mu_{a,b}(t)
        =:\sum_{n=0}^{\infty}M_nv^n.
    \]
    The coefficients \(M_n\) satisfy, for $n \geq 1$,
    \[
        M_0=1,
        \qquad
        (b+n)M_n=(a^*+n-1)M_{n-1},
    \]
    so that
    \[
        v(1-v)J_{a,b}'(v)+(b-a^*v)J_{a,b}(v)=b.
    \]
    Hence \(\smash[t]{\widetilde H}(v) \coloneqq (1-v)^{1-a}J_{a,b}(v)\) satisfies \(b\smash[t]{\widetilde H}(v)+v\smash[t]{\widetilde H'}(v)=b(1-v)^{-a}\) and \(\smash[t]{\widetilde H}(0)=1\). Comparing Taylor coefficients gives \(\smash[t]{\widetilde H}=H_{a,b}\)
    near \(0\), and hence throughout \(\mathbb C\setminus[1,\infty)\),
    which proves \cref{eq:model-positive-representation}.

    For \(v\in\mathbb H\) and \(0<t<1\), the imaginary part of \((1-vt)^{-1}\) is positive. Integration therefore gives \(\operatorname{Im}J_{a,b}(v)>0\). By conjugation, the imaginary part is negative on the lower half-plane, and \(J_{a,b}(v)>0\) for real \(v<1\). Thus \(J_{a,b}\), and consequently \(H_{a,b}\), has no zeros on \(\mathbb C\setminus[1,\infty)\). Finally, \cref{eq:model-positive-representation} gives
    \[
        \operatorname{Im}\bigl(H_{a,b}(v)(1-v)^a\bigr)
        =\int_0^1\operatorname{Im}\frac{1-v}{1-vt}\,d\mu_{a,b}(t)
        =-\operatorname{Im}v\int_0^1\frac{1-t}{|1-vt|^2}\,d\mu_{a,b}(t)<0,
    \]
    which proves \cref{eq:model-positive-imaginary-parts}.
\end{proof}

By \cref{lem:model-positive-representation,eq:ca-logarithm-primitive}, the normalised logarithm \(\log H_{a,b}\) extends to \(\mathbb C\setminus[1,\infty)\). The same construction applies to \(r_{a,b}\) on \(\mathbb C\setminus\bigl((-\infty,0]\cup[1,\infty)\bigr)\), with the normalisation \(\log r_{a,b}(1/2)=\operatorname{Log}(r_{a,b}(1/2))\in\mathbb R\). By \cref{eq:model-positive-representation,eq:model-r-definition} and uniqueness of these logarithms, on \(\mathbb H\) we have
\begin{equation}\label{eq:model-continuation-logarithms}
    \log H_{a,b}(v)=(1-a)\operatorname{Log}(1-v)+\operatorname{Log}J_{a,b}(v),
    \qquad
    \log r_{a,b}(v)=b\operatorname{Log}v+\log H_{a,b}(v).
\end{equation}
We therefore continue \(\Psi_{a,b}\) by
\begin{equation}\label{eq:model-Psi-continuation}
    \Psi_{a,b}(v)=vH_{a,b}(v)^q
    =\exp\bigl(q\log r_{a,b}(v)\bigr),
    \qquad v\in\mathbb H.
\end{equation}
We next determine the limits of \(r_{a,b}(v)\) as \(v\) approaches a real point from the upper half-plane.

\begin{lemma}\label{lem:model-real-axis-limits}
    For each \(s\in\mathbb R\setminus\{0,1\}\), the restriction \(r_{a,b}|_{\mathbb H}\) has a holomorphic continuation to a neighbourhood of \(s\). In particular, the limits
    \[
        r_{a,b}(s+i0) \coloneqq \lim_{\eta\downarrow0}r_{a,b}(s+i\eta),
        \qquad s\in\mathbb R\setminus\{0,1\},
    \]
    exist and are finite. For \(0<s<1\), we have \(r_{a,b}(s)>0\) and \(r_{a,b}'(s)>0\). For \(s>0\), we have
    \begin{equation}\label{eq:model-negative-boundary}
        r_{a,b}(-s^q+i0)=e^{i\pi b}\int_0^s(1+u^q)^{-a}\,du,
    \end{equation}
    as well as
    \[
        \operatorname{Im}\log r_{a,b}(-s^q+i0)=\pi b,
        \qquad
        \Psi_{a,b}(-s^q+i0)=-\left(\int_0^s(1+u^q)^{-a}\,du\right)^q<0.
    \]
\end{lemma}

\begin{proof}
    Fix \(s\in\mathbb R\setminus\{0,1\}\) and a disk \(D\) centred at \(s\) with \(0,1\notin D\). The functions \(z\mapsto z\) and \(z\mapsto1-z\) have no zeros on \(D\). By \cref{eq:ca-logarithm-primitive}, the restrictions of \(z^{b-1}\) and \((1-z)^{-a}\) to \(D\cap\mathbb H\) therefore have unique holomorphic extensions \(F_1,F_2\) to \(D\). For \(v_0\in D\cap\mathbb H\), the function
    \[
        R_s(v) \coloneqq r_{a,b}(v_0)+b\int_{v_0}^v F_1(z)F_2(z)\,dz,
        \qquad v\in D,
    \]
    is holomorphic on \(D\). By \cref{eq:model-r-derivative}, \(R_s'=r_{a,b}'\) on \(D\cap\mathbb H\), and \(R_s(v_0)=r_{a,b}(v_0)\). Thus \(R_s=r_{a,b}\) on \(D\cap\mathbb H\), and
    \[
        r_{a,b}(s+i0)=\lim_{\eta\downarrow0}r_{a,b}(s+i\eta)=R_s(s).
    \]
    For \(s>1\), fix a piecewise \(C^1\) path \(\mathcal C_s\) from \(1/2\) to \(s\) whose interior lies in \(\mathbb H\). Integrating \cref{eq:model-r-derivative} and using the continuation at \(s\), we obtain
    \begin{equation}\label{eq:model-r-boundary-integral}
        r_{a,b}(s+i0)
        =r_{a,b}(1/2)+b\int_{\mathcal C_s}z^{b-1}(1-z)^{-a}\,dz.
    \end{equation}
    For \(0<s<1\), we have
    \[
        r_{a,b}(s)=s^bH_{a,b}(s)>0,
        \qquad
        r_{a,b}'(s)=bs^{b-1}(1-s)^{-a}>0.
    \]
    For \(s>0\), \cref{eq:ca-power-boundary-values} gives \(\operatorname{Log}(-s^q+i0)=q\log s+i\pi\). Using \cref{eq:model-r-definition,eq:model-H-integral}, we obtain
    \[
        r_{a,b}(-s^q+i0)
        =e^{i\pi b}sH_{a,b}(-s^q) =e^{i\pi b}bs\int_0^1t^{b-1}(1+s^qt)^{-a}\,dt =e^{i\pi b}\int_0^s(1+u^q)^{-a}\,du.
    \]
    Since \(H_{a,b}(x)>0\) for \(x<1\) and \(\log H_{a,b}(0)=0\), \cref{eq:model-continuation-logarithms} gives
    \[
        \operatorname{Im}\log r_{a,b}(-s^q+i0)
        =b\pi+\operatorname{Im}\log H_{a,b}(-s^q)
        =b\pi.
    \]
    Consequently, \cref{eq:model-Psi-continuation} and \(qb=1\) give
    \[
        \Psi_{a,b}(-s^q+i0)
        =\exp\bigl(q\log r_{a,b}(-s^q+i0)\bigr)
        =-\left(\int_0^s(1+u^q)^{-a}\,du\right)^q<0,
    \]
    which concludes the proof.
\end{proof}

We now determine the image of each of the three intervals of \(\mathbb R\setminus\{0,1\}\) under \(s\mapsto r_{a,b}(s+i0)\). In \cref{subsec:positive-centre-radii} we use reflection across the line containing each image.

\begin{corollary}\label{cor:model-real-interval-images}
    Let \(a\in\mathbb R\) and \(b>0\). For each interval \(I\) among \((-\infty,0)\), \((0,1)\) and \((1,\infty)\), the map \(s\mapsto r_{a,b}(s+i0)\) is injective on \(I\) and its image lies on the line \(\Lambda_I\), where \(\Lambda_{(-\infty,0)}=e^{i\pi b}\mathbb R\), \(\Lambda_{(0,1)}=\mathbb R\) and \(\Lambda_{(1,\infty)}=r_{a,b}(2+i0)+e^{i\pi a}\mathbb R\).
    As \(s\) decreases from \(0\) to \(-\infty\), \(r_{a,b}(s+i0)\) traces the open line segment from \(0\) to \(C_{a,b}=e^{i\pi b}A_{a^*,b}\) if \(a>b\), and the open ray from \(0\) in the direction \(e^{i\pi b}\) if \(a\leq b\). As \(s\) increases from \(0\) to \(1\), \(r_{a,b}(s)\) increases from \(0\) to \(A_{a,b}\).
    For the third interval we have
    \[
        \{r_{a,b}(s+i0):s>1\}=
        \begin{cases}
            \{(1-t)A_{a,b}+tC_{a,b}:0<t<1\}, & b<a<1,         \\
            A_{a,b}+e^{i\pi a}(0,\infty),    & a<1,\ a\leq b, \\
            C_{a,b}-e^{i\pi a}(0,\infty),    & a\geq1,\ a>b,  \\
            \Lambda_{(1,\infty)},            & 1\leq a\leq b.
        \end{cases}
    \]
\end{corollary}

\begin{proof}
    The construction of \(R_s\) and the calculation of \cref{eq:model-negative-boundary} in the proof of \cref{lem:model-real-axis-limits} use only \cref{lem:model-H-integral,eq:model-r-derivative,eq:ca-power-boundary-values}, which hold for every \(a\in\mathbb R\) and \(b>0\). Thus the boundary values exist throughout this range, and
    \begin{equation}\label{eq:model-real-axis-tangents}
        \frac{d}{ds}r_{a,b}(s+i0)=b|s|^{b-1}|1-s|^{-a}
        \begin{cases}
            e^{i\pi(b-1)}, & s<0,   \\
            1,             & 0<s<1, \\
            e^{i\pi a},    & s>1.
        \end{cases}
    \end{equation}
    For \(s_1<s_2\) in the same interval, integrating \cref{eq:model-real-axis-tangents} gives \(r_{a,b}(s_2+i0)-r_{a,b}(s_1+i0)\) as a positive multiple of the corresponding factor \(e^{i\pi(b-1)}\), \(1\) or \(e^{i\pi a}\). In particular, \(s\mapsto r_{a,b}(s+i0)\) is injective on each interval. For \(s\in(0,1)\), integration from \(0\) gives \(r_{a,b}(s)=b\int_0^s t^{b-1}(1-t)^{-a}\,dt\), which increases to \(A_{a,b}\) as \(s\uparrow1\). On the negative real axis, substituting \(u^q=t/(1-t)\) in \cref{eq:model-negative-boundary} gives
    \[
        \lim_{s\to\infty}|r_{a,b}(-s^q+i0)|
        =\int_0^\infty(1+u^q)^{-a}\,du
        =b\int_0^1t^{b-1}(1-t)^{a-b-1}\,dt=A_{a^*,b}.
    \]
    The limit is infinite when \(a\leq b\).
    For \(s>1\), integrating \cref{eq:model-real-axis-tangents} gives
    \[
        r_{a,b}(s+i0)=r_{a,b}(2+i0)+e^{i\pi a}b\int_2^s t^{b-1}(t-1)^{-a}\,dt.
    \]
    The integral has a finite limit as \(s\downarrow1\) precisely when \(a<1\), and as \(s\to\infty\) precisely when \(a>b\). To identify the two finite limits of \(r_{a,b}\) when they exist, we integrate \(r_{a,b}'\) along upper semicircles. On \(|v-1|=\delta\), we have \(|r_{a,b}'(v)|=O(\delta^{-a})\). Hence for \(a<1\),
    \(r_{a,b}(1+\delta+i0)-r_{a,b}(1-\delta)=O(\delta^{1-a})\to0\) as \(\delta\downarrow0\), giving the limit \(A_{a,b}\). On \(|v|=R\), we have \(|r_{a,b}'(v)|=O(R^{b-a-1})\). Hence for \(a>b\),
    \(r_{a,b}(R+i0)-r_{a,b}(-R+i0)=O(R^{b-a})\to0\) as \(R\to\infty\), giving the limit \(C_{a,b}\).
\end{proof}

We now determine the limits of \(r_{a,b}(v)\) as \(v\) approaches \(0\), \(1\) or \(\infty\) in \(\mathbb H\). At \(0\), \cref{eq:model-r-definition,eq:model-H-series} give \(r_{a,b}(v)=v^b(1+O(v))\to0\) for every \(a\in\mathbb R\) and \(b>0\). The estimates at \(1\) and \(\infty\) will also be used to determine the image of \(\Psi_{a,b}\).

\begin{lemma}\label{lem:model-boundary-asymptotics}
    Let \(a\in\mathbb R\) and \(b>0\). As \(v\to1\) from \(\mathbb H\),
    \begin{equation}\label{eq:model-boundary-at-one}
        r_{a,b}(v)=
        \begin{cases}
            \displaystyle A_{a,b}-\frac{b}{1-a}(1-v)^{1-a}\bigl(1+O(1-v)\bigr), & a<1, \\
            -b\operatorname{Log}(1-v)+O(1),                                     & a=1, \\
            \displaystyle\frac{b}{a-1}(1-v)^{1-a}\bigl(1+o(1)\bigr),            & a>1.
        \end{cases}
    \end{equation}
    The estimates hold uniformly as \(v\to1\) with \(\operatorname{Im}v\geq0\). At real points, all values are understood as limits from \(\mathbb H\).
\end{lemma}

\begin{proof}
    For \(v\in\mathbb H\) near \(1\), we have \(v^{b-1}=1+O(1-v)\). Suppose first that \(a<1\). Since \(r_{a,b}(s)\to0\) as \(s\downarrow0\), integration of \cref{eq:model-r-derivative} along \((0,1)\) gives
    \[
        \lim_{s\uparrow1}r_{a,b}(s)
        =b\int_0^1t^{b-1}(1-t)^{-a}\,dt
        =bB(b,1-a)=A_{a,b}.
    \]
    We then have
    \[
        \begin{aligned}
            r_{a,b}(v)
             & =A_{a,b}-b\int_v^1z^{b-1}(1-z)^{-a}\,dz =A_{a,b}-b(1-v)^{1-a}\int_0^1(1-t(1-v))^{b-1}t^{-a}\,dt                     \\
             & =A_{a,b}-b(1-v)^{1-a}\int_0^1\bigl(1+O(1-v)\bigr)t^{-a}\,dt  =A_{a,b}-\frac{b}{1-a}(1-v)^{1-a}\bigl(1+O(1-v)\bigr).
        \end{aligned}
    \]
    The first equality follows from \cref{eq:model-r-derivative} on \((0,1)\), and the second uses the substitution \(z=1-t(1-v)\). For \(0<\delta<1\), the resulting integral over \(t\) is holomorphic on \(|v-1|<\delta\), since its integrand is bounded by a constant multiple of \(t^{-a}\). The identity theorem therefore extends this representation to \(\{|v-1|<\delta\}\setminus[1,\infty)\). The third equality follows from \cref{eq:ca-power-taylor}, with \((1-t(1-v))^{b-1}=1+O(1-v)\) uniformly for \(t\in[0,1]\).
    This proves the case \(a<1\) in \cref{eq:model-boundary-at-one}.

    When \(a=1\), we have
    \[
        r_{a,b}(v)
        =r_{a,b}(1/2)+b\int_{1/2}^v\frac{z^{b-1}}{1-z}\,dz
        =r_{a,b}(1/2)-b\operatorname{Log}\bigl(2(1-v)\bigr)
        +b\int_{1/2}^v\frac{z^{b-1}-1}{1-z}\,dz.
    \]
    The first two equalities use \cref{eq:model-r-derivative,eq:ca-power-primitives}. The quotient \((z^{b-1}-1)/(1-z)\) extends holomorphically through \(z=1\), so its integral is bounded near \(1\), which proves the case \(a=1\) in \cref{eq:model-boundary-at-one}.

    For \(a>1\), similarly, we find that
    \[
        \begin{aligned}
            r_{a,b}(v)
             & =r_{a,b}(1/2)+b\int_{1/2}^v z^{b-1}(1-z)^{-a}\,dz  \\
             & =\frac{b}{a-1}(1-v)^{1-a}
            +b\int_{1/2}^v(z^{b-1}-1)(1-z)^{-a}\,dz+O(1)          \\
             & =\frac{b}{a-1}(1-v)^{1-a}+o\bigl(|1-v|^{1-a}\bigr)
            =\frac{b}{a-1}(1-v)^{1-a}\bigl(1+o(1)\bigr).
        \end{aligned}
    \]
    Indeed, we estimate the integral in the second equality along an arc of \(|z-1|=1/2\) from \(1/2\) in the upper half-plane, followed by a radial segment ending at \(v\). Since \(|z^{b-1}-1|\leq C|1-z|\) for \(|z-1|\leq1/2\), and the arc has length at most \(\pi/2\), we obtain
    \[
        \left|\int_{1/2}^v(z^{b-1}-1)(1-z)^{-a}\,dz\right|
        \leq C\left(1+\int_{|1-v|}^{1/2}t^{1-a}\,dt\right)
        =o\bigl(|1-v|^{1-a}\bigr),
    \]
    with a constant independent of \(v\). Both estimates are uniform for \(v\in\mathbb H\) with \(0<|v-1|<1/2\), and remain valid in the limits from \(\mathbb H\) at real points.
\end{proof}

For every \(a\in\mathbb R\) and \(b>0\), the transformation \(u=v/(v-1)\) exchanges \(1\) and infinity and gives
\begin{equation}\label{eq:model-r-duality}
    r_{a,b}(v)=e^{i\pi b}r_{a^*,b}\left(\frac{v}{v-1}\right),
    \qquad v\in\mathbb H.
\end{equation}
Indeed, for \(s<0\) both sides extend holomorphically through \(s\) from \(\mathbb H\). Their values there have the same derivative \(be^{i\pi(b-1)}|s|^{b-1}(1-s)^{-a}\) by \cref{eq:model-real-axis-tangents,eq:model-r-derivative}, and both tend to \(0\) as \(s\uparrow0\). The identity theorem gives \cref{eq:model-r-duality} throughout \(\mathbb H\).
For \(v\in\mathbb H\), we have \(\operatorname{Im}u<0\) and \(1-u=(1-v)^{-1}\). Since \cref{eq:model-boundary-at-one} also holds from the lower half-plane by \cref{eq:model-r-conjugation}, applying it with \(a^*\) in place of \(a\) gives, as \(|v|\to\infty\) in \(\mathbb H\),
\begin{equation}\label{eq:model-boundary-at-infinity}
    r_{a,b}(v)=
    \begin{cases}
        \displaystyle A_{a^*,b}e^{i\pi b}+\frac{be^{i\pi a}}{b-a}v^{b-a}\bigl(1+O(v^{-1})\bigr), & a>b, \\
        be^{i\pi a}\operatorname{Log}v+O(1),                                                     & a=b, \\
        \displaystyle\frac{be^{i\pi a}}{b-a}v^{b-a}\bigl(1+o(1)\bigr),                           & a<b.
    \end{cases}
\end{equation}
This holds uniformly as \(|v|\to\infty\) with \(\operatorname{Im}v\geq0\), with real values understood as limits from \(\mathbb H\).
Thus, for \(a\in\mathbb R\) and \(b>0\), the limits in \(\mathbb C\cup\{\infty\}\), taken with \(v\in\mathbb H\), are
\begin{equation}\label{eq:model-boundary-limits}
    \lim_{v\to0}r_{a,b}(v)=0,\qquad
    \lim_{v\to1}r_{a,b}(v)=
    \begin{cases}
        A_{a,b}, & a<1,    \\
        \infty,  & a\geq1,
    \end{cases}
    \qquad
    \lim_{|v|\to\infty}r_{a,b}(v)=
    \begin{cases}
        C_{a,b}, & a>b,     \\
        \infty,  & a\leq b.
    \end{cases}
\end{equation}

By \cref{eq:intro-generalised-pi,eq:intro-candidate-distances}, \(A_{a,b}=bB(b,1-a)\) for \(a<1\), and \(L_{a,b}=2\pi/B(a,a^*)\) for \(0<a<1+b\). For \(0<a<1\), Euler's reflection formula gives \(bB(b,1-a)B(a,a^*)=\pi/\sin(\pi a)\). Applying this identity at \(a\), and then at \(a^*=1+b-a\) when \(b<a<1+b\), we obtain
\begin{equation}\label{eq:radius-sine-relations}
    \begin{aligned}
        L_{a,b} & = 2A_{a,b}\sin(\pi a),                &  & 0<a<1,   \\
        L_{a,b} & = 2A_{a^*,b}\sin\bigl(\pi(a-b)\bigr), &  & b<a<1+b.
    \end{aligned}
\end{equation}

We now give an equation for the line containing the boundary values \(r_{a,b}(s+i0)\), \(s>1\), and determine the range of \(\operatorname{Im}\log r_{a,b}(s+i0)\).

\begin{lemma}\label{lem:model-boundary-line}
    For real \(s>1\), we have
    \begin{equation}\label{eq:model-boundary-line}
        \operatorname{Re}\bigl(e^{-i\pi(a-1/2)}r_{a,b}(s+i0)\bigr)=\frac{L_{a,b}}{2},
        \qquad
        \frac{d}{ds}\bigl(e^{-i\pi(a-1/2)}r_{a,b}(s+i0)\bigr)
        =ib s^{b-1}(s-1)^{-a}.
    \end{equation}
    The function \(s\mapsto\operatorname{Im}\log r_{a,b}(s+i0)\) is strictly increasing and has image
    \begin{equation}\label{eq:model-boundary-argument-interval}
        I_{a,b} \coloneqq (\psi_-,\psi_+),
        \qquad
        \psi_- \coloneqq \max\{0,\pi(a-1)\},
        \qquad
        \psi_+ \coloneqq \min\{\pi b,\pi a\}.
    \end{equation}
\end{lemma}

\begin{proof}
    For \(s>1\), \cref{eq:model-real-axis-tangents} gives the second identity in \cref{eq:model-boundary-line}, so the real part in the first identity is constant in \(s\). When \(0<a<1\), \cref{eq:model-boundary-at-one,eq:radius-sine-relations} give
    \begin{equation}\label{eq:model-boundary-line-constant}
        \begin{aligned}
            \operatorname{Re}\bigl(e^{-i\pi(a-1/2)}r_{a,b}(s+i0)\bigr)
             & =\lim_{t\downarrow1}\operatorname{Re}\bigl(e^{-i\pi(a-1/2)}r_{a,b}(t+i0)\bigr)
            =\operatorname{Re}\bigl(e^{-i\pi(a-1/2)}A_{a,b}\bigr)                             \\
             & =A_{a,b}\cos\bigl(\pi(a-1/2)\bigr)=A_{a,b}\sin(\pi a)=\frac{L_{a,b}}2.
        \end{aligned}
    \end{equation}
    For fixed \(b>0\) and \(s>1\), the first and last expressions in \cref{eq:model-boundary-line-constant} are real analytic in \(a\) on \((0,1+b)\). Indeed, \cref{eq:model-H-integral} at \(v=1/2\) is entire in \(a\). The integral in \cref{eq:model-r-boundary-integral} is entire in \(a\) as well, since \(\mathcal C_s\) is fixed and avoids \(0\) and \(1\). The beta integral defining \(L_{a,b}\) is real analytic and positive on \((0,1+b)\). The identity theorem for real-analytic functions therefore proves the first identity in \cref{eq:model-boundary-line} for every \(0<a<1+b\).
    Since \(L_{a,b}>0\), \cref{eq:model-boundary-line} gives
    \[
        \frac{d}{ds}\operatorname{Im}\log r_{a,b}(s+i0)
        =\operatorname{Im}\frac{r_{a,b}'(s+i0)}{r_{a,b}(s+i0)}
        =\frac{b s^{b-1}(s-1)^{-a}L_{a,b}}{2|r_{a,b}(s+i0)|^2}>0.
    \]
    The positive real part in \cref{eq:model-boundary-line}, together with \cref{eq:model-positive-representation,eq:model-continuation-logarithms}, gives
    \[
        \operatorname{Im}\log r_{a,b}(s+i0)
        =\pi(a-1/2)+\operatorname{Arg}\bigl(e^{-i\pi(a-1/2)}r_{a,b}(s+i0)\bigr)
        \in((a-1)\pi,a\pi).
    \]
    Finally, \cref{eq:model-boundary-at-one,eq:model-boundary-at-infinity} give
    \[
        \lim_{s\downarrow1}\operatorname{Im}\log r_{a,b}(s+i0) =\max\{0,\pi(a-1)\}=\psi_-, \qquad
        \lim_{s\to\infty}\operatorname{Im}\log r_{a,b}(s+i0)
        =\min\{\pi b,\pi a\}=\psi_+.
    \]
    Strict monotonicity and continuity therefore prove \cref{eq:model-boundary-argument-interval}.
\end{proof}

We can now describe the image of \(\Psi_{a,b}\). We define
\begin{equation}\label{eq:model-continuation-domain}
    D_{a,b} \coloneqq \left\{te^{i\theta}:t>0,\ \theta\in(0,\pi),\
    \left(b\theta\notin I_{a,b}\ \text{or}\
    t^b\cos\bigl(b\theta-\pi(a-1/2)\bigr)<\frac{L_{a,b}}2\right)\right\}.
\end{equation}
We determine the boundary of \(D_{a,b}\) in \(\mathbb H\) and relate it to the limits \(\Psi_{a,b}(s+i0)\) for \(s>1\).

\begin{lemma}\label{lem:model-continuation-boundary}
    The set \(D_{a,b}\) is open and connected, and \(\partial D_{a,b}\cap\mathbb H\) is the curve
    \[
        \Gamma_{a,b} \coloneqq \left\{te^{i\theta}:t>0,\ b\theta\in I_{a,b},\
        t^b\cos\bigl(b\theta-\pi(a-1/2)\bigr)=\frac{L_{a,b}}2\right\}
        =\{\Psi_{a,b}(s+i0):s>1\}.
    \]
    Moreover, we have
    \begin{equation}\label{eq:model-continuation-endpoint-limits}
        \begin{aligned}
            \lim_{s\downarrow1}\Psi_{a,b}(s+i0)   & =A_{a,b}^q, &  & a<1,    \\
            \lim_{s\downarrow1}|\Psi_{a,b}(s+i0)| & =+\infty,   &  & a\geq1,
        \end{aligned}
        \qquad
        \begin{aligned}
            \lim_{s\to\infty}\Psi_{a,b}(s+i0)   & =-A_{a^*,b}^q, &  & a>b,     \\
            \lim_{s\to\infty}|\Psi_{a,b}(s+i0)| & =+\infty,      &  & a\leq b.
        \end{aligned}
    \end{equation}
\end{lemma}

\begin{proof}
    For \(s>1\), set \(w=\Psi_{a,b}(s+i0)\). By \cref{eq:model-Psi-continuation}, we can write
    \begin{equation}\label{eq:model-Psi-boundary-polar}
        w
        =\exp\bigl(q\log r_{a,b}(s+i0)\bigr)
        =|r_{a,b}(s+i0)|^q
        e^{iq\operatorname{Im}\log r_{a,b}(s+i0)}.
    \end{equation}
    By \cref{lem:model-boundary-line}, we have \(\operatorname{Im}\log r_{a,b}(s+i0)\in I_{a,b}\subseteq(0,\pi b)\). Thus \(w=te^{i\theta}\), where \(t=|r_{a,b}(s+i0)|^q>0\) and \(\theta=q\operatorname{Im}\log r_{a,b}(s+i0)\in(0,\pi)\), with \(b\theta\in I_{a,b}\).
    Hence \cref{eq:model-boundary-line} gives
    \[
        t^b\cos\bigl(b\theta-\pi(a-1/2)\bigr)
        =\operatorname{Re}\bigl(e^{-i\pi(a-1/2)}r_{a,b}(s+i0)\bigr)
        =\frac{L_{a,b}}2.
    \]
    This proves \(\{\Psi_{a,b}(s+i0):s>1\}\subseteq\Gamma_{a,b}\). For the reverse inclusion, let \(te^{i\theta}\in\Gamma_{a,b}\), with \(t>0\) and \(\theta\in(0,\pi)\). Since \(b\theta\in I_{a,b}\), \cref{lem:model-boundary-line} gives \(s>1\) for which \(\Psi_{a,b}(s+i0)=ue^{i\theta}\), with \(u>0\). By the inclusion just proved, \(ue^{i\theta}\in\Gamma_{a,b}\). The defining equation of \(\Gamma_{a,b}\) then gives \(u^b=t^b\), since \(\cos\bigl(b\theta-\pi(a-1/2)\bigr)>0\). Hence \(u=t\) and \(\Psi_{a,b}(s+i0)=te^{i\theta}\), proving the reverse inclusion.
    Using \cref{eq:model-Psi-boundary-polar,eq:model-boundary-at-one,eq:model-boundary-at-infinity} and the limits of \(\operatorname{Im}\log r_{a,b}(s+i0)\) in \cref{lem:model-boundary-line}, we also obtain \cref{eq:model-continuation-endpoint-limits}.

    Since \(I_{a,b}\subseteq((a-1)\pi,a\pi)\), the cosine is positive for \(b\theta\in I_{a,b}\), and \(t\mapsto t^b\cos\bigl(b\theta-\pi(a-1/2)\bigr)\) is strictly increasing. By continuity, \(D_{a,b}\) is open and \(\partial D_{a,b}\cap\mathbb H\subseteq\Gamma_{a,b}\).
    Conversely, strict monotonicity in \(t\) gives \(\Gamma_{a,b}\subseteq\partial D_{a,b}\), and hence \(\partial D_{a,b}\cap\mathbb H=\Gamma_{a,b}\).
    Finally, the definition of \(D_{a,b}\) gives
    \[
        \{te^{i\theta}:0<t<(L_{a,b}/2)^q,\ \theta\in(0,\pi)\}\subseteq D_{a,b},
    \]
    and \(\lambda te^{i\theta}\in D_{a,b}\) whenever \(te^{i\theta}\in D_{a,b}\) and \(0<\lambda\leq1\). Any two points of \(D_{a,b}\) can therefore be joined by radial segments and an arc in this half-disk, so \(D_{a,b}\) is connected.
\end{proof}

\begin{proposition}\label{prop:model-continuation-domain}
    The map \(\Psi_{a,b}\) is a biholomorphism from \(\mathbb H\) onto \(D_{a,b}\).
\end{proposition}

\begin{proof}
    \noindent\textbf{Step 1: Injectivity and values in the upper half-plane.}
    On the convex strip \(\{\zeta\in\mathbb C:0<\operatorname{Im}\zeta<\pi\}\), define
    $Q(\zeta) \coloneqq q\log r_{a,b}(e^\zeta)
        =\zeta+q\log H_{a,b}(e^\zeta)$,
    where the equality follows from \cref{eq:model-continuation-logarithms} and \(\operatorname{Log}(e^\zeta)=\zeta\). Note that \(\Psi_{a,b}(e^\zeta)=e^{Q(\zeta)}\) for \(0<\operatorname{Im}\zeta<\pi\), by \cref{eq:model-Psi-continuation}. By \cref{eq:model-r-definition,eq:model-r-derivative,eq:model-positive-imaginary-parts}, we can compute
    \[
        Q'(\zeta)=\frac{1}{H_{a,b}(e^\zeta)(1-e^\zeta)^a},
    \]
    and we know that $\operatorname{Im}Q'(\zeta)>0$ by \cref{lem:model-positive-representation}.
    For distinct points \(\zeta_0,\zeta_1\) in the strip, integration along the segment joining them gives
    \[
        \operatorname{Im}\frac{Q(\zeta_1)-Q(\zeta_0)}{\zeta_1-\zeta_0}
        =\int_0^1\operatorname{Im}Q'\bigl(\zeta_0+t(\zeta_1-\zeta_0)\bigr)\,dt>0,
    \]
    so \(Q\) is injective. Moreover, for \(\theta\in(0,\pi)\), the function \(x\mapsto\operatorname{Im}Q(x+i\theta)\) is strictly increasing, and \cref{eq:model-continuation-logarithms,eq:model-H-series} give
    \[
        \operatorname{Im}Q(x+i\theta)
        >\lim_{s\to-\infty}\operatorname{Im}Q(s+i\theta)
        =\theta>0.
    \]
    Hence \(\operatorname{Im}\log r_{a,b}(v)>0\) for every \(v\in\mathbb H\).
    For \(v\in\mathbb H\), put \(u=\overline{v/(v-1)}\in\mathbb H\). By \cref{eq:model-r-duality,eq:model-r-conjugation},
    \[
        \exp\bigl(\log r_{a,b}(v)-i\pi b-\overline{\log r_{a^*,b}(u)}\bigr)
        =\frac{r_{a,b}(v)}{e^{i\pi b}\overline{r_{a^*,b}(u)}} =\frac{r_{a,b}(v)}{e^{i\pi b}r_{a^*,b}\bigl(v/(v-1)\bigr)}=1.
    \]
    The exponent is continuous on the connected domain \(\mathbb H\) and takes values in \(2\pi i\mathbb Z\), so it is constant. For \(v=it\), we have \(u=it/(1+it)=it(1+O(t))\) as \(t\downarrow0\). By \cref{eq:model-continuation-logarithms,eq:model-H-series},
    \[
        \begin{aligned}
            \log r_{a,b}(v)-i\pi b -\overline{\log r_{a^*,b}(u)} & =\lim_{t\downarrow0}\left(\log r_{a,b}(it)-i\pi b-\overline{\log r_{a^*,b}\left(\frac{it}{1+it}\right)}\right)          \\
                                                                 & =\lim_{t\downarrow0}\left(b\left(\log t+\frac{i\pi}{2}\right)-i\pi b-b\left(\log t-\frac{i\pi}{2}\right)+o(1)\right)=0.
        \end{aligned}
    \]
    Since \(0<a^*<1+b\), we also have \(\operatorname{Im}\log r_{a^*,b}(u)>0\), and therefore
    \begin{equation}\label{eq:model-Psi-argument-range}
        0<q\operatorname{Im}\log r_{a,b}(v)
        =\pi-q\operatorname{Im}\log r_{a^*,b}(u)<\pi,
        \qquad v\in\mathbb H.
    \end{equation}
    The exponential maps the strip \(0<\operatorname{Im}z<\pi\) bijectively onto \(\mathbb H\), and injectivity of \(Q\) and \cref{eq:model-Psi-argument-range} prove that \(\Psi_{a,b}\) maps \(\mathbb H\) injectively into \(\mathbb H\). Its derivative is nonzero by \cref{eq:model-Psi-derivative,lem:model-positive-representation}, so its inverse on its image is holomorphic.

    \noindent\textbf{Step 2: The image.}
    To prove \(\Psi_{a,b}(\mathbb H)\subseteq D_{a,b}\), let \(w\in\Psi_{a,b}(\mathbb H)\) and write \(w=\Psi_{a,b}(v)\), with \(v\in\mathbb H\). By \cref{eq:model-H-series,eq:model-Psi-definition}, we have \(\Psi_{a,b}(i\eta)=i\eta+O(\eta^2)\to0\) as \(\eta\downarrow0\). Since these values belong to \(\mathbb H\) by Step 1 and \(D_{a,b}\) contains a small upper half-disk about \(0\), fix \(\eta>0\) sufficiently small that \(\Psi_{a,b}(i\eta)\in D_{a,b}\). Suppose that \(w\notin D_{a,b}\). The continuous curve \(t\mapsto\Psi_{a,b}((1-t)i\eta+tv)\), for \(0\leq t\leq1\), lies in \(\Psi_{a,b}(\mathbb H)\subseteq\mathbb H\) and joins \(\Psi_{a,b}(i\eta)\in D_{a,b}\) to \(w\). It must therefore meet \(\partial D_{a,b}\cap\mathbb H=\Gamma_{a,b}\). By \cref{lem:model-continuation-boundary}, there exist \(v_0\in\mathbb H\) and \(s>1\) with \(\Psi_{a,b}(v_0)=\Psi_{a,b}(s+i0)\). Set \(v_n=s+i/n\). Then \(\Psi_{a,b}(v_n)\to\Psi_{a,b}(v_0)\), so continuity of the inverse from Step 1 gives \(v_n=\Psi_{a,b}^{-1}(\Psi_{a,b}(v_n))\to\Psi_{a,b}^{-1}(\Psi_{a,b}(v_0))=v_0\), contradicting \(v_n\to s\neq v_0\). Hence \(w\in D_{a,b}\).

    For the reverse inclusion \(D_{a,b}\subseteq\Psi_{a,b}(\mathbb H)\), let \(w\in D_{a,b}\). Since \(D_{a,b}\) is open and connected by \cref{lem:model-continuation-boundary}, there is a continuous curve in \(D_{a,b}\) from \(\Psi_{a,b}(i\eta)\) to \(w\). Suppose that \(w\notin\Psi_{a,b}(\mathbb H)\). Since the image is open by Step 1, this curve must meet its boundary at a point \(w_0\in D_{a,b}\setminus\Psi_{a,b}(\mathbb H)\). Choose \(v_n\in\mathbb H\) with \(\Psi_{a,b}(v_n)\to w_0\). Passing to a subsequence, we may assume either that \(v_n\to v\in\overline{\mathbb H}\) or that \(|v_n|\to+\infty\). A limit in \(\mathbb R\setminus\{0,1\}\) would give \(w_0\in\mathbb R\cup\Gamma_{a,b}\), by \cref{lem:model-real-axis-limits,lem:model-continuation-boundary}, contrary to \(w_0\in D_{a,b}\). The cases \(v_n\to0\), \(v_n\to1\), and \(|v_n|\to+\infty\) would give a real limit or an unbounded image, by \cref{eq:model-H-series,eq:model-boundary-at-one,eq:model-boundary-at-infinity}, again impossible. Hence \(v_n\to v\in\mathbb H\) and \(w_0=\Psi_{a,b}(v)\), contradicting the choice of \(w_0\). Thus \(w\in\Psi_{a,b}(\mathbb H)\).
\end{proof}

For sufficiently small \(\delta>0\), the inverse in \cref{prop:model-continuation-domain} agrees near \(0\) with the local inverse in \cref{eq:model-inverse-identities}, so it extends \(
V_{a,b}:B(0,\delta)\to\mathbb C.
\) holomorphically to \(
V_{a,b}:B(0,\delta)\cup D_{a,b}\to\mathbb C\).  For \(\varepsilon,d\in\mathbb R\), \cref{eq:model-S-definition,def:normalised-model-family}, the map $G_{a,b,\varepsilon,d}:
    B(0,\delta)
    \to\mathbb C\setminus\{0\}$ is written as
\begin{equation}\label{eq:model-G-continuation}
    G_{a,b,\varepsilon,d}(w)
    =H_{a,b}(V_{a,b}(w))^{-\varepsilon}
    (1-V_{a,b}(w))^d.
\end{equation}
Since \(V_{a,b}(D_{a,b})=\mathbb H\), \cref{lem:model-positive-representation,eq:model-continuation-logarithms} show that the right-hand side is holomorphic and nonvanishing, and so we obtain an extension $
    G_{a,b,\varepsilon,d}:
    B(0,\delta)\cup D_{a,b}
    \to\mathbb C\setminus\{0\}$.

Fix \(w_0\in\partial D_{a,b}\), with \(w_0\neq A_{a,b}^{q}\) if \(a<1\), and \(w_0\neq -A_{a^*,b}^{q}\) if \(a>b\). There exists \(\eta>0\) such that we have holomorphic extensions
\begin{equation}\label{eq:model-boundary-extension}
    V_{a,b}               :B(0,\delta)\cup D_{a,b}\cup B(w_0,\eta)
    \to\mathbb C, \qquad
    G_{a,b,\varepsilon,d}  :B(0,\delta)\cup D_{a,b}\cup B(w_0,\eta)
    \to\mathbb C\setminus\{0\}.
\end{equation}
If \(w_0=0\), the original ones suffice. Otherwise, by \cref{lem:model-real-axis-limits,lem:model-continuation-boundary}, we may write \(w_0=\Psi_{a,b}(s+i0)\) for some \(s\in\mathbb R\setminus\{0,1\}\). By \cref{lem:model-real-axis-limits,eq:ca-logarithm-primitive}, the functions \(r_{a,b}(v)\) and \(H_{a,b}(v)=v^{-b}r_{a,b}(v)\) extend holomorphically to a neighbourhood of \(s\). For \(s<1\), \cref{eq:model-H-integral} gives \(H_{a,b}(s)>0\). For \(s>1\), \cref{eq:model-boundary-line} gives \(H_{a,b}(s+i0)=s^{-b}r_{a,b}(s+i0)\neq0\). Thus \(H_{a,b}\) is nonvanishing on a sufficiently small neighbourhood of \(s\), and \cref{eq:ca-logarithm-primitive} extends \(H_{a,b}^q\) and hence \(\Psi_{a,b}\) there.
By \cref{eq:model-Psi-derivative}, \(\Psi_{a,b}'(s+i0)\ne0\), so the holomorphic inverse function theorem gives a local inverse \(J\) at \(w_0\) with \(J(w_0)=s\). Let \(w_n\to w_0\) in \(D_{a,b}\) and put \(v_n=V_{a,b}(w_n)\). Since \(\Psi_{a,b}(v_n)=w_n\), the boundary limits in \cref{eq:model-Psi-continuation,eq:model-boundary-limits} exclude \(0,1,\infty\) as accumulation points of \((v_n)\). An accumulation point in \(\mathbb H\) would map to \(w_0\), whereas \(\Psi_{a,b}(\mathbb H)=D_{a,b}\). By \cref{lem:model-real-axis-limits,lem:model-boundary-line,eq:model-Psi-boundary-polar}, \(s\) is the unique real preimage of \(w_0\) under the boundary parametrisation. Thus \(v_n\to s\), and local injectivity gives \(V_{a,b}=J\) on \(D_{a,b}\cap B(w_0,\eta)\) for sufficiently small \(\eta>0\). After shrinking \(\eta\), the functions \(H_{a,b}\circ V_{a,b}\) and \(1-V_{a,b}\) are nonvanishing on this disk, so \cref{eq:ca-logarithm-primitive,eq:model-G-continuation} also extend \(G_{a,b,\varepsilon,d}\) there.

Finally, the continuation of \(G_{a,b,\varepsilon,d}\) to \(B(0,\delta)\cup D_{a,b}\) and its Taylor sum on \(B(0,\rho_{a,b,\varepsilon,d})\) are holomorphic and agree near \(0\), so the identity theorem gives their equality throughout the connected set \(D_{a,b}\cap B(0,\rho_{a,b,\varepsilon,d})\).

%% file: 32-candidate-singularities.tex
\subsection{Candidate singularities and the upper bound}\label{subsec:local-behaviour}

We now prove the upper bound in \cref{eq:main-radius-formula}. For \(0<a<1+b\), we first determine when the holomorphic map
\(G_{a,b,\varepsilon,d}\colon B(0,\delta)\cup D_{a,b}\to\mathbb C\)
extends holomorphically to
\(B(0,\delta)\cup D_{a,b}\cup B(w_0,\eta)\) for some \(\eta>0\),
where \(w_0\) is one of the endpoints \(A_{a,b}^q\)
and \(-A_{a^*,b}^q\), which are finite precisely when
\(a<1\) and \(a>b\), respectively.

\begin{lemma}\label{lem:model-positive-endpoint}
    Let \(b>0\), \(a<1\), and \(\varepsilon,d\in\mathbb R\). For sufficiently small \(\delta>0\), there exists a connected open set \(U_{a,b}\subseteq\mathbb C\) containing \(B(0,\delta)\cup[0,A_{a,b}^q)\) such that the holomorphic map
    \(G_{a,b,\varepsilon,d}\colon B(0,\delta)\to\mathbb C\setminus\{0\}\)
    extends holomorphically to
    \(G_{a,b,\varepsilon,d}\colon U_{a,b}\to\mathbb C\setminus\{0\}\).

    For every real \(w<A_{a,b}^q\) sufficiently close to \(A_{a,b}^q\), set \(x=w^b\) and \(z=(1-a)(A_{a,b}-w^b)/b\). Then, with \(m=1/(1-a)\),
    \[
        x^\varepsilon G_{a,b,\varepsilon,d}(x^q)
        =
        z^{md}G_{1-b,\,1-a,\,md,\,b\varepsilon}(z^m).
    \]

    The map \(G_{a,b,\varepsilon,d}\colon U_{a,b}\to\mathbb C\setminus\{0\}\) admits a holomorphic extension \(G_{a,b,\varepsilon,d}\colon U_{a,b}\cup B(A_{a,b}^q,\eta)\to\mathbb C\) for some \(\eta>0\) if and only if \((1-b,1-a,d/(1-a),b\varepsilon)\) satisfies the origin criterion.
\end{lemma}

\begin{proof}
    By \cref{eq:model-r-definition,eq:model-H-integral}, the substitution \(t=vs\) gives
    \[
        r_{a,b}(v)
        =bv^b\int_0^1s^{b-1}(1-vs)^{-a}\,ds
        =b\int_0^v t^{b-1}(1-t)^{-a}\,dt,
        \qquad 0<v<1.
    \]
    Since \(a<1\), this function increases strictly from \(0\) to \(bB(b,1-a)=A_{a,b}\). Moreover, \(H_{a,b}(v)>0\) and \(\Psi_{a,b}'(v)>0\) on \((0,1)\), by \cref{eq:model-H-integral,eq:model-Psi-derivative}. Hence \(\Psi_{a,b}(v)=r_{a,b}(v)^q\) maps \((0,1)\) bijectively onto \((0,A_{a,b}^q)\).
    For each \(v_0\in(0,1)\), put \(w_0=\Psi_{a,b}(v_0)\). Since \(\Psi_{a,b}'(v_0)\neq0\), the holomorphic inverse function theorem gives open neighbourhoods \(N_{v_0}\subseteq\mathbb C\) of \(v_0\) and \(M_{w_0}\subseteq\mathbb C\) of \(w_0\) such that \(\Psi_{a,b}\colon N_{v_0}\to M_{w_0}\) is biholomorphic. Its inverse \(V_{v_0}\colon M_{w_0}\to N_{v_0}\) agrees with the real inverse on \(M_{w_0}\cap(0,A_{a,b}^q)\), after shrinking these neighbourhoods if necessary. We may choose each \(M_{w_0}\) to be a disk centred at \(w_0\), with \(M_{w_0}\cap\mathbb R\subseteq(0,A_{a,b}^q)\). Any two such disks that intersect have a connected intersection containing a real interval, so their inverses agree there by the identity theorem. The same argument identifies these inverses with the original \(V_{a,b}\) wherever their disks meet a sufficiently small defining disk \(B(0,\delta)\). They therefore define a holomorphic extension \(V_{a,b}\colon U_{a,b}\to\mathbb C\), where \(U_{a,b}\) is the union of \(B(0,\delta)\) and the disks \(M_{w_0}\) for \(w_0\in(0,A_{a,b}^q)\). This set is connected and open.
    Since \(H_{a,b}(v)\) and \(1-v\) remain positive on \((0,1)\), we may shrink these disks further so that \cref{eq:model-S-definition,def:normalised-model-family,eq:ca-logarithm-primitive} define compatible nonvanishing holomorphic extensions of \(G_{a,b,\varepsilon,d}\) on them. These extensions give the required map \(G_{a,b,\varepsilon,d}\colon U_{a,b}\to\mathbb C\setminus\{0\}\).

    Considering now \(x=r_{a,b}(v)\) for \(0<v<1\), we obtain
    \begin{equation}\label{eq:model-positive-endpoint-integral}
        \begin{aligned}
            A_{a,b}-x
             & =b\int_v^1 t^{b-1}(1-t)^{-a}\,dt
            =b\int_0^{1-v} t^{-a}(1-t)^{b-1}\,dt                         \\
             & =b(1-v)^{1-a}\int_0^1s^{-a}\bigl(1-(1-v)s\bigr)^{b-1}\,ds
            =\frac{b}{1-a}(1-v)^{1-a}H_{1-b,\,1-a}(1-v),
        \end{aligned}
    \end{equation}
    where we used the substitutions \(t\mapsto1-t\) and \(t=(1-v)s\), followed by \cref{eq:model-H-integral}. Set \(z=(1-a)(A_{a,b}-x)/b\) and \(m=1/(1-a)\). By \cref{eq:model-positive-endpoint-integral,eq:model-Psi-definition}, we have \(z^m=(1-v)H_{1-b,\,1-a}(1-v)^m=\Psi_{1-b,\,1-a}(1-v)\). For \(v<1\) sufficiently close to \(1\), the definitions of the model functions and \cref{eq:model-inverse-identities} therefore give
    \begin{equation}\label{eq:model-positive-endpoint-transform}
        \begin{aligned}
            x^\varepsilon G_{a,b,\varepsilon,d}(x^q)
             & =v^{b\varepsilon}(1-v)^d =\bigl(1-V_{1-b,\,1-a}(z^m)\bigr)^{b\varepsilon}
            V_{1-b,\,1-a}(z^m)^d                                                         \\
             & =\bigl(1-V_{1-b,\,1-a}(z^m)\bigr)^{b\varepsilon}
            z^{md}S_{1-b,\,1-a}(z^m)^{md}                                                \\
             & =z^{md}G_{1-b,\,1-a,\,md,\,b\varepsilon}(z^m)
            =h_{1-b,\,1-a,\,md,\,b\varepsilon}(z).
        \end{aligned}
    \end{equation}
    By \cref{eq:ca-fractional-inverse}, there exist \(r>0\) and \(0<\theta<\pi\) such that these identities also hold for every \(z\in\{te^{i\phi}:0<t<r,\ -\theta<\phi<\theta\}\).

    Put \(\phi(w)=(1-a)(A_{a,b}-w^b)/b\). Since \(\phi(A_{a,b}^q)=0\) and \(\phi'(A_{a,b}^q)=-(1-a)(A_{a,b}^q)^{b-1}\neq0\), for sufficiently small \(r>0\) the map \(\phi\colon N\to B(0,r)\) is biholomorphic on an open neighbourhood \(N\subseteq\mathbb C\) of \(A_{a,b}^q\). We choose \(N\) small enough that \(w^{b\varepsilon}\) is holomorphic and nonvanishing there. The formulas
    \[
        F(w)=w^{-b\varepsilon}H(\phi(w)),
        \qquad
        H(z)=\bigl(\phi^{-1}(z)\bigr)^{b\varepsilon}F(\phi^{-1}(z))
    \]
    give mutually inverse correspondences between holomorphic maps \(H\colon B(0,r)\to\mathbb C\) and \(F\colon N\to\mathbb C\). By \cref{eq:model-positive-endpoint-transform} and the identity theorem, \(H\) extends \(h_{1-b,1-a,md,b\varepsilon}\) if and only if \(F\) agrees with \(G_{a,b,\varepsilon,d}\) on \((A_{a,b}^q-\eta,A_{a,b}^q)\) for some \(\eta>0\). Allowing \(r\) and \(N\) to shrink, \cref{lem:model-origin-criterion} therefore shows that such an \(F\) exists if and only if \((1-b,1-a,d/(1-a),b\varepsilon)\) satisfies the origin criterion.

    To glue \(F\) to \(G_{a,b,\varepsilon,d}\), choose \(\eta>0\) small enough that \(B(A_{a,b}^q,\eta)\subseteq N\), \(\eta+\delta<A_{a,b}^q\), and \(F=G_{a,b,\varepsilon,d}\) on \((A_{a,b}^q-\eta,A_{a,b}^q)\). Every nonempty intersection \(M_{w_0}\cap B(A_{a,b}^q,\eta)\) is connected and contains a real interval in \((A_{a,b}^q-\eta,A_{a,b}^q)\), since both disks have real centres and \(M_{w_0}\cap\mathbb R\subseteq(0,A_{a,b}^q)\). The identity theorem gives \(F=G_{a,b,\varepsilon,d}\) on each intersection. Since \(B(0,\delta)\cap B(A_{a,b}^q,\eta)=\varnothing\), this proves agreement throughout \(U_{a,b}\cap B(A_{a,b}^q,\eta)\), so the two maps define a holomorphic extension on \(U_{a,b}\cup B(A_{a,b}^q,\eta)\). Conversely, any holomorphic extension to this union restricts to a holomorphic map \(F\colon B(A_{a,b}^q,\eta)\to\mathbb C\) agreeing with \(G_{a,b,\varepsilon,d}\) on \((A_{a,b}^q-\eta,A_{a,b}^q)\), so the same criterion is necessary.
\end{proof}

We obtain the condition for holomorphic extension at \(-A_{a^*,b}^q\) by applying \cref{lem:model-duality} to \cref{lem:model-positive-endpoint}.

\begin{lemma}\label{lem:model-negative-endpoint}
    Let \(b>0\), \(a>b\), and \(\varepsilon,d\in\mathbb R\), and put \(a^*=1+b-a\). For sufficiently small \(\delta>0\), let \(U_{a^*,b}\) be the domain given by \cref{lem:model-positive-endpoint} for \(G_{a^*,b,\varepsilon,-b\varepsilon-d}\). The holomorphic map \(G_{a,b,\varepsilon,d}\colon B(0,\delta)\to\mathbb C\setminus\{0\}\) extends holomorphically to \(G_{a,b,\varepsilon,d}\colon -U_{a^*,b}\to\mathbb C\setminus\{0\}\), where \(-U_{a^*,b}\) is connected and open and contains \(B(0,\delta)\cup(-A_{a^*,b}^q,0]\).

    This map admits a holomorphic extension \(G_{a,b,\varepsilon,d}\colon -U_{a^*,b}\cup B(-A_{a^*,b}^q,\eta)\to\mathbb C\) for some \(\eta>0\) if and only if \((a,a-b,-(b\varepsilon+d)/(a-b),d)\) satisfies the origin criterion.
\end{lemma}

\begin{proof}
    Since \(a^*<1\), \cref{lem:model-positive-endpoint} applies to \(G_{a^*,b,\varepsilon,-b\varepsilon-d}\). By \cref{eq:model-duality}, the required extension is given by \(G_{a,b,\varepsilon,d}(w)=G_{a^*,b,\varepsilon,-b\varepsilon-d}(-w)\) for \(w\in-U_{a^*,b}\). The change of variable \(w\mapsto-w\) identifies extension to \(-U_{a^*,b}\cup B(-A_{a^*,b}^q,\eta)\) with extension of \(G_{a^*,b,\varepsilon,-b\varepsilon-d}\) to \(U_{a^*,b}\cup B(A_{a^*,b}^q,\eta)\). Put \(k=-(b\varepsilon+d)/(a-b)\). Since \(1-a^*=a-b\), \cref{lem:model-positive-endpoint} shows that \(G_{a^*,b,\varepsilon,-b\varepsilon-d}\) extends holomorphically through \(A_{a^*,b}^q\) if and only if \((1-b,a-b,k,b\varepsilon)\) satisfies the origin criterion.
    Applying \cref{eq:model-duality} once more gives
    \[
        G_{1-b,\,a-b,\,k,\,b\varepsilon}(w)
        =G_{a,\,a-b,\,k,\,d}(-w)
    \]
    for \(w\) near \(0\), since \(1+(a-b)-(1-b)=a\) and \(-(a-b)k-b\varepsilon=d\). The functions \(h_{1-b,a-b,k,b\varepsilon}(z)\) and \(h_{a,a-b,k,d}(z)\) have expansions in powers \(z^{k+n/(a-b)}\), with coefficients differing only by factors \((-1)^n\). By the extension criterion in \cref{subsec:complex-analytic-tools} and \cref{lem:model-origin-criterion}, \((1-b,a-b,k,b\varepsilon)\) satisfies the origin criterion if and only if \((a,a-b,k,d)\) does.
\end{proof}

For \(0<a<1+b\), we first extended the original function \(G_{a,b,\varepsilon,d}\colon B(0,\delta)\to\mathbb C\setminus\{0\}\) to \(B(0,\delta)\cup D_{a,b}\) by \cref{eq:model-G-continuation}. If \(a<1\), \cref{lem:model-positive-endpoint} also extends the original function to \(U_{a,b}\). For every \(t\in[0,A_{a,b}^q)\), there is \(\eta_t>0\) such that \(B(t,\eta_t)\subseteq U_{a,b}\) and these two extensions agree on \(D_{a,b}\cap B(t,\eta_t)\), by \cref{eq:model-G-continuation} and uniqueness of analytic continuation.
    If \(a>b\), \cref{lem:model-negative-endpoint} extends the original function \(G_{a,b,\varepsilon,d}\colon B(0,\delta)\to\mathbb C\setminus\{0\}\) to \(-U_{a^*,b}\). For every \(t\in(-A_{a^*,b}^q,0]\), there is \(\eta_t>0\) such that \(B(t,\eta_t)\subseteq-U_{a^*,b}\) and this extension agrees with the extension to \(B(0,\delta)\cup D_{a,b}\) on \(D_{a,b}\cap B(t,\eta_t)\), again by \cref{eq:model-G-continuation} and uniqueness of analytic continuation. Consequently, when \(a<1\), the function \(G_{a,b,\varepsilon,d}\) on \(B(0,\delta)\cup D_{a,b}\) extends holomorphically to \(B(0,\delta)\cup D_{a,b}\cup B(A_{a,b}^q,\eta)\) for some \(\eta>0\) if and only if the first quadruple in \cref{eq:radius-retained-distances} satisfies the origin criterion. When \(a>b\), it extends holomorphically to \(B(0,\delta)\cup D_{a,b}\cup B(-A_{a^*,b}^q,\eta)\) for some \(\eta>0\) if and only if the second quadruple satisfies the origin criterion.

To study the third candidate $L_{a,b}$, we return to the line described in \cref{lem:model-boundary-line}. For \(b>0\) and \(0<a<1+b\), set
\[
    W_{a,b} \coloneqq \{te^{i\theta}:t>0,\ \theta\in I_{a,b}\},
    \qquad
    \Sigma_{a,b} \coloneqq \{r_{a,b}(s+i0):s>1\}.
\]
The interval \(I_{a,b}\) has length at most \(\pi\), so \(W_{a,b}\) is convex. Put \(\phi=\pi(a-1/2)\) and \(T_{a,b}=L_{a,b}e^{i\phi}\). Every point outside the ray \(\{-tT_{a,b}:t\geq0\}\) has a unique polar representation \(r=te^{i\theta}\) with \(t>0\) and \(\phi-\pi<\theta<\phi+\pi\). We use the logarithm
\begin{equation}\label{eq:model-reflection-logarithm}
    \ell_{a,b}\colon \mathbb C\setminus\{-tT_{a,b}:t\geq0\} \to \{w\in\mathbb C:\phi-\pi<\operatorname{Im}w<\phi+\pi\} : te^{i\theta} \mapsto \log t+i\theta.
\end{equation}
Since \(-\pi<\theta-\phi<\pi\), we have \(\ell_{a,b}(r)=i\phi+\operatorname{Log}(e^{-i\phi}r)\), so \(\ell_{a,b}\) is biholomorphic. Put \(\omega_{a,b}(r)\coloneqq\exp\bigl(q\ell_{a,b}(r)\bigr)\). For \(\theta\in I_{a,b}\), we have \(|\theta-\phi|<\pi/2\) and \(0<q\theta<\pi\). Since \(\omega_{a,b}(te^{i\theta})=t^qe^{iq\theta}\), the map \(\omega_{a,b}\) is injective on \(W_{a,b}\) and takes values in \(\mathbb H\). By \cref{lem:model-boundary-line,lem:model-continuation-boundary}, we have
\[
    \Sigma_{a,b}
    =\left\{r\in W_{a,b}:\operatorname{Re}(e^{-i\phi}r)=\frac{L_{a,b}}2\right\},
    \qquad
    \omega_{a,b}(\Sigma_{a,b})=\Gamma_{a,b}.
\]
Reflection in the line containing \(\Sigma_{a,b}\) is the map \(r\mapsto\overline{\tau_{a,b}(r)}\), where
\begin{equation}\label{eq:model-reflection-map}
    \begin{alignedat}{2}
        \tau_{a,b}(r) & \coloneqq e^{-2i\phi}(T_{a,b}-r)=e^{-2\pi ia}(r-T_{a,b}),
                      & \qquad                                                    & r\in\mathbb C,                             \\
                      & =\exp\bigl(\ell_{a,b}(T_{a,b}-r)-2i\phi\bigr),
                      &                                                           & r\in\mathbb C\setminus\{tT_{a,b}:t\geq1\}.
    \end{alignedat}
\end{equation}
This reflection sends \(0\) to \(T_{a,b}\), so that \(L_{a,b}\) is the distance from the origin to its reflection in the line containing \(\Sigma_{a,b}\). Moreover, for all $r \in \mathbb{C}$, we have
\begin{equation}\label{eq:model-reflection-contraction}
    |\tau_{a,b}(r)|^2-|r|^2
    =|r-T_{a,b}|^2-|r|^2
    =L_{a,b}^2-2L_{a,b}\operatorname{Re}(e^{-i\phi}r).
\end{equation}
Thus, if \(\operatorname{Re}(e^{-i\phi}r)>L_{a,b}/2\), then \(|\tau_{a,b}(r)|<|r|\).

The domain of the map \(r\mapsto\ell_{a,b}(T_{a,b}-r)\) is \(\mathbb C\setminus\{tT_{a,b}:t\geq1\}\), since \(T_{a,b}-r\) lies on the ray \(\{-tT_{a,b}:t\geq0\}\) precisely when \(r=tT_{a,b}\) for some \(t\geq1\). This slit plane is simply connected and excludes \(T_{a,b}\), the only zero of \(\tau_{a,b}\). Since \(\ell_{a,b}(T_{a,b})=\log L_{a,b}+i\phi\), it follows from \cref{eq:model-reflection-map,eq:ca-logarithm-primitive} that the map \(r\mapsto\ell_{a,b}(T_{a,b}-r)-2i\phi\) is the unique holomorphic logarithm of \(\tau_{a,b}\) on this domain with value \(\log L_{a,b}-i\phi\) at \(r=0\).

For \(r\in\Sigma_{a,b}\), we have \(\operatorname{Re}(e^{-i\phi}r)=L_{a,b}/2>0\). Since \(e^{-i\phi}T_{a,b}=L_{a,b}\), \cref{eq:model-reflection-logarithm} gives
\begin{equation}\label{eq:model-reflection-conjugation}
    \begin{aligned}
        \ell_{a,b}(T_{a,b}-r)-2i\phi
         & = -i\phi+\operatorname{Log}(L_{a,b}-e^{-i\phi}r) = -i\phi+\operatorname{Log}\bigl(\overline{e^{-i\phi}r}\bigr) \\
         & = \overline{i\phi+\operatorname{Log}(e^{-i\phi}r)}
        = \overline{\ell_{a,b}(r)}.
    \end{aligned}
\end{equation}
For \(\varepsilon,d\in\mathbb R\), let us consider \(G_{a,b,\varepsilon,d}\colon B(0,\rho_{a,b,\varepsilon,d})\to\mathbb C\), the extension of the function in \cref{def:normalised-model-family} given by its Taylor series at \(0\). We set
\[
    E_{a,b,\varepsilon,d} \coloneqq \{r\in W_{a,b}:|r|^q<\rho_{a,b,\varepsilon,d},\ |r-T_{a,b}|^q<\rho_{a,b,\varepsilon,d}\}.
\]

\begin{lemma}\label{lem:model-reflection}
    Let \(b>0\), \(0<a<1+b\), \(\varepsilon,d\in\mathbb R\), and suppose that \(E_{a,b,\varepsilon,d}\cap\Sigma_{a,b}\neq\varnothing\). Then, for every \(r\in E_{a,b,\varepsilon,d}\setminus\{tT_{a,b}:t\geq1\}\), we have that
    \begin{equation}\label{eq:model-reflection-identity}
        e^{\varepsilon\ell_{a,b}(r)}G_{a,b,\varepsilon,d}(\omega_{a,b}(r))
        =e^{-2\pi id}\,e^{\varepsilon(\ell_{a,b}(T_{a,b}-r)-2i\phi)}
        G_{a,b,\varepsilon,d}\Bigl(e^{(q(\ell_{a,b}(T_{a,b}-r)-2i\phi))}\Bigr).
    \end{equation}
    Furthermore, the holomorphic map \(h_{a,b,\varepsilon,d}\colon B(0,\rho_{a,b,\varepsilon,d}^{\,b})\to\mathbb C\), obtained by extending the map \(h_{a,b,\varepsilon,d}\colon S_{r,\theta}\to\mathbb C\setminus\{0\}\) when \((a,b,\varepsilon,d)\) satisfies the origin criterion, satisfies
    \begin{equation}\label{eq:model-reflection-h}
        h_{a,b,\varepsilon,d}(r)
        =e^{-2\pi id}h_{a,b,\varepsilon,d}\bigl(\tau_{a,b}(r)\bigr),
        \qquad r\in E_{a,b,\varepsilon,d}.
    \end{equation}
\end{lemma}

\begin{proof}
    By \cref{eq:model-reflection-logarithm}, the map \(\omega_{a,b}\) is holomorphic on \(E_{a,b,\varepsilon,d}\subseteq W_{a,b}\) and takes values in \(B(0,\rho_{a,b,\varepsilon,d})\), since \(|\omega_{a,b}(r)|=|r|^q<\rho_{a,b,\varepsilon,d}\). By \cref{eq:model-reflection-map}, the map \(r\mapsto \exp\bigl(q(\ell_{a,b}(T_{a,b}-r)-2i\phi)\bigr)\) is holomorphic on \(E_{a,b,\varepsilon,d}\setminus\{tT_{a,b}:t\geq1\}\) and takes values in \(B(0,\rho_{a,b,\varepsilon,d})\), since \(\bigl\lvert\exp\bigl(q(\ell_{a,b}(T_{a,b}-r)-2i\phi)\bigr)\bigr\rvert=|\tau_{a,b}(r)|^q=|r-T_{a,b}|^q<\rho_{a,b,\varepsilon,d}\). Composing each map with \(G_{a,b,\varepsilon,d}\) and multiplying by the corresponding holomorphic exponential factor gives the two holomorphic functions in \cref{eq:model-reflection-identity}.

    The set \(E_{a,b,\varepsilon,d}\) is convex, being the intersection of the convex sector \(W_{a,b}\) with two disk conditions. Let \(r_1,r_2\in E_{a,b,\varepsilon,d}\setminus\{tT_{a,b}:t\geq1\}\). If \(E_{a,b,\varepsilon,d}\cap\{tT_{a,b}:t\geq1\}=\varnothing\), there is nothing to prove. Otherwise \(tT_{a,b}\in E_{a,b,\varepsilon,d} \subseteq W_{a,b}\) for some \(t\geq1\), so \(T_{a,b}/2\in W_{a,b}\) and \(|T_{a,b}/2|^q=|T_{a,b}/2-T_{a,b}|^q<|tT_{a,b}|^q<\rho_{a,b,\varepsilon,d}\). Thus \(T_{a,b}/2\in E_{a,b,\varepsilon,d}\), and for each \(r\in E_{a,b,\varepsilon,d}\setminus\{tT_{a,b}:t\geq1\}\) the segment from \(T_{a,b}/2\) to \(r\) lies in \(E_{a,b,\varepsilon,d}\) by convexity. If it contained a point \(sT_{a,b}\) of \(\{tT_{a,b}:t\geq1\}\), its endpoint \(r\) would be \(uT_{a,b}\) for some \(u\geq s\geq1\), contrary to the choice of \(r\). We can therefore join \(r_1\) to \(r_2\) by the segment from \(r_1\) to \(T_{a,b}/2\) followed by the segment from \(T_{a,b}/2\) to \(r_2\), showing that \(E_{a,b,\varepsilon,d}\setminus\{tT_{a,b}:t\geq1\}\) is path connected.

    We first prove \cref{eq:model-reflection-identity} on \(E_{a,b,\varepsilon,d}\cap\Sigma_{a,b}\). Fix \(r=r_{a,b}(s+i0)\) in this set, with \(s>1\), and put \(w_0=\omega_{a,b}(r)=\Psi_{a,b}(s+i0)\), where the equality follows from \cref{eq:model-boundary-argument-interval,eq:model-Psi-continuation}.
    Initially, the identity \(G_{a,b,\varepsilon,d}(z)=H_{a,b}(V_{a,b}(z))^{-\varepsilon}(1-V_{a,b}(z))^d\) holds on \(B(0,\delta)\), by \cref{eq:model-G-continuation}. In \cref{subsec:analytic-continuation}, its right-hand side is extended holomorphically to \(B(0,\delta)\cup D_{a,b}\cup B(w_0,\eta)\) for some \(\eta>0\), provided that \(w_0\in\partial D_{a,b}\), with \(w_0\neq A_{a,b}^{q}\) if \(a<1\), and \(w_0\neq -A_{a^*,b}^{q}\) if \(a>b\). Our chosen \(w_0\) satisfies these conditions. Indeed, \(s>1\) implies \(w_0\in\Gamma_{a,b}=\partial D_{a,b}\cap\mathbb H\) by \cref{lem:model-continuation-boundary}. Thus \(w_0\in\partial D_{a,b}\) with \(\operatorname{Im}w_0>0\), so it differs from the excluded real endpoints. We can therefore evaluate this extension of \(G_{a,b,\varepsilon,d}\) at \(\omega_{a,b}(r)=w_0\).

    We must also identify this extension with the Taylor sum, which is the meaning of \(G_{a,b,\varepsilon,d}\) in \cref{eq:model-reflection-identity}. Since \(r\in E_{a,b,\varepsilon,d}\), we have \(|w_0|=|r|^q<\rho_{a,b,\varepsilon,d}\). Choose a small disk about \(w_0\) contained in \(B(0,\rho_{a,b,\varepsilon,d})\cap B(w_0,\eta)\). Both functions are holomorphic on this small disk and already agree on its nonempty intersection with \(D_{a,b}\), by the last paragraph of \cref{subsec:analytic-continuation}. The identity theorem therefore identifies them throughout the small disk, including at \(w_0\).

    We can now perform the calculation using the Taylor sum. At \(w_0\), we have \(V_{a,b}(w_0)=s\). By \cref{eq:model-continuation-logarithms,eq:model-boundary-argument-interval}, the chosen logarithms give \(\log H_{a,b}(s+i0)=\ell_{a,b}(r)-b\log s\), and the chosen value of \((1-V_{a,b}(w_0))^d\) is \(e^{-i\pi d}(s-1)^d\) by \cref{eq:ca-power-boundary-values}. These facts give the first equality in
    \begin{equation}\label{eq:model-reflection-boundary-calculation}
        \begin{aligned}
            e^{\varepsilon\ell_{a,b}(r)}G_{a,b,\varepsilon,d}(\omega_{a,b}(r)) & =s^{b\varepsilon}e^{-i\pi d}(s-1)^d =e^{-2\pi id}\overline{s^{b\varepsilon}e^{-i\pi d}(s-1)^d} \\
                                                                               & =e^{-2\pi id}\overline{e^{\varepsilon\ell_{a,b}(r)}
                                                                                                  G_{a,b,\varepsilon,d}(\omega_{a,b}(r))}                                       \\
                                                                               & =e^{-2\pi id}e^{\varepsilon(\ell_{a,b}(T_{a,b}-r)-2i\phi)}
            G_{a,b,\varepsilon,d}\Bigl(e^{q(\ell_{a,b}(T_{a,b}-r)-2i\phi)}\Bigr).
        \end{aligned}
    \end{equation}
    In \cref{eq:model-reflection-boundary-calculation}, the second equality uses that \(s^{b\varepsilon}(s-1)^d\) is real. The third substitutes the first equality inside the conjugate. The last equality uses \cref{eq:model-reflection-conjugation}, and the fact that both \(w_0\) and \(\overline{w_0}\) belong to \(B(0,\rho_{a,b,\varepsilon,d})\), so that \(\overline{G_{a,b,\varepsilon,d}(w_0)}=G_{a,b,\varepsilon,d}(\overline{w_0})\) by \cref{eq:model-G-conjugation}.

    The identity \cref{eq:model-reflection-identity} is thus proven on \(E_{a,b,\varepsilon,d}\cap\Sigma_{a,b}\), which is nonempty by hypothesis and relatively open in the line containing \(\Sigma_{a,b}\). It contains a line segment inside the connected open set \(E_{a,b,\varepsilon,d}\setminus\{tT_{a,b}:t\geq1\}\) and so \cref{eq:model-reflection-identity} can be extended throughout \(E_{a,b,\varepsilon,d}\setminus\{tT_{a,b}:t\geq1\}\).

    If \((a,b,\varepsilon,d)\) satisfies the origin criterion, then \(h_{a,b,\varepsilon,d}\) extends holomorphically to \(|x|^q<\rho_{a,b,\varepsilon,d}\) by \cref{lem:model-origin-criterion} and the extension criterion in \cref{subsec:complex-analytic-tools}, independently of the chosen logarithm. On \(E_{a,b,\varepsilon,d}\setminus\{tT_{a,b}:t\geq1\}\), we use \(\ell_{a,b}(r)\) as the logarithm of \(r\) and \(\ell_{a,b}(T_{a,b}-r)-2i\phi\) as the logarithm of \(\tau_{a,b}(r)\). Then \cref{def:normalised-model-family} gives \cref{eq:model-reflection-h} from \cref{eq:model-reflection-identity}. For every \(r\in E_{a,b,\varepsilon,d}\), both \(r\) and \(\tau_{a,b}(r)\) belong to \(B(0,\rho_{a,b,\varepsilon,d}^{\,b})\), since \(|\tau_{a,b}(r)|=|r-T_{a,b}|\). Thus \cref{eq:model-reflection-h} holds on all of \(E_{a,b,\varepsilon,d}\) by continuity.
\end{proof}

Suppose that \(E_{a,b,\varepsilon,d}\cap\Sigma_{a,b}\neq\varnothing\). For \(r\in E_{a,b,\varepsilon,d}\setminus\{tT_{a,b}:t\geq1\}\), we have \(r\in W_{a,b}\), so we may write \(r=te^{i\theta}\) with \(t>0\) and \(\theta\in I_{a,b}\). Then \(\omega_{a,b}(r)=t^qe^{iq\theta}\) with \(0<q\theta<\pi\), so \(b\operatorname{Arg}(\omega_{a,b}(r))=\theta\) and \(\omega_{a,b}(r)^b=r\). Thus the image of \(E_{a,b,\varepsilon,d}\setminus\{tT_{a,b}:t\geq1\}\) under \(\omega_{a,b}\) consists of the points \(z\in\mathbb H\cap B(0,\rho_{a,b,\varepsilon,d})\) satisfying
\[
    b\operatorname{Arg}z\in I_{a,b},\qquad
    |z^b-T_{a,b}|^q<\rho_{a,b,\varepsilon,d},\qquad
    z^b\notin\{tT_{a,b}:t\geq1\}.
\]
With \(x(r) \coloneqq \tau_{a,b}(r)\), \cref{eq:model-reflection-identity} reads
\begin{equation}\label{eq:model-reflection-w}
    e^{\varepsilon\ell_{a,b}(r)}G_{a,b,\varepsilon,d}(\omega_{a,b}(r))
    =e^{-2\pi i d}\,x(r)^\varepsilon G_{a,b,\varepsilon,d}(x(r)^q),
\end{equation}
where
\begin{equation}\label{eq:model-reflected-powers}
    x(r)^\varepsilon=\exp\bigl(\varepsilon(\ell_{a,b}(T_{a,b}-r)-2i\phi)\bigr),
    \qquad
    x(r)^q=\exp\bigl(q(\ell_{a,b}(T_{a,b}-r)-2i\phi)\bigr).
\end{equation}

The condition on the exponents in \cref{subsec:complex-analytic-tools} determines when \(x\mapsto x^\varepsilon G_{a,b,\varepsilon,d}(x^q)\) extends holomorphically through \(x=0\). What is the value of \(\omega_{a,b}(r)\) when \(x(r)=0\)? Since \(x(r)=e^{-2i\phi}(T_{a,b}-r)\), we have \(x(r)=0\) precisely at \(r=T_{a,b}\), where \(\omega_{a,b}(T_{a,b})=\exp\bigl(q\ell_{a,b}(T_{a,b})\bigr)=L_{a,b}^q e^{iq\phi}\).
This value could therefore be a candidate singularity of \(G_{a,b,\varepsilon,d}\). To apply \cref{eq:model-reflection-w} as \(x(r)\to0\), we must be able to choose \(r\in E_{a,b,\varepsilon,d}\setminus\{tT_{a,b}:t\geq1\}\) with \(|r-T_{a,b}|=|x(r)|\) arbitrarily small. Since every such \(r\) belongs to \(W_{a,b}\), this requires \(T_{a,b}\in\overline W_{a,b}\). The point \(T_{a,b}=L_{a,b}e^{i\phi}\) belongs to \(\overline W_{a,b}\) precisely when \(\phi\in\overline I_{a,b}\). By \cref{eq:model-boundary-argument-interval}, the angle \(\phi=\pi(a-1/2)\) lies in this interval exactly when \(1/2\leq a\leq b+1/2\).

In this range, the next lemma shows that the reflected expression for \(G_{a,b,\varepsilon,d}(\omega_{a,b}(r))\) extends holomorphically through \(r=T_{a,b}\) precisely when \((a,b,\varepsilon,d)\) satisfies the origin criterion. When the criterion fails, we obtain the upper bound \(\rho_{a,b,\varepsilon,d}\leq L_{a,b}^q\).

\begin{lemma}\label{lem:model-reflected-origin}
    Let \(b>0\), \(1/2\leq a\leq b+1/2\), and \(\varepsilon,d\in\mathbb R\). The reflected expression
    \begin{equation}\label{eq:model-reflected-local-expression}
        e^{-2\pi id+\varepsilon(\ell_{a,b}(T_{a,b}-r)-2i\phi-\ell_{a,b}(r))}
        G_{a,b,\varepsilon,d}\bigl(e^{q(\ell_{a,b}(T_{a,b}-r)-2i\phi)}\bigr),
    \end{equation}
    defined for \(r\in W_{a,b}\setminus\{tT_{a,b}:t\geq1\}\) sufficiently close to \(T_{a,b}\), extends holomorphically through \(T_{a,b}\) if and only if \((a,b,\varepsilon,d)\) satisfies the origin criterion.
    In particular, if \((a,b,\varepsilon,d)\) fails the origin criterion, then
    \(
    \rho_{a,b,\varepsilon,d}\leq L_{a,b}^q.
    \)
\end{lemma}

\begin{proof}
    By \cref{eq:model-reflection-logarithm}, \(\ell_{a,b}\) is holomorphic near \(T_{a,b}\), with \(\ell_{a,b}(T_{a,b})=\log L_{a,b}+i\phi\). The factor \(e^{-2\pi id-\varepsilon\ell_{a,b}(r)}\) is therefore holomorphic and nonvanishing there. By \cref{eq:model-reflected-powers}, the remaining factor in \cref{eq:model-reflected-local-expression} equals \(x(r)^\varepsilon G_{a,b,\varepsilon,d}(x(r)^q)\). Since \(\tau_{a,b}(T_{a,b})=0\) and \(\tau_{a,b}'=e^{-2\pi ia}\neq0\), the extension criterion in \cref{subsec:complex-analytic-tools} and \cref{lem:model-origin-criterion} give the stated equivalence, independently of the choice of logarithm.

    Suppose that \((a,b,\varepsilon,d)\) fails the origin criterion and \(\rho_{a,b,\varepsilon,d}>L_{a,b}^q\). Since \(1/2\leq a\leq b+1/2\), we have \(\phi\in\overline I_{a,b}\), so \(T_{a,b}/2\in\overline{\Sigma}_{a,b}\) by \cref{lem:model-boundary-line}. At \(r=T_{a,b}/2\), both \(|r|^q\) and \(|r-T_{a,b}|^q\) equal \((L_{a,b}/2)^q<\rho_{a,b,\varepsilon,d}\). Hence \(E_{a,b,\varepsilon,d}\cap\Sigma_{a,b}\neq\varnothing\).
    At \(r=T_{a,b}\) the same two quantities are \(L_{a,b}^q<\rho_{a,b,\varepsilon,d}\) and \(0\), respectively. Thus every \(r\in W_{a,b}\) sufficiently close to \(T_{a,b}\) belongs to \(E_{a,b,\varepsilon,d}\). By \cref{lem:model-reflection}, the reflected expression in \cref{eq:model-reflected-local-expression} agrees on its domain near \(T_{a,b}\) with \(G_{a,b,\varepsilon,d}(\omega_{a,b}(r))\). This gives a holomorphic extension through \(T_{a,b}\), since \(\ell_{a,b}\) is holomorphic there and \(|\omega_{a,b}(T_{a,b})|=L_{a,b}^q<\rho_{a,b,\varepsilon,d}\). This contradicts the equivalence already proved.
\end{proof}

We can now combine the results for the three candidate singularities to obtain an upper bound on \(\rho_{a,b,\varepsilon,d}\), the radius of convergence of the Taylor series of \(G_{a,b,\varepsilon,d}\) about \(w=0\).

\begin{proposition}\label{prop:model-radius-upper-bound}
    For \(b>0\) and \(a,\varepsilon,d\in\mathbb R\), we have
    \(\rho_{a,b,\varepsilon,d}
    \leq\left(\min\mathcal D_{a,b,\varepsilon,d}\right)^{1/b}.\)
\end{proposition}

\begin{proof}
    Suppose that \(a<1\) and \((1-b,1-a,d/(1-a),b\varepsilon)\) fails the origin criterion. If \(\rho_{a,b,\varepsilon,d}>A_{a,b}^q\), the Taylor sum agrees with the continuation along \((0,A_{a,b}^q)\) and extends it holomorphically through \(A_{a,b}^q\), contrary to \cref{lem:model-positive-endpoint}. Hence \(\rho_{a,b,\varepsilon,d}\leq A_{a,b}^q\). The same argument along \((-A_{a^*,b}^q,0)\), using \cref{lem:model-negative-endpoint}, gives \(\rho_{a,b,\varepsilon,d}\leq A_{a^*,b}^q\) when \(a>b\) and \((a,a-b,-(b\varepsilon+d)/(a-b),d)\) fails the origin criterion. Finally, \cref{lem:model-reflected-origin} gives \(\rho_{a,b,\varepsilon,d}\leq L_{a,b}^q\) when \(1/2\leq a\leq b+1/2\) and \((a,b,\varepsilon,d)\) fails the origin criterion.
\end{proof}

%% file: 33-lower-bounds.tex
\subsection{The lower bound and the exact radius}\label{subsec:reflection}

It remains to prove the reverse inequality in \cref{prop:model-radius-upper-bound}. We start with \(0<a<1+b\), where the argument uses the reflection identity of \cref{lem:model-reflection} and the fact that a candidate singularity is removable precisely when the corresponding quadruple in \cref{eq:radius-retained-distances} satisfies the origin criterion.

\begin{proposition}\label{prop:model-radius-lower-bound-central}
    For \(b>0\), \(0<a<1+b\), and \(\varepsilon,d\in\mathbb R\), we have
    \(
    \rho_{a,b,\varepsilon,d}\geq\left(\min\mathcal D_{a,b,\varepsilon,d}\right)^{1/b}.
    \)
\end{proposition}

\begin{proof}
    For simplicity, we write \(\rho=\rho_{a,b,\varepsilon,d}\), \(M=\min\mathcal D_{a,b,\varepsilon,d}\), and \(G\) denote the Taylor sum of \(G_{a,b,\varepsilon,d}\) on \(B(0,\rho)\). Suppose, for a contradiction, that \(\rho\) is finite and \(\rho^b<M\). By \cref{subsec:complex-analytic-tools}, the Taylor sum \(G\) has a singularity at some \(w_0\) with \(|w_0|=\rho\). By \cref{eq:model-G-conjugation}, we may assume \(\operatorname{Im}w_0\geq0\) without loss of generality.

    Suppose first that \(w_0\in\overline{D}_{a,b}\). Except possibly at \(A_{a,b}^q\) when \(a<1\) and at \(-A_{a^*,b}^q\) when \(a>b\), \cref{subsec:analytic-continuation} constructs, for some \(\delta,\eta>0\), a holomorphic map \(G:B(0,\delta)\cup D_{a,b}\cup B(w_0,\eta)\to\mathbb C\setminus\{0\}\) extending the original \(G\) on \(B(0,\delta)\) and agreeing with the Taylor sum on \(D_{a,b}\cap B(w_0,\eta)\cap B(0,\rho)\). If \(w_0=A_{a,b}^q\) (resp. \(w_0=-A_{a^*,b}^q\)), then \(A_{a,b}=\rho^b<M\) (resp. \(A_{a^*,b}=\rho^b<M\)), so \(A_{a,b}\notin\mathcal D_{a,b,\varepsilon,d}\) (resp. \(A_{a^*,b}\notin\mathcal D_{a,b,\varepsilon,d}\)) and, by \cref{eq:radius-retained-distances}, the quadruple \((1-b,1-a,d/(1-a),b\varepsilon)\) (resp. \((a,a-b,-(b\varepsilon+d)/(a-b),d)\)) satisfies the origin criterion. \Cref{lem:model-positive-endpoint,lem:model-negative-endpoint} therefore give a holomorphic extension to \(B(0,\delta)\cup D_{a,b}\cup B(w_0,\eta)\) in these exceptional cases as well (see also the paragraph immediately after \cref{lem:model-negative-endpoint}). In each case we obtain a holomorphic function on a disk about \(w_0\) which agrees with the Taylor sum \(G\) on \(B(w_0,\eta)\cap D_{a,b}\cap B(0,\rho)\). This intersection is nonempty by the definition of \(D_{a,b}\) in \cref{eq:model-continuation-domain}. The intersection of the two disks is connected, so the identity theorem gives an extension of \(G\) through \(w_0\), contradicting that the Taylor sum \(G\) has no holomorphic extension through $w_0$.

    It remains to consider \(w_0\notin\overline{D}_{a,b}\). Write \(w_0=\rho e^{i\theta_0}\) with \(0\leq\theta_0\leq\pi\), and put \(r_0=\rho^b e^{ib\theta_0}\). By the definition of \(D_{a,b}\), we have
    \[
        b\theta_0\in\overline{I}_{a,b},\qquad
        \operatorname{Re}\bigl(e^{-i\pi(a-1/2)}r_0\bigr)>L_{a,b}/2.
    \]
    Thus \cref{eq:model-reflection-contraction} gives \(|\tau_{a,b}(r_0)|<|r_0|=\rho^b\). With \(\phi=\pi(a-1/2)\), we have \(|b\theta_0-\phi|\leq\pi/2\), so \cref{eq:model-reflection-logarithm} gives \(\ell_{a,b}(r_0)=b\log\rho+ib\theta_0\). Since \(\omega_{a,b}(r)=\exp(q\ell_{a,b}(r))\) and \(q=1/b\), we have \(\omega_{a,b}(r_0)=w_0\) and \(\omega_{a,b}'(r_0)=qw_0/r_0\neq0\). For \(r\) near \(r_0\), the principal logarithm near \(1\) gives
    \[
        \operatorname{Log}\bigl(\omega_{a,b}(r)/w_0\bigr)=q\bigl(\ell_{a,b}(r)-\ell_{a,b}(r_0)\bigr).
    \]
    Hence the local inverse is \(R(z)=r_0\exp\bigl(b\operatorname{Log}(z/w_0)\bigr)\) for \(z\) near \(w_0\).

    If \((a,b,\varepsilon,d)\) satisfies the origin criterion, then \(h_{a,b,\varepsilon,d}\) extends holomorphically to \(|x|^q<\rho\) by \cref{lem:model-origin-criterion} and the extension criterion in \cref{subsec:complex-analytic-tools}. Since \(|\tau_{a,b}(r_0)|^q<\rho\), the function
    \[
        F(r) \coloneqq e^{-2\pi id-\varepsilon\ell_{a,b}(r)}h_{a,b,\varepsilon,d}(\tau_{a,b}(r))
    \]
    is holomorphic near \(r_0\), including when \(r_0=T_{a,b}\). Suppose now that \((a,b,\varepsilon,d)\) fails the origin criterion. For \(1/2\leq a\leq b+1/2\) we have \(L_{a,b}\in\mathcal D_{a,b,\varepsilon,d}\), so \(|r_0|=\rho^b<M\leq L_{a,b}\) and \(r_0\) lies outside the ray \(\{tT_{a,b}:t\geq1\}\). For the other values of \(a\), \cref{eq:model-boundary-argument-interval} gives \(\phi\notin\overline I_{a,b}\), so this ray is disjoint from \(\overline{W}_{a,b}\). In both cases \(r\mapsto\ell_{a,b}(T_{a,b}-r)\) is holomorphic near \(r_0\). At \(r_0\) the argument of \(G\) on the right-hand side of \cref{eq:model-reflection-identity} has modulus
    \[
        \bigl|e^{q(\ell_{a,b}(T_{a,b}-r_0)-2i\phi)}\bigr|=|T_{a,b}-r_0|^q<\rho.
    \]
    In this case we define \(F(r)\) by dividing the right-hand side of \cref{eq:model-reflection-identity} by \(e^{\varepsilon\ell_{a,b}(r)}\). Thus \(F\) is again holomorphic near \(r_0\).

    To identify \(F\) with the Taylor sum after substitution, choose \(r_1\in W_{a,b}\) arbitrarily close to \(r_0\) with \(|r_1|^q<\rho\) and \(\operatorname{Re}(e^{-i\pi(a-1/2)}r_1)>L_{a,b}/2\). The segment from \(0\) to \(r_1\) crosses \(\Sigma_{a,b}\) at a point \(r_*\) with \(|r_*-T_{a,b}|=|r_*|<|r_1|\), so \(r_*\in E_{a,b,\varepsilon,d}\cap\Sigma_{a,b}\). Moreover, \(|r_1-T_{a,b}|<|r_1|\) by \cref{eq:model-reflection-contraction}, so \(r_1\in E_{a,b,\varepsilon,d}\). Dividing the identity of \cref{lem:model-reflection} by \(\exp(\varepsilon\ell_{a,b}(r))\) gives \(F(r)=G(\omega_{a,b}(r))\) for \(r\) near \(r_1\).
    Since \(R(w_0)=r_0\), we can choose \(\eta>0\) so that \(\widetilde G(z) \coloneqq F(R(z))\) is holomorphic on \(B(w_0,\eta)\). For \(r_1\) sufficiently close to \(r_0\), the point \(w_1=\omega_{a,b}(r_1)\) belongs to this disk and satisfies \(|w_1|=|r_1|^q<\rho\), also when \(b\theta_0\) is an endpoint of \(I_{a,b}\). Substituting \(r=R(z)\) in the identity near \(r_1\) gives
    \[
        \widetilde G(z)=F(R(z))=G\bigl(\omega_{a,b}(R(z))\bigr)=G(z)
    \]
    for \(z\) near \(w_1\). The identity theorem gives agreement throughout the connected intersection \(B(w_0,\eta)\cap B(0,\rho)\). Thus \(\widetilde G\) extends \(G\) through \(w_0\), contradicting the choice of \(w_0\) and proving the bound. In particular, if \(\mathcal D_{a,b,\varepsilon,d}=\varnothing\), the same argument rules out every finite \(\rho\).
\end{proof}

Together with \cref{prop:model-radius-upper-bound}, \cref{prop:model-radius-lower-bound-central} proves \cref{eq:main-radius-formula} for \(0<a<1+b\). Suppose now that \(a<0\). By \cref{eq:radius-retained-distances}, \(\mathcal D_{a,b,\varepsilon,d}\) is either \(\{A_{a,b}\}\) or empty. To prove that \(G_{a,b,\varepsilon,d}\) is holomorphic on \(B(0,A_{a,b}^q)\), we first study \(V_{a,b}\), since \cref{eq:model-G-continuation} expresses \(G_{a,b,\varepsilon,d}\) in terms of this inverse near \(0\). We will show that the Taylor coefficients of \(V_{a,b}\) are nonnegative. If the Taylor series of \(V_{a,b}\) at \(0\) had radius of convergence \(s<A_{a,b}^q\), Pringsheim's theorem, recalled in \cref{subsec:complex-analytic-tools}, would then give a singularity at the positive real point \(s\). This is impossible because the proof of \cref{lem:model-positive-endpoint} extends \(V_{a,b}\) holomorphically along \([0,A_{a,b}^q)\). Since the real inverse takes values in \([0,1)\), nonnegativity then gives \(|V_{a,b}(w)|\leq V_{a,b}(|w|)<1\) throughout the disk, which we use to extend the logarithms defining \(G_{a,b,\varepsilon,d}\).

\begin{lemma}\label{lem:model-outer-disk}
    \label{subsec:remaining-parameters}
    Let \(b>0\) and \(a<0\). The logarithms of \(S_{a,b}\) and \(1-V_{a,b}\) which vanish at \(0\) extend holomorphically to \(B(0,A_{a,b}^q)\). In particular, \(\rho_{a,b,\varepsilon,d}\geq A_{a,b}^q\) for every \(\varepsilon,d\in\mathbb R\).
\end{lemma}

\begin{proof}
    For \(|v|<1\), set \(P_{a,b}(v)\coloneqq H_{a,b}(v)(1-v)^a\) and write \(p_n=[v^n]P_{a,b}(v)\). Differentiating the product and using \cref{eq:model-H-differential-identity}, we obtain
    \[
        qvP_{a,b}'(v)=1-\left(1+\frac{aqv}{1-v}\right)P_{a,b}(v).
    \]
    Comparing coefficients gives $(qn+1)p_n=-aq\sum_{j=0}^{n-1}p_j$ for $n\geq1$.
    Since \(p_0=1\) and \(a<0\), induction gives \(p_n>0\) for every \(n\). Near \(0\), differentiating \(w=\Psi_{a,b}(V_{a,b}(w))\) and using \cref{eq:model-Psi-definition,eq:model-Psi-derivative} gives
    \[
        wV_{a,b}'(w)
        =V_{a,b}(w)P_{a,b}(V_{a,b}(w))
        =\sum_{j\geq0}p_j V_{a,b}(w)^{j+1}.
    \]
    Write \(V_{a,b}(w)=\sum_{n\geq1}v_nw^n\), where \(v_1=1\). Comparing the coefficients of \(w^n\) for \(n\geq2\), we obtain
    \[
        (n-1)v_n=\sum_{j=1}^{n-1}p_j[w^n]V_{a,b}(w)^{j+1}.
    \]
    Each coefficient on the right is a sum of products of \(v_1,\ldots,v_{n-1}\), since \(V_{a,b}(0)=0\). Hence \(v_n\geq0\) for all \(n\).
    If the Taylor series of \(V_{a,b}\) had radius of convergence \(s<A_{a,b}^q\), its sum would have a singularity at the positive real point \(s\) by Pringsheim's theorem (see \cref{subsec:complex-analytic-tools}). In the proof of \cref{lem:model-positive-endpoint}, the real inverse of \(\Psi_{a,b}\) extends holomorphically along \((0,A_{a,b}^q)\). It agrees near \(0\) with \(V_{a,b}\), and hence with the Taylor sum on \((0,s)\) by the identity theorem. Its extension through \(s\) contradicts Pringsheim's theorem. Thus the series converges on \(B(0,A_{a,b}^q)\), where
    \[
        |V_{a,b}(w)|\leq V_{a,b}(|w|)<1
    \]
    because the real inverse takes values in \([0,1)\). In particular, \(\operatorname{Log}(1-V_{a,b}(w))\) is holomorphic on this disk and vanishes at \(0\).

    To extend \(\log S_{a,b}\), we use the identity \(V_{a,b}(w)=wS_{a,b}(w)^q\) near \(0\). Logarithmic differentiation and the formula for \(wV_{a,b}'(w)\) give
    \[
        q(\log S_{a,b})'(w)
        =\frac{P_{a,b}(V_{a,b}(w))-1}{w}.
    \]
    Since \(P_{a,b}(0)=1\), \(V_{a,b}(0)=0\) and \(|V_{a,b}(w)|<1\) throughout the disk, the quotient extends holomorphically to \(B(0,A_{a,b}^q)\). Its primitive vanishing at \(0\), divided by \(q\), extends \(\log S_{a,b}\). By \cref{def:normalised-model-family}, exponentiating \(\varepsilon\log S_{a,b}+d\log(1-V_{a,b})\) gives the asserted extension of \(G_{a,b,\varepsilon,d}\).
\end{proof}

Once \(G_{a,b,\varepsilon,d}\) is known to be entire when \(a<0\) and \(\mathcal D_{a,b,\varepsilon,d}=\varnothing\), \cref{lem:model-duality} gives the radius for \(a>1+b\) from the case \(a^*=1+b-a<0\), leaving only the values \(a=0\) and \(a=1+b\).

\begin{proof}[Completion of the proof of \cref{prop:model-radius}]
    For \(a<0\), if \(\mathcal D_{a,b,\varepsilon,d}=\{A_{a,b}\}\), then \cref{lem:model-outer-disk,prop:model-radius-upper-bound} give \(\rho_{a,b,\varepsilon,d}=A_{a,b}^q\). Suppose now that \(\mathcal D_{a,b,\varepsilon,d}=\varnothing\) and put \(k=d/(1-a)\). By \cref{eq:radius-retained-distances}, \((1-b,1-a,k,b\varepsilon)\) satisfies the origin criterion, so \(k\) is a nonnegative integer. Since \(0<1/(1-a)<1\), \cref{item:origin-integer} cannot hold. \Cref{item:origin-symmetry} would require \(2(1-b)=1+(1-a)\), or \(a=2b\), which is also impossible. Thus \(G_{1-b,1-a,k,b\varepsilon}\equiv1\) near \(0\). The last alternative in \cref{eq:model-constant-cases} would give \(1-b=1+(1-a)\), or \(a=1+b\). The two remaining alternatives are therefore \((k,b\varepsilon)=(0,0)\), or \(1-b=0\) and \(b\varepsilon=0\). In the first case \(d=\varepsilon=0\) and \(G_{a,b,0,0}=1\). In the second case \(b=q=1\) and \(\varepsilon=0\). Integrating \cref{eq:model-r-derivative} on \(0<v<1\) gives
    \[
        w=\Psi_{a,1}(v)=\int_0^v(1-t)^{-a}\,dt
        =\frac{1-(1-v)^{1-a}}{1-a}.
    \]
    Substituting \(v=V_{a,1}(w)\) in this identity, we obtain near \(0\)
    \begin{equation}\label{eq:model-outer-polynomial}
        G_{a,1,0,d}(w)=(1-V_{a,1}(w))^d
        =\bigl(1-(1-a)w\bigr)^k.
    \end{equation}
    Thus \(G_{a,b,\varepsilon,d}\) is a polynomial in both cases, and hence \(\rho_{a,b,\varepsilon,d}=\infty\).

    For \(a>1+b\), put \(a^*=1+b-a<0\) and \(d^*=-b\varepsilon-d\). By \cref{lem:model-duality}, \(G_{a,b,\varepsilon,d}(w)=G_{a^*,b,\varepsilon,d^*}(-w)\) near \(0\). As in the proof of \cref{lem:model-negative-endpoint}, the substitution \(w\mapsto-w\) shows that \(G_{a,b,\varepsilon,d}\) extends holomorphically through \(-A_{a^*,b}^q\) if and only if \(G_{a^*,b,\varepsilon,d^*}\) extends holomorphically through \(A_{a^*,b}^q\). Hence \(\rho_{a,b,\varepsilon,d}=A_{a^*,b}^q\) if \(\mathcal D_{a,b,\varepsilon,d}=\{A_{a^*,b}\}\). If \(\mathcal D_{a,b,\varepsilon,d}=\varnothing\), the constant case again gives \(G_{a,b,0,0}=1\). In the nonconstant case \(b=1\), \(\varepsilon=0\), and \cref{eq:model-outer-polynomial} gives
    \[
        G_{a,1,0,d}(w)=\bigl(1+(a-1)w\bigr)^k,
        \qquad k=-\frac{d}{a-1}\in\{1,2,\ldots\},
    \]
    so the radius is infinite in both cases.

    Finally, at \(a=0\) and \(a=1+b\) the expressions obtained in the proof of \cref{lem:model-origin-criterion} are
    \[
        G_{0,b,\varepsilon,d}(w)=(1-w)^d,\qquad
        G_{1+b,b,\varepsilon,d}(w)=(1+w)^{-b\varepsilon-d}.
    \]
    In both cases \(A_{0,b}=1\), so \cref{eq:radius-retained-distances} gives \(\mathcal D_{a,b,\varepsilon,d}\subseteq\{1\}\). Each power is holomorphic on \(B(0,1)\) and is a polynomial exactly when its exponent is a nonnegative integer. For every other exponent, the extension criterion in \cref{subsec:complex-analytic-tools} gives a singularity at \(w=1\) or \(w=-1\), respectively. These are the endpoints tested in \cref{lem:model-positive-endpoint,lem:model-negative-endpoint}, so \cref{eq:main-radius-formula} holds also at \(a=0\) and \(a=1+b\).

    This proves \cref{eq:main-radius-formula} for every \(a\in\mathbb R\). Since every element of \(\mathcal D_{a,b,\varepsilon,d}\) is finite, \(G_{a,b,\varepsilon,d}\) is entire exactly when \(\mathcal D_{a,b,\varepsilon,d}=\varnothing\). Replacing \(w\) by \(-w\) preserves the absolute values of the Taylor coefficients and hence the radius of convergence.
\end{proof}

\begin{proof}[Proof of \cref{thm:main}]
    Put \(c_n=[w^n]G_{a,b,\varepsilon,d}(w)\), so \(c_0=1\). Substituting \(w=x^{1/b}\) gives, for sufficiently small \(x>0\),
    \[
        h_{a,b,\varepsilon,d}(x)=x^\varepsilon G_{a,b,\varepsilon,d}(x^{1/b})
        =\sum_{n\geq0}c_n x^{\varepsilon+n/b}.
    \]
    Since \(\lvert x^{1/b}\rvert=\lvert x\rvert^{1/b}\) and \(x^\varepsilon\ne0\) for \(x\ne0\), the series converges absolutely for \(0<\lvert x\rvert<\rho_{a,b,\varepsilon,d}^{\,b}\) and diverges for \(\lvert x\rvert>\rho_{a,b,\varepsilon,d}^{\,b}\). By \cref{eq:main-radius-formula}, \(R_{a,b,\varepsilon,d}=\rho_{a,b,\varepsilon,d}^{\,b}=\min\mathcal D_{a,b,\varepsilon,d}\). By \cref{lem:model-origin-criterion}, the nonzero terms have nonnegative integer exponents precisely when \((a,b,\varepsilon,d)\) satisfies the origin criterion. Finally, by \cref{eq:model-duality}, the expansion of \(h_{a^*,b,\varepsilon,-b\varepsilon-d}\) has coefficients \((-1)^n c_n\), so its radius of convergence is the same.
\end{proof}

\begin{corollary}\label{cor:model-entire-h}
    Let \(b>0\) and \(a,\varepsilon,d\in\mathbb R\).
    The expansion of \(h_{a,b,\varepsilon,d}\) in real powers at \(0\) has radius of convergence \(R_{a,b,\varepsilon,d}=+\infty\) if and only if the origin criterion holds for
    \[
        \bigl(1-b,1-a,\tfrac{d}{1-a},b\varepsilon\bigr) \text{ if } a<1,\quad
        \bigl(a,a-b,-\tfrac{b\varepsilon+d}{a-b},d\bigr) \text{ if } a>b,\quad
        \text{and } (a,b,\varepsilon,d) \text{ if } \tfrac12\le a\le b+\tfrac12.
    \]
    The function \(h_{a,b,\varepsilon,d}\) extends to an entire function if and only if \(R_{a,b,\varepsilon,d}=+\infty\) and \((a,b,\varepsilon,d)\) satisfies the origin criterion. This entire extension is a polynomial if and only if \((\varepsilon,d)=(0,0)\) or \(a\notin\{1,b\}\).
\end{corollary}

\Cref{tab:model-entire-h} gives \(h_{a,b,\varepsilon,d}\) for every quadruple with \(R_{a,b,\varepsilon,d}=+\infty\) in \cref{cor:model-entire-h}.

\begin{table}[!htb]
    \centering
    \begin{tblr}{colspec={|c|c|c|},colsep=5pt}
        Type & Parameter conditions                                                               & \(h_{a,b,\varepsilon,d}(x)\)                       \\
        \SetCell[r=2]{c,m} Singular at \(0\)
             & \(a=0,\ d\in\mathbb N_0,\ \{\varepsilon+jq:j=0,\ldots,d\}\nsubseteq\mathbb N_0\)   & \(x^\varepsilon(1-x^q)^d\)                         \\
             & \(a=1+b,\ k\in\mathbb N_0,\ \{\varepsilon+jq:j=0,\ldots,k\}\nsubseteq\mathbb N_0\) & \(x^\varepsilon(1+x^q)^k\)                         \\
        \SetCell[r=3]{c,m} {Transcendental\\entire}
             & \(a=b=1\)                                                                          & \(e^{-dx}(1-e^{-x})^\varepsilon\)                  \\
             & \(a=b=1/2,\ 2d\in\mathbb N_0\)                                                     & \(\sin^\varepsilon(x)\cos^{2d}(x)\)                \\
             & \(a=1,\ b=1/2,\ -\varepsilon-2d\in\mathbb N_0\)                                    & \(\sinh^\varepsilon(x)\cosh^{-\varepsilon-2d}(x)\) \\
        \SetCell[r=5]{c,m} Polynomial
             & \(\varepsilon=d=0\)                                                                & \(1\)                                              \\
             & \(a=0,\ d\in\mathbb N_0\), with \(q\in\mathbb N\) if \(d>0\)                       & \(x^\varepsilon(1-x^q)^d\)                         \\
             & \(a=1+b,\ k\in\mathbb N_0\), with \(q\in\mathbb N\) if \(k>0\)                     & \(x^\varepsilon(1+x^q)^k\)                         \\
             & \(b=1,\ a\notin\{0,1,2\},\ m(d+j)\in\mathbb N_0\) for \(j=0,\ldots,\varepsilon\)
             & \(\displaystyle\sum_{j=0}^{\varepsilon}(-1)^j\binom{\varepsilon}{j}t^{m(d+j)}\)                                                         \\
             & \((a,b)=(3/2,2),\ d=-\varepsilon\)                                                 & \((x+x^2/16)^\varepsilon\)                         \\
    \end{tblr}
    \caption{Functions \(h_{a,b,\varepsilon,d}\) with \(R_{a,b,\varepsilon,d}=+\infty\). Here \(q=1/b\), \(k=-b\varepsilon-d\) and \(\mathbb N_0=\{0,1,\ldots\}\). In the entire and polynomial rows \(\varepsilon\in\mathbb N_0\). The case \(\varepsilon=d=0\) is listed separately. For \(b=1\) and \(a\notin\{0,1,2\}\), put \(m=1/(1-a)\) and \(t=1-(1-a)x\).}
    \label{tab:model-entire-h}
\end{table}

\begin{proof}
    By \cref{thm:main}, \(R_{a,b,\varepsilon,d}=+\infty\) precisely when \(\mathcal D_{a,b,\varepsilon,d}=\varnothing\), which gives the three conditions by \cref{eq:radius-retained-distances}. Equivalently, \(G_{a,b,\varepsilon,d}\) is entire by \cref{prop:model-radius}. By \cref{lem:model-origin-criterion}, \cref{eq:intro-h-expansion} is a Taylor series in \(x\) precisely when \((a,b,\varepsilon,d)\) satisfies the origin criterion.

    Applying the origin criterion to the three quadruples gives the parameter conditions in \cref{tab:model-entire-h}. For \(0<v<1\), a direct calculation from \(x=r_{a,b}(v)\) and \(h_{a,b,\varepsilon,d}(x)=v^{b\varepsilon}(1-v)^d\) using \cref{eq:model-r-derivative} gives the last column. For \(a=0\) and \(a=1+b\), the binomial expansions have exponents \(\varepsilon+jq\) for \(j=0,\ldots,d\) and \(j=0,\ldots,k\), respectively. All coefficients are nonzero, so these expressions are polynomials precisely when all their exponents belong to \(\mathbb N_0\). The functions in the middle group are nonconstant and bounded on \(i\mathbb R\), \(\mathbb R\) and \(i\mathbb R\), respectively, so none is a polynomial.
\end{proof}

%% file: 34-boundary-convergence-and-endpoint-expansions.tex
\subsection{Boundary convergence and Taylor series at finite endpoints}\label{subsec:boundary-convergence}\label{sec:boundary-convergence}\label{subsec:endpoint-taylor}

Suppose that \(\rho_{a,b,\varepsilon,d}<\infty\) and write \(q=1/b\). In \cref{lem:boundary-negative-powers}, we shall show that \(G_{a,b,\varepsilon,d}\) extends holomorphically through every point of the circle \(\lvert w\rvert=\rho_{a,b,\varepsilon,d}\) except possibly at
\[
    A_{a,b}^q,\qquad -A_{a^*,b}^q,\qquad L_{a,b}^q e^{\pm i\pi q(a-1/2)}.
\]
In order to state the result, consider \cref{tab:boundary-exponents}.
\begin{table}[!htb]
    \centering
    \begin{tblr}{colspec={|c|c|c|}}
        Possible singularity                & Parameter condition               & \(k\)                       \\
        \(A_{a,b}^q\)                       & \(a<1\)                           & \(d/(1-a)\)                 \\
        \(-A_{a^*,b}^q\)                    & \(a>b\)                           & \(-(b\varepsilon+d)/(a-b)\) \\
        \(L_{a,b}^q e^{\pm i\pi q(a-1/2)}\) & \(\tfrac12\leq a\leq b+\tfrac12\) & \(\varepsilon\)             \\
    \end{tblr}
    \caption{Values of \(k\) at the possible singularities of \(G_{a,b,\varepsilon,d}\).}
    \label{tab:boundary-exponents}
\end{table}

Let \(\mathcal S_{a,b,\varepsilon,d}\) be the set of points \(w_0\) with \(\lvert w_0\rvert=\rho_{a,b,\varepsilon,d}\) that appear in a row of \cref{tab:boundary-exponents} whose condition holds for \((a,b)\). We construct the subset \(\mathcal B_{a,b,\varepsilon,d}\subseteq\mathcal S_{a,b,\varepsilon,d}\) as follows. Given \((a,b,\varepsilon,d)\), start with \(\mathcal B_{a,b,\varepsilon,d}=\varnothing\). Consider each row of \cref{tab:boundary-exponents} whose parameter condition holds. For the points \(w\) in the three rows, \(\lvert w\rvert^b\) equals \(A_{a,b}\), \(A_{a^*,b}\) and \(L_{a,b}\), respectively. Use \cref{eq:radius-retained-distances} to keep only the rows for which \(\lvert w\rvert^b\in\mathcal D_{a,b,\varepsilon,d}\). Read the least remaining value of \(\lvert w\rvert^b\) from \cref{tab:radius-candidate-order}. By \cref{eq:main-radius-formula}, this value is \(\rho_{a,b,\varepsilon,d}^{b}\). For every row attaining this minimum, check \(k\) in the last column. If \(k<0\), add all points \(w\) listed in that row to \(\mathcal B_{a,b,\varepsilon,d}\).

\begin{theorem}\label{thm:boundary-convergence}
    Let \(a,\varepsilon,d\in\mathbb R\), \(b>0\) and \(\rho_{a,b,\varepsilon,d}<\infty\). The Taylor series of \(G_{a,b,\varepsilon,d}\) about \(0\) has the following behaviour on \(\lvert w\rvert=\rho_{a,b,\varepsilon,d}\).
    \begin{enumerate}[label=\normalfont(\roman*)]
        \item If \(\mathcal B_{a,b,\varepsilon,d}=\varnothing\), the series converges absolutely and uniformly on the circle.
        \item If \(\mathcal B_{a,b,\varepsilon,d}\neq\varnothing\) and \(-1<k<0\) at every point of \(\mathcal B_{a,b,\varepsilon,d}\), the series diverges at those points and converges conditionally at every other point of the circle.
        \item If \(k\leq-1\) at some point of \(\mathcal B_{a,b,\varepsilon,d}\), the terms of the series fail to tend to zero at every point of the circle.
    \end{enumerate}
    If the Taylor series of \(G_{a,b,\varepsilon,d}\) converges at \(w_0\) and \(\lvert w_0\rvert=\rho_{a,b,\varepsilon,d}\), its value is \(\lim_{t\uparrow1}G_{a,b,\varepsilon,d}(t w_0)\). The same conclusions hold for \(w\mapsto G_{a,b,\varepsilon,d}(-w)\) with \(\mathcal B_{a,b,\varepsilon,d}\) replaced by \(-\mathcal B_{a,b,\varepsilon,d}\).
\end{theorem}

The next lemma identifies the possible singularities and shows that subtracting their negative powers leaves a Taylor series that converges absolutely on the circle. We deduce (i)--(iii) from this decomposition before proving the lemma.

\begin{lemma}\label{lem:boundary-negative-powers}
    Under the hypotheses of \cref{thm:boundary-convergence}, \(G_{a,b,\varepsilon,d}\) extends holomorphically through every point of \(\lvert w\rvert=\rho_{a,b,\varepsilon,d}\) outside \(\mathcal S_{a,b,\varepsilon,d}\). For each \(w_0\in\mathcal B_{a,b,\varepsilon,d}\), let \(k\) be the value in its row. There are finite sets \(\Lambda_{w_0}\subset[k,0)\) with \(k\in\Lambda_{w_0}\) and coefficients \(r_n,c_{w_0,\lambda}\) such that, for \(\lvert w\rvert<\rho_{a,b,\varepsilon,d}\),
    \begin{equation}\label{eq:boundary-negative-powers}
        G_{a,b,\varepsilon,d}(w)
        =\sum_{n\geq0}r_n w^n
        +\sum_{w_0\in\mathcal B_{a,b,\varepsilon,d}}
        \sum_{\lambda\in\Lambda_{w_0}}c_{w_0,\lambda}(1-w/w_0)^\lambda,
        \qquad \sum_{n\geq0}\lvert r_n\rvert\rho_{a,b,\varepsilon,d}^{\,n}<\infty.
    \end{equation}
    At each \(w_0\in\mathcal B_{a,b,\varepsilon,d}\), it holds
    \begin{equation}\label{eq:boundary-radial-limit}
        \lim_{t\uparrow1}(1-t)^{-k}G_{a,b,\varepsilon,d}(t w_0)=c_{w_0,k}\ne0.
    \end{equation}
\end{lemma}

\begin{proof}[Proof of \cref{thm:boundary-convergence}]
    \emph{(i)} Write \(g_n=[w^n]G_{a,b,\varepsilon,d}(w)\). If \(\mathcal B_{a,b,\varepsilon,d}=\varnothing\), then \(g_n=r_n\) by \cref{eq:boundary-negative-powers}. Hence
    \[
        \sum_{n\geq0}\sup_{\lvert w\rvert=\rho_{a,b,\varepsilon,d}}\lvert g_n w^n\rvert
        =\sum_{n\geq0}\lvert r_n\rvert\rho_{a,b,\varepsilon,d}^{\,n}<\infty.
    \]
    This proves absolute and uniform convergence in (i).

    \emph{(ii)} Suppose that \(\mathcal B_{a,b,\varepsilon,d}\ne\varnothing\) and \(-1<k<0\) at each of its points. For \(w_0\in\mathcal B_{a,b,\varepsilon,d}\), \(\lvert G_{a,b,\varepsilon,d}(t w_0)\rvert\sim\lvert c_{w_0,k}\rvert(1-t)^k\to\infty\) as \(t\uparrow1\), so Abel's theorem gives divergence at \(w_0\). Each \(\lambda\in\Lambda_{w_0}\) satisfies \(k\leq\lambda<0\), and
    \[
        (-1)^n\binom{\lambda}{n}
        =\prod_{j=1}^{n}\left(1-\frac{1+\lambda}{j}\right)\downarrow0
        \quad\text{as }n\to\infty,
        \qquad
        \left|\sum_{j=0}^N z^j\right|\leq\frac{2}{|1-z|}
        \quad(|z|=1,\ z\ne1).
    \]
    By Dirichlet's test, \(\sum_{n\geq0}(-1)^n\binom{\lambda}{n}(w/w_0)^n\) converges for every \(w\ne w_0\) on the circle. Thus \cref{eq:boundary-negative-powers} gives convergence outside \(\mathcal B_{a,b,\varepsilon,d}\). Since the series diverges on \(\mathcal B_{a,b,\varepsilon,d}\ne\varnothing\), we have \(\sum_{n\geq0}\lvert g_nw^n\rvert=\sum_{n\geq0}\lvert g_n\rvert\rho_{a,b,\varepsilon,d}^{\,n}=\infty\) whenever \(\lvert w\rvert=\rho_{a,b,\varepsilon,d}\). Hence convergence is conditional outside \(\mathcal B_{a,b,\varepsilon,d}\), proving (ii).

    \emph{(iii)} Choose \(w_0\in\mathcal B_{a,b,\varepsilon,d}\) with \(k\leq-1\). If the terms tended to zero anywhere on the circle, then \(g_nw_0^n\to0\). Abel's theorem applied to the telescoping series gives
    \[
        \lim_{t\uparrow1}(1-t)G_{a,b,\varepsilon,d}(t w_0)
        =g_0+\sum_{n\geq1}\bigl(g_nw_0^n-g_{n-1}w_0^{n-1}\bigr)
        =\lim_{N\to\infty}g_Nw_0^N=0.
    \]
    But \cref{lem:boundary-negative-powers} gives
    \[
        \lvert(1-t)G_{a,b,\varepsilon,d}(t w_0)\rvert
        \sim\lvert c_{w_0,k}\rvert(1-t)^{k+1}
        \longrightarrow
        \begin{cases}
            \lvert c_{w_0,k}\rvert, & k=-1, \\
            +\infty,                & k<-1.
        \end{cases}
    \]
    Since \(c_{w_0,k}\ne0\), both cases contradict the limit \(0\). This proves (iii).

    At any \(w_0\) on the circle where the series converges, Abel's theorem gives \(\sum_{n\geq0}g_nw_0^n=\lim_{t\uparrow1}G_{a,b,\varepsilon,d}(t w_0)\). Since \([w^n]G_{a,b,\varepsilon,d}(-w)=(-1)^ng_n\), replacing \(w_0\) by \(-w_0\) gives the assertions for \(w\mapsto G_{a,b,\varepsilon,d}(-w)\).
\end{proof}

\begin{proof}[Proof of \cref{lem:boundary-negative-powers}]
    \textbf{Step 1: Holomorphic extension.} Let \(\lvert w_0\rvert=\rho_{a,b,\varepsilon,d}\) with \(w_0\notin\mathcal S_{a,b,\varepsilon,d}\). By \cref{eq:model-G-conjugation}, we may assume that \(\operatorname{Im}w_0\geq0\).

    Suppose first that \(0<a<1+b\). For \(w_0\in\overline D_{a,b}\), the holomorphic extension in \cref{eq:model-boundary-extension} is defined on a neighbourhood of \(w_0\). Otherwise write \(w_0=\omega_{a,b}(r_0)\), \(r_0\in\overline W_{a,b}\), as in the proof of \cref{prop:model-radius-lower-bound-central}, then we have
    \[
        \omega_{a,b}'(r_0)=q w_0/r_0\ne0,\qquad
        0<\lvert\tau_{a,b}(r_0)\rvert^q
        =\lvert r_0-T_{a,b}\rvert^q<\lvert r_0\rvert^q=\rho_{a,b,\varepsilon,d}.
    \]
    Indeed, \(r_0=T_{a,b}\) would give the third row of the table, and the upper bound is \cref{eq:model-reflection-contraction}. Write \(\rho=\rho_{a,b,\varepsilon,d}\). Since \(\omega_{a,b}'(r_0)\ne0\), we can choose \(\eta>0\) and a neighbourhood \(U\) of \(r_0\) such that \(\omega_{a,b}\colon U\to B(w_0,\eta)\) is biholomorphic and \(0<|\tau_{a,b}(r)|^q<\rho\) for every \(r\in U\).

    As in the proof of \cref{prop:model-radius-lower-bound-central}, choose \(r_1\in U\cap W_{a,b}\) with \(|r_1|^q<\rho\), off the ray \(\{tT_{a,b}:t\geq1\}\), so that \cref{eq:model-reflection-w} holds near \(r_1\). Since \(U\) is simply connected and \(\tau_{a,b}\) has no zero there, we can choose a holomorphic logarithm \(L\colon U\to\mathbb C\) of \(\tau_{a,b}\) that agrees near \(r_1\) with the logarithm used in \cref{eq:model-reflected-powers}. Then \(r\mapsto e^{qL(r)}\) takes \(U\) into \(B(0,\rho)\), so we may define a holomorphic map \(\widetilde G\colon B(w_0,\eta)\to\mathbb C\) by
    \[
        \widetilde G(\omega_{a,b}(r))
        =e^{-2\pi i d+\varepsilon(L(r)-\ell_{a,b}(r))}
        G_{a,b,\varepsilon,d}\bigl(e^{qL(r)}\bigr),
        \qquad r\in U.
    \]
    By \cref{eq:model-reflection-w}, \(\widetilde G\) agrees with the Taylor sum near \(\omega_{a,b}(r_1)\). The identity theorem gives agreement throughout the connected intersection \(B(w_0,\eta)\cap B(0,\rho)\), so \(\widetilde G\) extends \(G_{a,b,\varepsilon,d}\) through \(w_0\).

    If \(a<0\), then \(\rho_{a,b,\varepsilon,d}=A_{a,b}^q\). By the proof of \cref{lem:model-outer-disk}, \(v_n=[w^n]V_{a,b}(w)\geq0\) for \(n\geq1\), \(v_1v_2>0\), and
    \[
        \lvert V_{a,b}(w_0)\rvert
        =\left|\sum_{n\geq1}v_n w_0^n\right|
        <\sum_{n\geq1}v_n\rho_{a,b,\varepsilon,d}^{\,n}
        =\lim_{s\uparrow A_{a,b}^q}V_{a,b}(s)=1.
    \]
    The inequality is strict since \(w_0\ne A_{a,b}^q\) and the first two terms have different arguments. With \(v=V_{a,b}(w_0)\), continuity gives \(\lvert v\rvert\,\lvert H_{a,b}(v)\rvert^q=\lvert w_0\rvert>0\). Hence \(\Psi_{a,b}'(v)=H_{a,b}(v)^{q-1}(1-v)^{-a}\ne0\). Its local inverse extends \(V_{a,b}\), and \cref{eq:model-G-continuation} extends \(G_{a,b,\varepsilon,d}\). For \(a>1+b\) apply \cref{eq:model-duality} with \(a^*=1+b-a<0\). For \(a=0,1+b\), use \(G_{0,b,\varepsilon,d}(w)=(1-w)^d\) and \(G_{1+b,b,\varepsilon,d}(w)=(1+w)^{-b\varepsilon-d}\).

    \emph{Local expansions.} Now let \(w_0\in\mathcal S_{a,b,\varepsilon,d}\) and let \(k\) be the exponent in its row of \cref{tab:boundary-exponents}. In the first two rows set
    \[
        (x,\sigma)=
        \begin{cases}
            (w^b,1/(1-a)),    & w_0=A_{a,b}^q,    \\
            ((-w)^b,1/(a-b)), & w_0=-A_{a^*,b}^q,
        \end{cases}
        \qquad z=\frac{\lvert w_0\rvert^b-x}{b\sigma}.
    \]
    For \(w_0=A_{a,b}^q\), the argument in \cref{eq:model-positive-endpoint-transform} is \(z^{1/(1-a)}\). For \(w_0=-A_{a^*,b}^q\), \cref{eq:model-duality} replaces \(a\) by \(a^*=1+b-a\), so the exponent becomes \(1/(1-a^*)=1/(a-b)\). Thus the argument is \(z^\sigma\) in both rows. Since \(\sigma>0\) and \(z(w_0)=0\), we have \(z^\sigma\to0\) as \(w\to w_0\) and may substitute \(t=z^\sigma\) in the Taylor series
    \(G_{1-b,\,1/\sigma,\,k,\,b\varepsilon}(t)=\sum_{m\geq0}a_m t^m\) at \(t=0\), where \(a_0=1\).

    In both rows we have \(w_0\mapsto z(w_0)=0\) with \(z'(w_0)\ne0\). Hence \(z(w)/(1-w/w_0)\) extends holomorphically to \(w_0\) with value \(-w_0z'(w_0)\ne0\). For real \(w\) inside the disk near \(w_0\), \cref{eq:model-positive-endpoint-transform,eq:model-duality} give
    \begin{equation}\label{eq:first-circle-local-series}
        \begin{aligned}
            G_{a,b,\varepsilon,d}(w)
             & =x^{-\varepsilon}z^k G_{1-b,\,1/\sigma,\,k,\,b\varepsilon}(z^\sigma)=\sum_{m\geq0}a_m x^{-\varepsilon}z^{k+m\sigma} \\
             & =\sum_{m\geq0}(1-w/w_0)^{k+m\sigma}a_m x^{-\varepsilon}
            \left(\frac{z(w)}{1-w/w_0}\right)^{k+m\sigma}                                                                          \\
             & =\sum_{j,m\geq0}c_{j,m}(1-w/w_0)^{k+j+m\sigma},
            \qquad c_{0,0}\ne0.
        \end{aligned}
    \end{equation}
    To obtain the coefficients \(c_{j,m}\), for each \(m\) we expand \(a_m x^{-\varepsilon}\bigl(z(w)/(1-w/w_0)\bigr)^{k+m\sigma}\) in powers of \(1-w/w_0\). This factor is holomorphic at \(w_0\) with the compatible choice of the power. For \(m=0\) its value there is \(c_{0,0}=x(w_0)^{-\varepsilon}(-w_0z'(w_0))^k\ne0\).

    At \(w_0=\omega_{a,b}(T_{a,b})=L_{a,b}^q e^{i\pi q(a-1/2)}\), we have \(T_{a,b}/2\in\overline{\Sigma}_{a,b}\) and \((L_{a,b}/2)^q<\rho_{a,b,\varepsilon,d}\), so \cref{lem:model-reflection} applies. With \(z=\tau_{a,b}(r)\), \cref{eq:model-reflection-w} gives
    \[
        G_{a,b,\varepsilon,d}(\omega_{a,b}(r))=e^{-2\pi i d-\varepsilon\ell_{a,b}(r)}z^\varepsilon G_{a,b,\varepsilon,d}(z^q).
    \]
    Here \(k=\varepsilon\) and \(\sigma=q>0\). With \(w=\omega_{a,b}(r)\), the function \(z=\tau_{a,b}(r)\) has a simple zero at \(w_0\), since \(\tau_{a,b}'(T_{a,b})\ne0\) and \(\omega_{a,b}'(T_{a,b})\ne0\). The same calculation gives the expansion in \cref{eq:first-circle-local-series} with \(a_m=[t^m]G_{a,b,\varepsilon,d}(t)\) and the nonvanishing factor \(e^{-2\pi i d-\varepsilon\ell_{a,b}(r)}\) in place of \(x^{-\varepsilon}\). Conjugation gives the expansion at \(\overline{w_0}\). Since \(\operatorname{Re}(1-w/w_0)>0\) for \(\lvert w\rvert<\rho_{a,b,\varepsilon,d}\), the convergent expansion agrees with \(G_{a,b,\varepsilon,d}\) for all such \(w\) sufficiently close to \(w_0\) by the identity theorem.

    \textbf{Step 2: The absolutely convergent remainder.} For each \(w_0\in\mathcal S_{a,b,\varepsilon,d}\), use \(k,\sigma\) and \(c_{j,m}\) from the expansion \cref{eq:first-circle-local-series} at that point. We define
    \begin{equation}\label{eq:boundary-remainder}
        F\colon B(0,\rho_{a,b,\varepsilon,d})\to\mathbb C :
        w\mapsto G_{a,b,\varepsilon,d}(w)
        -\sum_{w_0\in\mathcal S_{a,b,\varepsilon,d}}\sum_{\substack{j,m\geq0\\ k+j+m\sigma<2}}
        c_{j,m}(1-w/w_0)^{k+j+m\sigma}.
    \end{equation}
    Each inner sum is finite because \(\sigma>0\), and its powers are holomorphic on \(B(0,\rho_{a,b,\varepsilon,d})\) since \(\operatorname{Re}(1-w/w_0)>0\) there. Fix \(w_0\in\mathcal S_{a,b,\varepsilon,d}\). In the following sums \(\zeta\) ranges over \(\mathcal S_{a,b,\varepsilon,d}\setminus\{w_0\}\), and we write \(k_\zeta,\sigma_\zeta,c_{j,m}(\zeta)\) for the data of \cref{eq:first-circle-local-series} at \(\zeta\). For \(w\in B(0,\rho_{a,b,\varepsilon,d})\) sufficiently close to \(w_0\), we separate the term at \(w_0\) in \cref{eq:boundary-remainder} and substitute \cref{eq:first-circle-local-series} there. This gives
    \[
        \begin{aligned}
            F(w)
             & =G_{a,b,\varepsilon,d}(w)
            -\sum_{\substack{j,m\geq0\\ k+j+m\sigma<2}}
            c_{j,m}(1-w/w_0)^{k+j+m\sigma}
            -\sum_{\substack{\zeta\ne w_0,\ j,m\geq0\\ k_\zeta+j+m\sigma_\zeta<2}}
            c_{j,m}(\zeta)(1-w/\zeta)^{k_\zeta+j+m\sigma_\zeta} \\
             & =\sum_{\substack{j,m\geq0\\ k+j+m\sigma\geq2}}
            c_{j,m}(1-w/w_0)^{k+j+m\sigma}
            -\sum_{\substack{\zeta\ne w_0,\ j,m\geq0\\ k_\zeta+j+m\sigma_\zeta<2}}
            c_{j,m}(\zeta)(1-w/\zeta)^{k_\zeta+j+m\sigma_\zeta}.
        \end{aligned}
    \]
    The sum over \(k+j+m\sigma\geq2\) has bounded second derivative near \(w_0\). Each term in the finite sum over \(\zeta\ne w_0\) extends holomorphically through \(w_0\), since \(1-w_0/\zeta\ne0\). At every remaining point of the circle, \(F\) extends holomorphically. Thus \(F''\) is bounded on \(B(0,\rho_{a,b,\varepsilon,d})\), and Cauchy's estimate gives
    \[
        \rho_{a,b,\varepsilon,d}^{\,n}\lvert[w^n]F(w)\rvert
        =\frac{\rho_{a,b,\varepsilon,d}^{\,n}\lvert[w^{n-2}]F''(w)\rvert}{n(n-1)}
        =O(n^{-2}).
    \]
    For each \(w_0\in\mathcal S_{a,b,\varepsilon,d}\), write \(\lambda_{j,m}=k+j+m\sigma\) for the exponents in \cref{eq:first-circle-local-series} at \(w_0\), where \(j,m\geq0\). By \cref{eq:boundary-remainder}, for \(\lvert w\rvert<\rho_{a,b,\varepsilon,d}\) we have
    \[
        \begin{aligned}
            G_{a,b,\varepsilon,d}(w)
             & =F(w)+\sum_{\substack{w_0\in\mathcal S_{a,b,\varepsilon,d}\\\lambda_{j,m}<2}}c_{j,m}(1-w/w_0)^{\lambda_{j,m}}                   \\
             & =\left(F(w)+\sum_{\substack{w_0\in\mathcal S_{a,b,\varepsilon,d}\\0\leq\lambda_{j,m}<2}}c_{j,m}(1-w/w_0)^{\lambda_{j,m}}\right)
            +\sum_{\substack{w_0\in\mathcal S_{a,b,\varepsilon,d}\\\lambda_{j,m}<0}}c_{j,m}(1-w/w_0)^{\lambda_{j,m}}.
        \end{aligned}
    \]
    Let \(r_n\) be the coefficient of \(w^n\) in the parenthesis. For each exponent \(\lambda=\lambda_{j,m}\) with \(0\leq\lambda<2\), the binomial theorem and \(\lvert w_0\rvert=\rho_{a,b,\varepsilon,d}\) give
    \[
        \sum_{n\geq0}\rho_{a,b,\varepsilon,d}^{\,n}\left|[w^n](1-w/w_0)^\lambda\right|
        =\sum_{n\geq0}\frac{\rho_{a,b,\varepsilon,d}^{\,n}}{\lvert w_0\rvert^n}\left|\binom{\lambda}{n}\right|
        =\sum_{n\geq0}\left|\binom{\lambda}{n}\right|.
    \]
    For \(\lambda=0\) the sum is finite. For \(0<\lambda<2\), put \(b_n=\lvert\binom{\lambda}{n}\rvert\). The binomial recurrence gives \((n+1)b_{n+1}=(n-\lambda)b_n\) for \(n\geq2\). Hence, for every \(N\geq2\),
    \[
        \lambda\sum_{n=2}^{N}b_n=2b_2-(N+1)b_{N+1}\leq 2b_2,
    \]
    so \(\sum_{n\geq0}b_n\) converges. Together with the coefficient estimate for \(F\), this gives \(\sum_{n\geq0}\lvert r_n\rvert\rho_{a,b,\varepsilon,d}^{\,n}<\infty\). The negative powers occur precisely at \(w_0\in\mathcal B_{a,b,\varepsilon,d}\). Collecting the terms with the same negative exponent at each such \(w_0\) gives \cref{eq:boundary-negative-powers}, with \(\min\Lambda_{w_0}=k\) and \(c_{w_0,k}=c_{0,0}\ne0\). Taking \(w=tw_0\) in \cref{eq:first-circle-local-series} gives \cref{eq:boundary-radial-limit}.
\end{proof}

\begin{remark}
    Note that two Taylor series can have the same radius and the same singular points, yet behave differently on the circle of convergence. To see this, compare the Taylor series of \(G_{3/2,2,-1/2,1/2}\) and \(G_{3/2,2,1/2,-1/2}\) about \(0\). Both functions belong to the family with \(a=3/2\), \(b=2\) and \(d=-\varepsilon\), for which \(q=1/2\) and the symmetry in \cref{item:origin-symmetry} of the origin criterion holds. Integrating \(r_{3/2,2}'(w)=2w(1-w)^{-3/2}\) with \(r_{3/2,2}(0)=0\) gives \(r_{3/2,2}(w)=4\bigl((2-w)/\sqrt{1-w}-2\bigr)\). By \cref{eq:model-r-definition,eq:model-Psi-definition,eq:model-inverse-identities}, \(r_{3/2,2}(V_{3/2,2}(w))=w^2\). Thus \cref{eq:model-S-definition,def:normalised-model-family} give, for \(w\ne0\) near \(0\),
    \[
        \begin{aligned}
            G_{3/2,2,\varepsilon,-\varepsilon}(w)
             & =\left(\frac{S_{3/2,2}(w)}{1-V_{3/2,2}(w)}\right)^\varepsilon
            =\left(\frac{V_{3/2,2}(w)^2}{w^2(1-V_{3/2,2}(w))}\right)^\varepsilon                               \\
             & =\left(\frac{1}{w^2}\left[\frac{(2-V_{3/2,2}(w))^2}{1-V_{3/2,2}(w)}-4\right]\right)^\varepsilon
            =\left(\frac{(2+w^2/4)^2-4}{w^2}\right)^\varepsilon
            =\left(1+\frac{w^2}{16}\right)^\varepsilon.
        \end{aligned}
    \]
    The identity extends to \(w=0\) by continuity.
    For \(\varepsilon\in\{0,1,2,\ldots\}\) this is a polynomial. For every other real \(\varepsilon\), the simple zeros of \(1+w^2/16\) at \(w=\pm4i\) give singularities, so the Taylor series of \(G_{3/2,2,\varepsilon,-\varepsilon}\) at \(0\) has radius of convergence \(4\), in agreement with \(L_{3/2,2}^q=4\).
    For \(\varepsilon=-1/2\), the series diverges at \(w=\pm4i\) and converges conditionally at every other point of \(\lvert w\rvert=4\), including \(w=4\). For \(\varepsilon=1/2\) it converges absolutely on the same circle.
\end{remark}

We now study the expansion \cref{eq:intro-h-expansion} as \(q\to\infty\). In evaluating the expansion at \(x=re^{i\theta}\), we use the logarithm \(\log r+i\theta\).

\begin{proposition}\label{prop:large-q-limits}
    Let \(q\to\infty\) with \(p=p(q)\geq p_0>2\), and put \(a=1/p\) and \(b=1/q\). Fix \(\varepsilon\in\mathbb R\) and let \(d=d(q)\in\mathbb R\), with \((\varepsilon,d(q))\ne(0,0)\). For all sufficiently large \(q\), the expansion of \(h_{a,b,\varepsilon,d}\) at \(0\) has radius of convergence \(R_{a,b,\varepsilon,d}=A_{a,b}\).
    \begin{enumerate}[label=\normalfont(\roman*)]
        \item \textit{Inside the circle.} If \(d(q)\) is bounded, then
              \[
                  h_{a,b,\varepsilon,d}\bigl(tR_{a,b,\varepsilon,d}e^{i\theta}\bigr)
                  \longrightarrow t^\varepsilon e^{i\varepsilon\theta}
              \]
              uniformly for \(\theta\in\mathbb R\) and \(t\) in each closed subinterval of \((0,1)\).

        \item \textit{On the circle.} At \(t=1\), the sums of the expansions have a uniform limit in \(\theta\) if and only if \(d(q)=0\) for all sufficiently large \(q\). The limit is then \(e^{i\varepsilon\theta}\).

        \item \textit{When \(t\) varies with \(q\).} For any \(0<t_q<1\),
              \begin{equation}\label{eq:large-q-limits}
                  \sup_{\theta\in\mathbb R}
                  \left|t_q^{-\varepsilon}h_{a,b,\varepsilon,d}
                  \bigl(t_qR_{a,b,\varepsilon,d}e^{i\theta}\bigr)-e^{i\varepsilon\theta}\right|\to0
                  \quad\Longleftrightarrow\quad
                  |d(q)|\log\frac{1}{1-t_q^q}\to0.
              \end{equation}
              For fixed \(d\ne0\), this condition is equivalent to \(t_q^q\to0\). For \(d=0\), we have the uniform estimate
              \[
                  \sup_{\substack{0<t\leq1\\\theta\in\mathbb R}}
                  \left|t^{-\varepsilon}h_{a,b,\varepsilon,0}
                  \bigl(tR_{a,b,\varepsilon,0}e^{i\theta}\bigr)-e^{i\varepsilon\theta}\right|
                  =O_{p_0,\varepsilon}(q^{-1}).
              \]
    \end{enumerate}
\end{proposition}

\begin{proof}
    For \(q>6\), \cref{eq:radius-retained-distances,tab:radius-candidate-order} give \(R_{a,b,\varepsilon,d}=A_{a,b}\). For the quadruple at \(A_{a,b}\) we have \(1<1/(1-a)<2\), none of the constant cases of the origin criterion applies, and the symmetry condition would require \(a=2b\) and \(2/(1-a)=3\), hence \(q=6\).

    Write \(v=V_{a,b}(A_{a,b}^q z)\). For \(y>1\), \cref{cor:model-real-interval-images} gives \(r_{a,b}(y+i0)\in A_{a,b}+e^{i\pi a}(0,\infty)\). Since \(a<1/2\), we have \(|\Psi_{a,b}(y+i0)|=|r_{a,b}(y+i0)|^q>A_{a,b}^q\). Thus \cref{prop:model-continuation-domain,eq:model-boundary-extension} and conjugation give a holomorphic function \(z\mapsto v\) on \(\mathbb D\), with \(v\in\mathbb H\) for \(\operatorname{Im}z>0\) and \(v<1\) for real \(z\). We first bound \(|v/z|\) uniformly. For \(z=s e^{i\phi}\), \cref{eq:model-Psi-derivative,eq:model-positive-imaginary-parts} give
    \[
        \frac{\partial}{\partial\phi}\log|v|
        =-\operatorname{Im}\bigl(H_{a,b}(v)(1-v)^a\bigr)>0,\qquad 0<s<1,\quad 0<\phi<\pi.
    \]
    Hence \(|v|\) is smallest at \(z=s\) and largest at \(z=-s\). At \(z=s\), we have \(v\geq s\) since \(vH_{a,b}(v)^q=A_{a,b}^q s\) and \(H_{a,b}(v)\leq H_{a,b}(1)=A_{a,b}\). To bound \(|v|\) at \(z=-s\), put \(a_0=1/p_0\). Since \(1/a_0>1/(1-a_0)\), we can fix \(u\in(0,1)\) with \(\int_0^u(1-y)^{a_0-1}\,dy>1/(1-a_0)\). Using \(a^*\geq1-a_0>a_0\geq a\) and the monotonicity of \(y^{b-1}\), we obtain
    \[
        \begin{aligned}
            \frac{r_{a^*,b}(u)-A_{a,b}}{b}
             & =\int_0^u y^{b-1}\bigl((1-y)^{-a^*}-(1-y)^{-a}\bigr)\,dy
            -\int_u^1 y^{b-1}(1-y)^{-a}\,dy                                          \\
             & \geq u^{b-1}\left(\int_0^u(1-y)^{a_0-1}\,dy-\frac{1}{1-a_0}\right)>0.
        \end{aligned}
    \]
    For \(M=u/(1-u)\), \cref{eq:model-r-duality} gives \(|\Psi_{a,b}(-M)|=r_{a^*,b}(u)^q>A_{a,b}^q\). Hence \(v>-M\) at \(z=-s\), so \(|v|<M\) throughout \(\mathbb D\). Applying Schwarz's lemma to \(z\mapsto v/M\) gives \(|v|\leq M|z|\). Thus \(1\leq|v/z|\leq M\), and at \(z=0\) the quotient has value \(A_{a,b}^q\) by continuity. In particular \(A_{a,b}\to1\).

    For \(z=t^q e^{iq\theta}\), \(0<t<1\), the definition of \(G_{a,b,\varepsilon,d}\) and \(V_{a,b}(w)=wS_{a,b}(w)^q\) give
    \[
        t^{-\varepsilon}e^{-i\varepsilon\theta}h_{a,b,\varepsilon,d}(tA_{a,b}e^{i\theta})
        =(v/z)^{b\varepsilon}(1-v)^d.
    \]
    Since \(v\) and \(z\) lie in the same half-plane for nonreal \(z\) and \(v/z>0\) for real \(z\), the first power uses \(\operatorname{Log}(v/z)\). The bounds on \(|v/z|\) therefore give \((v/z)^{b\varepsilon}=1+O_{p_0,\varepsilon}(q^{-1})\) uniformly. For the second factor, \(\omega(z)=(1-\sqrt{1-v})/(1+\sqrt{1-v})\) maps \(\mathbb D\) into itself and vanishes at \(0\), since \(v\notin[1,\infty)\). Schwarz's lemma gives \(|\omega(z)|\leq|z|\), so the logarithm series gives
    \[
        |\operatorname{Log}(1-v)|
        =2|\log(1-\omega(z))-\log(1+\omega(z))|
        \leq4\log\frac{1}{1-|z|}.
    \]
    This proves sufficiency in \cref{eq:large-q-limits} and the uniform limit on compact subintervals of \((0,1)\) for bounded \(d(q)\). Conversely, at \(\theta=0\) convergence of the normalised expression to \(1\) implies \(d(q)\log(1-v)\to0\). Since \(v\geq z=t_q^q\) there, this proves necessity.

    At \(t=1\), \(\mathcal S_{a,b,\varepsilon,d}=\{A_{a,b}^q\}\) by \cref{tab:boundary-exponents}, since \(a<1/2\) and \(A_{a^*,b}>A_{a,b}\) whenever \(a>b\). The exponent there is \(k=d/(1-a)\). For \(d=0\), \cref{thm:boundary-convergence} gives absolute convergence at every angle and identifies the sum with the radial limit, so the \(O_{p_0,\varepsilon}(q^{-1})\) bound holds up to \(t=1\). For \(d<0\), the series diverges at \(\theta=0\). For \(d>0\), it converges absolutely and its sum at \(\theta=0\) is zero since \(v\uparrow1\) along the positive radius. Termwise integration gives
    \[
        \frac{q}{2\pi}\int_0^{2\pi/q}e^{-i\varepsilon\theta}
        h_{a,b,\varepsilon,d}(A_{a,b}e^{i\theta})\,d\theta
        =A_{a,b}^\varepsilon G_{a,b,\varepsilon,d}(0)=A_{a,b}^\varepsilon\to1.
    \]
    Along any sequence with \(d(q)>0\) and \(q\to\infty\), a uniform limit would be continuous and vanish at \(0\), so these means would tend to zero.
\end{proof}

With \(q\) fixed again, \(1-t^q\sim q(1-t)\) as \(t\uparrow1\), so the integral \(\int_0^1(1-t^q)^{-a}\,dt\) defining \(A_{a,b}\) is finite precisely when \(a<1\).
In this case, we determine the radius of convergence of the expansion of \(h_{a,b,\varepsilon,d}(x)=x^\varepsilon G_{a,b,\varepsilon,d}(x^q)\) in real powers of \(A_{a,b}-x\). For \(x<A_{a,b}\) sufficiently close to \(A_{a,b}\), \cref{eq:model-positive-endpoint-transform} gives
\begin{equation}\label{eq:endpoint-h-first-terms}
    h_{a,b,\varepsilon,d}(x)=c_0(A_{a,b}-x)^{d/(1-a)}+c_1(A_{a,b}-x)^{(d+1)/(1-a)}+c_2(A_{a,b}-x)^{(d+2)/(1-a)}+\cdots,
\end{equation}
where \(c_0=((1-a)/b)^{d/(1-a)}\). We also ask when this expansion is an ordinary Taylor series centred at \(A_{a,b}\). The latter question is whether there is a function holomorphic on a disk centred at \(A_{a,b}\) that agrees with \(h_{a,b,\varepsilon,d}(x)\) for all real \(x\) sufficiently close to \(A_{a,b}\) from the left.

Put \(m=1/(1-a)\) and, when \(a>b\), \(k=-(b\varepsilon+d)/(a-b)\).
\begin{table}[!htb]
    \centering
    \begin{tblr}{colspec={|c|c|c|}}
        Candidate             & Additional condition                 & Quadruple tested at \(0\)     \\
        \(A_{a,b}\)           & None                                 & \((a,b,\varepsilon,d)\)       \\
        \(bm\,A_{a^*,\,1-a}\) & \(b<a\)                              & \((a,a-b,k,d)\)               \\
        \(bm\,L_{1-b,\,1-a}\) & \(b\leq\tfrac12,\ a\leq b+\tfrac12\) & \((1-b,1-a,md,b\varepsilon)\) \\
    \end{tblr}
    \caption{Candidates for the radius of convergence at \(A_{a,b}\) when \(a<1\) and \(b>0\). Retain a candidate if the condition in its row holds and its quadruple  fails the origin criterion.}
    \label{tab:endpoint-radius-candidates}
\end{table}

\begin{proposition}\label{prop:endpoint-taylor}
    Let \(a<1\), \(b>0\) and \(\varepsilon,d\in\mathbb R\). The radius of convergence of the expansion \cref{eq:endpoint-h-first-terms} centred at \(A_{a,b}\) is the least retained value in \cref{tab:endpoint-radius-candidates}, with \(\min\varnothing=+\infty\). The expansion is an ordinary Taylor series if and only if \((1-b,1-a,md,b\varepsilon)\) satisfies the origin criterion.
\end{proposition}

\begin{proof}
    At \(A_{a,b}\), \cref{eq:model-positive-endpoint-transform} gives the convergent expansion
    \begin{equation}\label{eq:endpoint-series-h}  h_{a,b,\varepsilon,d}(A_{a,b}-bm z)=z^{md}G_{1-b,\,1-a,\,md,\,b\varepsilon}(z^m) =\sum_{n\geq0}[w^n]G_{1-b,\,1-a,\,md,\,b\varepsilon}(w)\,z^{md+mn}.
    \end{equation}
    Write \(\rho=\rho_{1-b,\,1-a,\,md,\,b\varepsilon}\) for the radius of convergence of the Taylor series of \(G_{1-b,\,1-a,\,md,\,b\varepsilon}\) at \(0\), given by \cref{eq:main-radius-formula}. Since \(|z^m|=|z|^m\) and \(z^{md}\ne0\) for \(z\ne0\), the series in \cref{eq:endpoint-series-h} converges absolutely for \(0<|z|<\rho^{1/m}\) and diverges for \(|z|>\rho^{1/m}\). For \(x=A_{a,b}-bm z\) we have \(|x-A_{a,b}|=bm|z|\), so the radius of convergence about \(A_{a,b}\) is \(bm\,\rho^{1/m}\). By \cref{lem:model-origin-criterion}, the nonzero terms have nonnegative integer exponents precisely when \((1-b,1-a,md,b\varepsilon)\) satisfies the origin criterion.

    By \cref{eq:main-radius-formula}, \(\rho^{1/m}=\min\mathcal D_{1-b,\,1-a,\,md,\,b\varepsilon}\). At \(A_{1-b,\,1-a}\) the quadruple in \cref{eq:radius-retained-distances} is \((a,b,\varepsilon,d)\), and rescaling by \(bm\) gives
    \[
        bm A_{1-b,\,1-a}=bB(1-a,b)=A_{a,b}.
    \]
    The value \(A_{a^*,\,1-a}\) is finite precisely when \(a>b\). In this case \(bm\,A_{a^*,\,1-a}=bB(1-a,a-b)\), and the corresponding quadruple is \((1-b,a-b,k,b\varepsilon)\). By \cref{eq:model-duality}, its normalised function is \(G_{a,\,a-b,\,k,\,d}(-w)\), so the origin criterion is equivalent to that for \((a,a-b,k,d)\).

    The third set in \cref{eq:radius-retained-distances} contributes \(L_{1-b,\,1-a}\) precisely when \((1-b,1-a,md,b\varepsilon)\) fails the origin criterion and \(\tfrac12\leq1-b\leq1-a+\tfrac12\). These inequalities are equivalent to \(b\leq\tfrac12\) and \(a\leq b+\tfrac12\).
\end{proof}

\begin{remark}\label{rem:reflected-centre-taylor}
    For \(a>b\), put \(\beta=1/(a-b)\) and \(k=-\beta(b\varepsilon+d)\). By \cref{eq:model-duality}, on \(0<x<A_{a^*,b}\) we have
    \[
        \widehat h_{a,b,\varepsilon,d}(x)
        \coloneqq x^\varepsilon G_{a,b,\varepsilon,d}(-x^q)
        =h_{a^*,b,\varepsilon,-b\varepsilon-d}(x).
    \]
    Since \(a^*=1+b-a<1\), \cref{prop:endpoint-taylor} applies to the right-hand side. With \(1/(1-a^*)=\beta\), \cref{eq:endpoint-series-h,eq:model-duality} give
    \begin{equation}\label{eq:endpoint-series-hyperbolic}
        \widehat h_{a,b,\varepsilon,d}(A_{a^*,b}-b\beta z)
        =z^k G_{1-b,\,a-b,\,k,\,b\varepsilon}(z^\beta)
        =z^k G_{a,\,a-b,\,k,\,d}(-z^\beta).
    \end{equation}
    The sign change multiplies the \(n\)-th Taylor coefficient by \((-1)^n\). Hence the expansion of \(\widehat h_{a,b,\varepsilon,d}\) in real powers of \(A_{a^*,b}-x\) has radius of convergence \(b\beta\,\rho_{a,\,a-b,\,k,\,d}^{1/\beta}\). It is an ordinary Taylor series precisely when \((a,a-b,k,d)\) satisfies the origin criterion.
    Applying \cref{tab:endpoint-radius-candidates} to the dual parameters, we keep \(A_{a^*,b}\) if \((a,b,\varepsilon,d)\) fails the origin criterion, since duality preserves this criterion. We retain \(b\beta\,A_{a,\,a-b}\) if \(b<a<1\) and \((1-b,1-a,d/(1-a),b\varepsilon)\) fails the origin criterion. Symmetry of the beta integral gives \(b\beta\,A_{a,\,a-b}=bB(a-b,1-a)=bm\,A_{a^*,\,1-a}\), where \(m=1/(1-a)\). Finally, we retain \(b\beta\,L_{1-b,\,a-b}\) if \(b\leq\tfrac12\), \(a\geq\tfrac12\) and \((a,a-b,k,d)\) fails the origin criterion.
\end{remark}

%% file: 35-taylor-radii-at-positive-centres.tex
\subsection{Radii of convergence at positive real centres}\label{subsec:positive-centre-radii}

Fix \(x_0\in(0,A_{a,b})\), recalling that \(A_{a,b}=+\infty\) when \(a\geq1\). \Cref{def:normalised-model-family,eq:model-r-derivative} give
\begin{equation}\label{eq:positive-centre-parametrisation}
    r_{a,b}(v)=b\int_0^v t^{b-1}(1-t)^{-a}\,dt, \quad
    g_{b,\varepsilon,d}(v)\coloneqq h_{a,b,\varepsilon,d}(r_{a,b}(v))
    =v^{b\varepsilon}(1-v)^d,\quad 0<v<1.
\end{equation}
Let \(v_0\in(0,1)\) be the unique point with \(r_{a,b}(v_0)=x_0\). Since \(0<v_0<1\), both \(r_{a,b}\) and \(g_{b,\varepsilon,d}\) are holomorphic near \(v_0\). Moreover, \(r_{a,b}'(v_0)=bv_0^{b-1}(1-v_0)^{-a}>0\), so the holomorphic inverse function theorem gives a holomorphic inverse near \(x_0\). Thus \(g_{b,\varepsilon,d}\circ r_{a,b}^{-1}\) extends \(h_{a,b,\varepsilon,d}\) holomorphically to a disk about \(x_0\). It follows that \(h_{a,b,\varepsilon,d}\) has an ordinary Taylor series at \(x_0\).

To determine its radius of convergence, consider \cref{tab:positive-centre-candidates}, where \(C_{a,b}=A_{a^*,b}e^{i\pi b}\) for \(a>b\) and \(a^*=1+b-a\). Let \(\mathcal E_{a,b,\varepsilon,d}\) consist of the points \(\xi\) in the table for which the parameter condition holds and the quadruple in the last column fails the origin criterion.
\begin{table}[!htb]
    \centering
    \begin{tblr}{colspec={|c|c|c|}}
        \(\xi\)     & Parameter condition     & Quadruple                             \\
        \(0\)       & \(a\in\mathbb R,\ b>0\) & \((a,b,\varepsilon,d)\)               \\
        \(A_{a,b}\) & \(a<1\)                 & \((1-b,1-a,d/(1-a),b\varepsilon)\)    \\
        \(C_{a,b}\) & \(a>b,\ b\leq1\)        & \((a,a-b,-(b\varepsilon+d)/(a-b),d)\) \\
    \end{tblr}
    \caption{Possible singularities for the Taylor series of \(h_{a,b,\varepsilon,d}\) at \(0<x_0<A_{a,b}\).}
    \label{tab:positive-centre-candidates}
\end{table}

\begin{theorem}\label{thm:positive-centre-radius}
    Let \(b>0\), \(a,\varepsilon,d\in\mathbb R\) and \(0<x_0<A_{a,b}\).
    Then the Taylor series of \(h_{a,b,\varepsilon,d}\) at \(x_0\) has radius of convergence
    \begin{equation}\label{eq:positive-centre-radius}
        R_{a,b,\varepsilon,d}(x_0)=\min_{\xi\in\mathcal E_{a,b,\varepsilon,d}}|x_0-\xi|,\qquad \min\varnothing\coloneqq+\infty.
    \end{equation}
\end{theorem}

\begin{proof}
    \textbf{Step 1. The upper bound.} We prove \(R_{a,b,\varepsilon,d}(x_0)\leq|x_0-\xi|\) for each \(\xi\in\mathcal E_{a,b,\varepsilon,d}\). Let \(T_{a,b,\varepsilon,d,x_0}\) be the Taylor sum on \(D=B(x_0,R_{a,b,\varepsilon,d}(x_0))\). By real analyticity, \(T_{a,b,\varepsilon,d,x_0}=h_{a,b,\varepsilon,d}\) on \(D\cap(0,A_{a,b})\). We start by assuming that \(0\in\mathcal E_{a,b,\varepsilon,d}\). If \(0\in D\), the Taylor sum would extend \(h_{a,b,\varepsilon,d}\) holomorphically through \(0\), contrary to \cref{lem:model-origin-criterion}. Hence \(0\notin D\) and \(R_{a,b,\varepsilon,d}(x_0)\leq x_0\).
    If \(A_{a,b}\in\mathcal E_{a,b,\varepsilon,d}\), then \(a<1\) and \cref{prop:endpoint-taylor} shows that \(h_{a,b,\varepsilon,d}\) is singular at \(A_{a,b}\). Thus \(A_{a,b}\notin D\) and \(R_{a,b,\varepsilon,d}(x_0)\leq A_{a,b}-x_0\).

    Suppose now that \(C_{a,b}\in\mathcal E_{a,b,\varepsilon,d}\). Then \(0<b\leq1\), \(a>b\) and, by \cref{rem:reflected-centre-taylor}, \(\widehat h_{a,b,\varepsilon,d}\) is singular at \(A_{a^*,b}\). By \cref{cor:model-real-interval-images}, \(r_{a,b}(v+i0)\) traces the open segment from \(0\) to \(C_{a,b}\) as \(v\) decreases from \(0\) to \(-\infty\). With \(t=|r_{a,b}(v+i0)|\), we have for every \(a>b>0\)
    \begin{equation}\label{eq:positive-centre-ray}
        r_{a,b}(v+i0)=te^{i\pi b},\qquad
        g_{b,\varepsilon,d}(v+i0)=e^{i\pi b\varepsilon}\widehat h_{a,b,\varepsilon,d}(t),
        \qquad 0<t<A_{a^*,b}.
    \end{equation}
    For \(v<0\), taking boundary values in \cref{eq:model-r-duality} gives \(t=r_{a^*,b}(v/(v-1))\). Applying \cref{eq:positive-centre-parametrisation} at \(v/(v-1)\) to \(\widehat h_{a,b,\varepsilon,d}=h_{a^*,b,\varepsilon,-b\varepsilon-d}\) gives the second identity.
    Assume for contradiction that \(C_{a,b}\in D\) and write \(S=\{te^{i\theta}:t>0,\ 0<\theta<\pi b\}\). For \(a<1+b\), applying \(w\mapsto w^b\) in \cref{prop:model-continuation-domain} with \cref{eq:model-continuation-domain,eq:model-boundary-argument-interval} shows that \(r_{a,b}\) maps \(\mathbb H\) biholomorphically onto the convex domain
    \[
        U=r_{a,b}(\mathbb H)=S\cap\{x:\operatorname{Re}(e^{-i\pi(a-1/2)}x)<L_{a,b}/2\}.
    \]
    Indeed, for \(x=te^{i\theta}\in S\) with \(\theta\notin I_{a,b}\), the half-plane inequality also holds, since \(0<\theta\leq\pi(a-1)\) and \(\operatorname{Re}\bigl(e^{-i\pi(a-1/2)}x\bigr)=t\cos\bigl(\theta-\pi(a-1/2)\bigr)\leq0<L_{a,b}/2\). For \(a\geq1+b\), \cref{eq:radius-retained-distances,eq:main-radius-formula} give \(\rho_{a,b,\varepsilon,d}^{b}=A_{a^*,b}\), and we take \(U=S\cap B(0,A_{a^*,b})\).
    The holomorphic continuation of \(h_{a,b,\varepsilon,d}\) from the real interval \(I=(0,\min\{A_{a,b},A_{a^*,b}\})\) is given by
    \[
        h_{a,b,\varepsilon,d}\colon U\to\mathbb C,\qquad
        x\mapsto
        \begin{cases}
            g_{b,\varepsilon,d}(r_{a,b}^{-1}(x)),         & b<a<1+b,  \\
            x^\varepsilon G_{a,b,\varepsilon,d}(x^{1/b}), & a\geq1+b.
        \end{cases}
    \]
    Each formula extends holomorphically across \(I\) and agrees there with the original \(h_{a,b,\varepsilon,d}\) by \cref{eq:positive-centre-parametrisation,def:normalised-model-family}. The interval \(I\) meets \(D\) since \(x_0<A_{a,b}\) and \(|x_0-A_{a^*,b}|\leq|x_0-C_{a,b}|\). The identity theorem therefore gives \(h_{a,b,\varepsilon,d}=T_{a,b,\varepsilon,d,x_0}\) on the convex intersection \(D\cap U\). Taking boundary values at \(te^{i\pi b}\) in \cref{eq:positive-centre-ray} or in \(x^\varepsilon G_{a,b,\varepsilon,d}(x^{1/b})\), we obtain
    \[
        \widehat h_{a,b,\varepsilon,d}(t)=e^{-i\pi b\varepsilon}T_{a,b,\varepsilon,d,x_0}(te^{i\pi b})
    \]
    for \(t<A_{a^*,b}\) sufficiently close to \(A_{a^*,b}\). The right-hand side would extend \(\widehat h_{a,b,\varepsilon,d}\) holomorphically through \(A_{a^*,b}\), a contradiction. Hence \(C_{a,b}\notin D\) and \(R_{a,b,\varepsilon,d}(x_0)\leq|x_0-C_{a,b}|\).

    \textbf{Step 2. The lower bound.} Assume by contradiction that \(R_{a,b,\varepsilon,d}(x_0)<\min_{\xi\in\mathcal E_{a,b,\varepsilon,d}}|x_0-\xi|\). As recalled in \cref{subsec:complex-analytic-tools}, the Taylor sum then has a singularity \(\zeta\in\partial D\), and by conjugation we may take \(\operatorname{Im}\zeta\geq0\). Recall that for each of the intervals \(I=(-\infty,0),(0,1),(1,\infty)\), \cref{cor:model-real-interval-images} gives \(r_{a,b}(s+i0)\in\Lambda_I\) for \(s\in I\). On the same intervals, \cref{eq:positive-centre-parametrisation,eq:ca-power-boundary-values} state \(g_{b,\varepsilon,d}(s+i0)\in e^{i\phi}\mathbb R\) with \(\phi=\pi b\varepsilon,0,-\pi d\), respectively.

    Following the reflection argument in~\cite[proof of Theorem~1.1]{ding2023}, we fix one of these intervals \(I\) and let \(\sigma_{\Lambda_I}\colon\mathbb C\to\mathbb C\) denote reflection across the line \(\Lambda_I\) containing the values \(r_{a,b}(s+i0)\) for \(s\in I\). If the Taylor sum takes values in \(e^{i\phi}\mathbb R\) on an open segment of \(\Lambda_I\cap D\), the identity theorem on the convex set \(D\cap\sigma_{\Lambda_I}(D)\) gives
    \begin{equation}\label{eq:positive-centre-reflection}
        T_{a,b,\varepsilon,d,x_0}(z)
        =e^{2i\phi}\overline{T_{a,b,\varepsilon,d,x_0}(\sigma_{\Lambda_I}(z))},
        \qquad z\in D\cap\sigma_{\Lambda_I}(D).
    \end{equation}
    The line $\Lambda_I$ cannot strictly separate \(x_0\) and \(\zeta\). Indeed, we would have \(|\sigma_{\Lambda_I}(\zeta)-x_0|<|\zeta-x_0|\), and the right-hand side of \cref{eq:positive-centre-reflection} would extend the Taylor sum through \(\zeta\).

    By \cref{eq:model-boundary-limits}, the finite limits \(P\) of \(r_{a,b}(v)\) as \(v\) approaches \(0\), \(1\) or \(\infty\) in \(\mathbb H\) are \(0\), \(A_{a,b}\) when \(a<1\), and \(C_{a,b}\) when \(a>b\), respectively.
    Choose \(y\in D\cap\mathbb H\) arbitrarily close to \(x_0\) so that the open segment from \(y\) to \(\zeta\) avoids every finite value \(P\) in \cref{eq:model-boundary-limits} and meets a line \(\Lambda_I\) only if that line strictly separates \(x_0\) from \(\zeta\). To do so, perturb a point of \((x_0,\zeta)\) near \(x_0\) slightly into \(\mathbb H\), off the three lines and the lines through \(\zeta\) and a distinct \(P\). With \(y\) chosen, define \(\gamma_1,\gamma_2\colon[0,1]\to\mathbb C\) by
    \[
        \gamma_1(t)=x_0+t(y-x_0),\qquad \gamma_2(t)=y+t(\zeta-y).
    \]
    Let \(\gamma=\gamma_1*\gamma_2\colon[0,1]\to\mathbb C\) be their concatenation, with \(\gamma(t/2)=\gamma_1(t)\) and \(\gamma((1+t)/2)=\gamma_2(t)\) for \(0\leq t\leq1\). We may choose \(y\) close enough to \(x_0\) that the Euclidean length \(\ell(\gamma)\) is less than \(|x_0-\xi|\) for every \(\xi\in\mathcal E_{a,b,\varepsilon,d}\). Indeed, as \(y\to x_0\), we have \(\ell(\gamma)=|y-x_0|+|\zeta-y|\to|\zeta-x_0|=R_{a,b,\varepsilon,d}(x_0)\), and by assumption this limit is strictly smaller than \(\min_{\xi\in\mathcal E_{a,b,\varepsilon,d}}|x_0-\xi|\).

    Choose \(y\) close enough to \(x_0\) that the segment from \(x_0\) to \(y\) lies in the domain of the local inverse \(r_{a,b}^{-1}\) at \(x_0\). For \(0\leq t\leq1/2\), set \(\nu(t)=r_{a,b}^{-1}(\gamma(t))\). Then \(\nu(0)=v_0\) and \(r_{a,b}(\nu(t))=\gamma(t)\).
    On the first segment, \(\nu(t)\in\mathbb H\) for \(0<t\leq1/2\). Indeed, \(r_{a,b}^{-1}\) is real on the real axis near \(x_0\) and \((r_{a,b}^{-1})'(x_0)=1/r_{a,b}'(v_0)>0\). It therefore maps points of \(\mathbb H\) sufficiently close to \(x_0\) into \(\mathbb H\). This applies to \(\gamma(t)=\gamma_1(2t)\), since \(\operatorname{Im}\gamma_1(2t)=2t\operatorname{Im}y>0\) for \(0<t\leq1/2\).

    At \(y=\gamma_1(1)=\gamma_2(0)\), we have \(\nu(1/2)=r_{a,b}^{-1}(y)\in\mathbb H\). The same local inverse is defined near \(y\). Since it is continuous and \(\mathbb H\) is open, we may set
    \[
        \nu\bigl((1+s)/2\bigr)=r_{a,b}^{-1}\bigl(\gamma_2(s)\bigr)\in\mathbb H
        \qquad\text{for all sufficiently small \(s\geq0\).}
    \]
    At \(s=0\) this agrees with the value of \(\nu(1/2)\) on the first segment. For small \(s>0\) it defines \(\nu\) just beyond \(y\) on the second segment.
    We now continue the local inverse along \(\gamma_2\) for as long as its values stay in \(\mathbb H\). At each value \(v\in\mathbb H\) reached in this way, \(r_{a,b}'(v)\ne0\) by \cref{eq:model-r-derivative}, so the inverse function theorem gives a local inverse near \(r_{a,b}(v)\) with values in \(\mathbb H\). Let \([0,s_*)\subseteq[0,1)\) be the maximal interval on which this continuation is defined with values in \(\mathbb H\). The construction at \(y\) gives \(s_*>0\), and for every \(0\leq s<s_*\) we have
    \[
        \nu\bigl((1+s)/2\bigr)\in\mathbb H,\qquad
        r_{a,b}\bigl(\nu((1+s)/2)\bigr)=\gamma_2(s).
    \]
    Along this portion of \(\gamma\), \(g_{b,\varepsilon,d}(\nu(t))=T_{a,b,\varepsilon,d,x_0}(\gamma(t))\) by analytic continuation.

    We show that \(s_*=1\). Suppose \(s_*<1\), so that the point \(\gamma_2(s_*)=y+s_*(\zeta-y)\) lies on the open segment from \(y\) to \(\zeta\). By our choice of \(y\), this segment avoids every finite value \(P\) in \cref{eq:model-boundary-limits}, so \(\gamma_2(s_*)\ne P\) for each such \(P\).
    Take any sequence \(s_n\uparrow s_*\) with \(0\leq s_n<s_*\) and put \(v_n=\nu((1+s_n)/2)\in\mathbb H\). Then, we find
    \[
        r_{a,b}(v_n)=\gamma_2(s_n)\longrightarrow\gamma_2(s_*).
    \]
    If \((v_n)\) were unbounded, some subsequence would satisfy \(\lvert v_{n_j}\rvert\to\infty\). By \cref{eq:model-boundary-limits}, \(r_{a,b}(v_{n_j})\) would then tend to \(C_{a,b}\) if \(a>b\) and to \(\infty\) if \(a\leq b\). Both cases contradict convergence to \(\gamma_2(s_*)\), which is finite and differs from every \(P\). Thus \((v_n)\) is bounded, and by Bolzano--Weierstrass it has a subsequence converging to some \(p\in\overline{\mathbb H}\). The limits at \(0\) and \(1\) in \cref{eq:model-boundary-limits} likewise exclude \(p=0\) and \(p=1\).
    Both \(r_{a,b}\) and \(g_{b,\varepsilon,d}\) are holomorphic near \(p\) by continuation from \(\mathbb H\), with \(r_{a,b}'(p)\ne0\). The inverse near \(\gamma_2(s_*)\) therefore continues the solution, so \(p\) must be real. On the image of a real interval about \(p\), the Taylor sum then takes values in \(e^{i\phi}\mathbb R\). The line containing this image strictly separates \(x_0\) and \(\zeta\), contrary to \cref{eq:positive-centre-reflection}. We conclude that \(s_*=1\) and \(\nu(t)\) is defined for every \(0\leq t<1\).

    We can now study \(\nu(t)\) as \(t\uparrow1\), when \(\gamma(t)\to\zeta\).
    Suppose that \(\nu(t)\) has a finite accumulation point \(p\notin\{0,1\}\) as \(t\uparrow1\). Then there are \(t_n\uparrow1\) such that \(\nu(t_n)\to p\). Since \(p\in\overline{\mathbb H}\setminus\{0,1\}\), both \(r_{a,b}\) and \(g_{b,\varepsilon,d}\) are holomorphic near \(p\), using their extensions from \(\mathbb H\) if \(p\) is real. By continuity,
    \[
        r_{a,b}(p)=\lim_{n\to\infty}r_{a,b}(\nu(t_n))=\lim_{n\to\infty}\gamma(t_n)=\zeta.
    \]
    Since \(r_{a,b}(p)=\zeta\) and \(r_{a,b}'(p)\ne0\), the holomorphic inverse function theorem gives, for some \(\delta>0\), a local inverse \(\psi\colon B(\zeta,\delta)\to\mathbb C\) satisfying \(\psi(\zeta)=p\) and \(r_{a,b}(\psi(x))=x\) for every \(x\in B(\zeta,\delta)\). We take \(\delta\) small enough that \(g_{b,\varepsilon,d}\) is holomorphic on \(\psi(B(\zeta,\delta))\). For all sufficiently large \(n\), we have \(\psi(\gamma(t))=\nu(t)\) for \(t\) near \(t_n\). Indeed, since \(\nu(t_n)\to p\) and \(\nu\) is continuous, \(\nu(t)\) lies in the neighbourhood \(\psi(B(\zeta,\delta))\) of \(p\) for such \(n\) and \(t\). In this neighbourhood, \(\psi(\gamma(t))\) is the unique preimage of \(\gamma(t)=r_{a,b}(\nu(t))\). Fix such an \(n\). For \(t\) near \(t_n\), the identity along \(\gamma\) gives
    \[
        (g_{b,\varepsilon,d}\circ\psi)(\gamma(t))=g_{b,\varepsilon,d}(\nu(t))=T_{a,b,\varepsilon,d,x_0}(\gamma(t)).
    \]
    Thus \(g_{b,\varepsilon,d}\circ\psi\) and the Taylor sum agree on a segment through \(\gamma(t_n)\) in \(D\cap B(\zeta,\delta)\). Both functions are holomorphic on this connected intersection, so the identity theorem gives equality throughout it. Since \(g_{b,\varepsilon,d}\circ\psi\) is holomorphic on \(B(\zeta,\delta)\), it extends the Taylor sum through \(\zeta\), contrary to the choice of \(\zeta\), ruling out every finite accumulation point of \(\nu(t)\) except \(0\) and \(1\).

    We now show that \(\nu(t)\) actually has a limit as \(t\uparrow1\).
    Suppose \(p\in\{0,1\}\) is an accumulation point. If \(\nu(t)\) did not converge to \(p\), then for some \(0<\delta<1/2\) it would enter and leave \(B(p,\delta)\) arbitrarily close to \(t=1\). By continuity, we could choose \(t_n\uparrow1\) with \(\lvert\nu(t_n)-p\rvert=\delta\). This circle is compact and contains neither \(0\) nor \(1\), so a subsequence of \((\nu(t_n))\) would converge to a finite accumulation point outside \(\{0,1\}\), which we have ruled out. Thus \(\nu(t)\to p\). If \(\nu(t)\) has no finite accumulation point as \(t\uparrow1\), then \(\lvert\nu(t)\rvert\to\infty\), since any bounded sequence \((\nu(t_n))\) with \(t_n\uparrow1\) would have a convergent subsequence.

    Since \(r_{a,b}(\nu(t))=\gamma(t)\) for \(0\leq t<1\), we have
    \[
        \zeta=\lim_{t\uparrow1}\gamma(t)=\lim_{t\uparrow1}r_{a,b}(\nu(t)).
    \]
    We apply \cref{eq:model-boundary-limits} along \(v=\nu(t)\). If \(\nu(t)\to0\), then \(\zeta=0\). If \(\nu(t)\to1\), finiteness of \(\zeta\) requires \(a<1\), and \(\zeta=A_{a,b}\). If \(\lvert\nu(t)\rvert\to\infty\), finiteness of \(\zeta\) requires \(a>b\), and \(\zeta=C_{a,b}\).

    Suppose that the quadruple in \cref{tab:positive-centre-candidates} corresponding to the limit of \(\nu(t)\) satisfied the origin criterion. Then \cref{lem:model-origin-criterion,prop:endpoint-taylor,rem:reflected-centre-taylor} would give a holomorphic function \(F\colon B(\zeta,\delta)\to\mathbb C\), for some \(\delta>0\), with \(g_{b,\varepsilon,d}(v)=F(r_{a,b}(v))\). For sufficiently small \(\eta>0\), this identity holds on \(0<v<\eta\) if \(\nu(t)\to0\), and on \(1-\eta<v<1\) if \(\nu(t)\to1\). If \(\lvert\nu(t)\rvert\to\infty\), we use \(v<-M\) for sufficiently large \(M>0\), where the boundary values from \(\mathbb H\) satisfy \(g_{b,\varepsilon,d}(v+i0)=F(r_{a,b}(v+i0))\) by \cref{eq:positive-centre-ray}. In each case both sides extend holomorphically across the indicated interval, so the identity theorem gives \(g_{b,\varepsilon,d}(v)=F(r_{a,b}(v))\) for \(v\in\mathbb H\) sufficiently close to the corresponding point \(0\), \(1\) or \(\infty\). Taking \(v=\nu(t)\), we would have, for \(t<1\) sufficiently close to \(1\),
    \[
        F(\gamma(t))=F(r_{a,b}(\nu(t)))=g_{b,\varepsilon,d}(\nu(t))=T_{a,b,\varepsilon,d,x_0}(\gamma(t)).
    \]
    By the identity theorem, \(F\) would agree with the Taylor sum on \(D\cap B(\zeta,\delta)\) and thus extend it through \(\zeta\). This contradicts the choice of \(\zeta\) as a singularity. Hence the quadruple fails the origin criterion.

    Since \(\zeta\in\partial D\), our assumption gives
    \[
        |\zeta-x_0|=R_{a,b,\varepsilon,d}(x_0)<\min_{\xi\in\mathcal E_{a,b,\varepsilon,d}}|\xi-x_0|,
    \]
    so \(\zeta\notin\mathcal E_{a,b,\varepsilon,d}\). If \(\nu(t)\to0\), then \((a,b,\varepsilon,d)\) fails the origin criterion, so the first row of \cref{tab:positive-centre-candidates} gives \(\zeta=0\in\mathcal E_{a,b,\varepsilon,d}\). If \(\nu(t)\to1\), then \((1-b,1-a,d/(1-a),b\varepsilon)\) fails the origin criterion. Since \(a<1\) in this case, the second row gives \(\zeta=A_{a,b}\in\mathcal E_{a,b,\varepsilon,d}\). Both cases are therefore excluded.
    It follows that \(\lvert\nu(t)\rvert\to\infty\), \(\zeta=C_{a,b}\) and \(a>b\). In this case it is \((a,a-b,-(b\varepsilon+d)/(a-b),d)\) that fails the origin criterion. If \(b\leq1\), the third row would give \(\zeta=C_{a,b}\in\mathcal E_{a,b,\varepsilon,d}\). Hence \(b>1\), and we are left with \(a>b>1\).

    We rule out this last case by comparing two estimates for \(\ell(\gamma)\). Suppose that \(0\notin\mathcal E_{a,b,\varepsilon,d}\). Since the parameter condition in the first row of \cref{tab:positive-centre-candidates} holds for every \(a\in\mathbb R\) and \(b>0\), the original quadruple \((a,b,\varepsilon,d)\) must satisfy the origin criterion. Now \(0<1/b<1\) excludes \cref{item:origin-integer}, and \(2a>2b>1+b\) excludes \cref{item:origin-symmetry}. Thus \(\varepsilon\) is a nonnegative integer and \cref{item:origin-constant} gives \(G_{a,b,\varepsilon,d}\equiv1\) near \(0\). It follows that \(h_{a,b,\varepsilon,d}(x)=x^\varepsilon\) for small positive \(x\), and hence throughout \((0,A_{a,b})\) by real analyticity. This polynomial has infinite radius of convergence at \(x_0\), contrary to our assumption. Thus \(0\in\mathcal E_{a,b,\varepsilon,d}\). We chose \(\gamma\) so that \(\ell(\gamma)<|x_0-\xi|\) for every \(\xi\in\mathcal E_{a,b,\varepsilon,d}\). Taking \(\xi=0\) gives \(\ell(\gamma)<x_0\).

    To obtain the opposite inequality, put \(s(t)=|1-\nu(t)|\). We have \(s(0)=1-v_0<1\) and \(s(t)\to\infty\) as \(t\uparrow1\). Let \(t_1\) be the first time at which \(s(t_1)=1\). For \(0\leq t\leq t_1\), the triangle inequality gives \(|\nu(t)|\geq 1-s(t)\geq0\). Moreover, \(|s(t+h)-s(t)|\leq|\nu(t+h)-\nu(t)|\), so \(|s'(t)|\leq|\nu'(t)|\) wherever the derivatives exist. Since \(\gamma(t)=r_{a,b}(\nu(t))\) and \(b-1>0\), the chain rule and \cref{eq:model-r-derivative} give
    \[
        |\gamma'(t)|=b|\nu(t)|^{b-1}s(t)^{-a}|\nu'(t)|
        \geq b(1-s(t))^{b-1}s(t)^{-a}|s'(t)|.
    \]
    Integrating up to \(t_1\) and using \(|s'(t)|\geq s'(t)\) with the nonnegative weight \(b(1-s(t))^{b-1}s(t)^{-a}\), we obtain
    \[
        \begin{aligned}
            \ell(\gamma) & \geq\int_0^{t_1}|\gamma'(t)|\,dt
            \geq b\int_0^{t_1}(1-s(t))^{b-1}s(t)^{-a}s'(t)\,dt     \\
                         & =b\int_{1-v_0}^{1}(1-s)^{b-1}s^{-a}\,ds
            =b\int_0^{v_0}u^{b-1}(1-u)^{-a}\,du=r_{a,b}(v_0)=x_0,
        \end{aligned}
    \]
    where we used \(u=1-s\) and \cref{eq:positive-centre-parametrisation}. This contradicts \(\ell(\gamma)<x_0\) and proves the lower bound. Together with the upper bound from Step~1, this gives \cref{eq:positive-centre-radius}.
\end{proof}

\begin{remark}
    When \(a>b>1\), the finite limit \(C_{a,b}\) can be a point at which \(h_{a,b,\varepsilon,d}\) is holomorphic.
    Take \((a,b,\varepsilon,d)=(3,2,0,1)\). Then \(a^*=1+2-3=0\) and \(A_{0,2}=2\int_0^1 t\,dt=1\), so \(C_{3,2}=A_{0,2}e^{2\pi i}=1\).
    For \(0<v<1\), \cref{eq:positive-centre-parametrisation} gives
    \[
        x=r_{3,2}(v)=2\int_0^v\frac{t}{(1-t)^3}\,dt=\left(\frac{v}{1-v}\right)^2,
        \qquad h_{3,2,0,1}(x)=1-v.
    \]
    Since \(v/(1-v)>0\), we have \(\sqrt{x}=v/(1-v)\) and hence \(v=\sqrt{x}/(1+\sqrt{x})\). Substituting into \(h_{3,2,0,1}(x)=1-v\) gives \(h_{3,2,0,1}(x)=1/(1+\sqrt{x})\) for \(x>0\). The principal square root gives a holomorphic extension to \(\{\operatorname{Re}x>0\}\), in particular to a neighbourhood of \(C_{3,2}=1\).

    For every \(x_0>0\), the disk \(B(x_0,x_0)\) lies in \(\{\operatorname{Re}x>0\}\), and its boundary contains \(0\). Since \(h_{3,2,0,1}(x)=1-\sqrt{x}+O(x)\) as \(x\downarrow0\), the function is singular at \(0\). Thus \(R_{3,2,0,1}(x_0)=x_0\), and in particular \(R_{3,2,0,1}(1)=1\). The quadruple in the \(C_{a,b}\) row of \cref{tab:positive-centre-candidates} is \((3,1,-1,1)\), which fails the origin criterion since its third entry is negative. If we omitted the condition \(b\leq1\), this row would contribute \(|1-C_{3,2}|=0\) to the minimum in \cref{eq:positive-centre-radius} at \(x_0=1\), giving radius of convergence \(0\) although \(R_{3,2,0,1}(1)=1\).
\end{remark}

%% file: 40-trigonometric-and-hyperbolic-functions.tex
\section{Specialisation to the generalised trigonometric and hyperbolic functions}\label{sec:trigonometric-hyperbolic}

Throughout this section, \(p\neq0\), \(q>0\), \(a=1/p\) and \(b=1/q\). The quantities \(A_{a,b}=\pi_{p,q}/2\) and \(A_{a^*,b}=M_{p,q}\) are finite precisely when \(a<1\) and \(a>b\), respectively.
We first apply \cref{thm:main} to determine the radii of convergence at \(0\) of the twelve functions in \cref{tab:model-family}.

\begin{proof}[Proof of \cref{thm:named-radii}]
    Substituting the six choices of \((\varepsilon,d)\) from \cref{tab:model-family} into \cref{eq:radius-retained-distances} and applying the origin criterion gives the three distance columns of \cref{tab:named-radii}. By \cref{thm:main}, the radius of convergence is the minimum of the retained distances, and duality gives the same radius for each hyperbolic partner. The order in \cref{tab:radius-candidate-order} follows from \cref{eq:radius-sine-relations} and, when \(b<a<1\), from \(A_{a,b}=bB(b,1-a)\) and \(A_{a^*,b}=bB(b,a-b)\), since \(B(b,s)\) decreases with \(s>0\).
\end{proof}

By real analyticity, the agreement near \(0\) between each function and the sum of its expansion, established in \cref{tab:model-family}, extends to \(0<x<\min\{R_{a,b,\varepsilon,d},A_{a,b}\}\) for each trigonometric function and to \(0<x<\min\{R_{a,b,\varepsilon,d},A_{a^*,b}\}\) for its hyperbolic partner. Extending the sum by the parity of the function gives the same equality on the reflected interval.

On the diagonal \(p=q>0\), we have \(a=b=1/p\), so the only candidates in \cref{tab:named-radii} are \(A_{1/p,1/p}=\pi_p/2\) for \(p>1\) and \(L_{1/p,1/p}=2\pi/p\) for \(p\le2\). For \(p>1\) with \(p/(p-1)\notin\mathbb N\), we recover Peetre's result that the continuation of \(\sinh_p\) along \(x=t e^{i\pi/p}\), \(0<t<A_{1/p,1/p}\), is singular at \(x=A_{1/p,1/p}e^{i\pi/p}\)~\cite[\S~5, (6)]{peetre1994}. As \(p\) goes from \(1\) to \(2\), the ratio \((2\pi/p)/A_{1/p,1/p}=2\sin(\pi/p)\) in \cref{eq:radius-sine-relations} increases from \(0\) to \(2\) and equals \(1\) when \(p=6/5\). For \(6/5<p<2\), \(m=p/(p-1)\) is an integer precisely at \(p=5/4,4/3,3/2\). This gives \cref{tab:named-diagonal-radii}. In particular, \(R_{8/7}=7\pi/4<\pi_{8/7}/2\).

\begin{table}[!htb]
    \centering
    \begin{tblr}{colspec={|l|c|c|c|},row{2}={bg=black!6,font=\bfseries\boldmath}}
        \SetCell[r=2]{l,m} Range of \(p\)
                                & \(\sin_p,\ \cos_p\)           & \(\tan_p,\ \sec_p\)                         & \(\cot_p,\ \csc_p\)                 \\
                                & \(\sinh_p,\ \cosh_p\)         & \(\tanh_p,\ \operatorname{sech}_p\)         & \(\coth_p,\ \operatorname{csch}_p\) \\
        \(0<p\le6/5,\ p\ne1\)   & \(2\pi/p\)                    & \(2\pi/p\)                                  & \(2\pi/p\)                                  \\
        \(p=1\)                 & \(+\infty\)                   & \(+\infty\)                                 & \(2\pi\)                                    \\
        \(p\in\{5/4,4/3,3/2\}\) & \(2\pi/p\)                    & \(\pi_p/2\)                                 & \(2\pi/p\)                                  \\
        \(p=2\)                 & \(+\infty\)                   & \(\pi/2\)                                   & \(\pi\)                                     \\
        All other \(p>6/5\)     & \(\pi_p/2\)                   & \(\pi_p/2\)                                 & \(\pi_p/2\)                             \\
    \end{tblr}
    \caption{Radii of convergence at \(0\) on the diagonal \(p=q>0\).}
    \label{tab:named-diagonal-radii}
\end{table}

For each of the twelve functions, \cref{tab:named-entire} lists the pairs \((p,q)\) for which its expansion at \(0\) has infinite radius of convergence and gives the corresponding formulas, obtained by substituting the parameters from \cref{tab:model-family} into \cref{tab:model-entire-h} and applying \cref{eq:model-duality} for the hyperbolic functions. In every case omitted from the table, including cotangent and hyperbolic cotangent for all \(p\ne0\) and \(q>0\), the expansion at \(0\) has finite radius of convergence.

\begin{table}[!htb]
    \centering
    \begin{tblr}{colspec={|c|c|c|c|},colsep=5pt,hline{5,9}={0.8pt}}
        \((p,q)\)                                                 & Functions                                                                                    & Trigonometric                  & Hyperbolic                  \\
        \(\bigl(\tfrac{q}{q+1},q\bigr),\quad q\notin\mathbb N\)   & tangent
                                                                  & \(x(1+x^q)\)                                                                                 & \(x(1-x^q)\)                                                 \\
        \(\bigl(\tfrac{1}{n+1},\tfrac1n\bigr),\quad n\ge2\)       & secant
                                                                  & \((1+x^{1/n})^{n+1}\)                                                                        & \((1-x^{1/n})^{n+1}\)                                        \\
        \(\bigl(\tfrac{1}{n+1},\tfrac1n\bigr)\)                   & cosecant
                                                                  & \((1+x^{1/n})^n/x\)                                                                          & \((1-x^{1/n})^n/x\)                                          \\
        \((1,1)\)                                                 & sine, cosine                                                                                 & \(1-e^{-x},\ e^{-x}\)          & \(e^x-1,\ e^x\)             \\
        \((1,1)\)                                                 & tangent, secant                                                                              & \(e^x-1,\ e^x\)                & \(1-e^{-x},\ e^{-x}\)       \\
        \((2,2)\)                                                 & sine, cosine                                                                                 & \(\sin x,\ \cos x\)            & \(\sinh x,\ \cosh x\)       \\
        \((1,2)\)                                                 & tangent, secant                                                                              & \(\sinh x\cosh x,\ \cosh^2 x\) & \(\sin x\cos x,\ \cos^2 x\) \\
        \(\bigl(1+\tfrac1j,1\bigr)\)                              & {sine\\cosine}
                                                                  & {\(1-\bigl(1-\tfrac{x}{j+1}\bigr)^{j+1}\)\\ \(\bigl(1-\tfrac{x}{j+1}\bigr)^j\)}
                                                                  & {\(\bigl(1+\tfrac{x}{j+1}\bigr)^{j+1}-1\)\\ \(\bigl(1+\tfrac{x}{j+1}\bigr)^j\)}                                                                             \\
        \(\bigl(\tfrac{j}{j+1},1\bigr)\)                          & {tangent\\secant}
                                                                  & {\(\bigl(1+\tfrac{x}{j}\bigr)^{j+1}-1-\tfrac{x}{j}\)\\ \(\bigl(1+\tfrac{x}{j}\bigr)^{j+1}\)}
                                                                  & {\(1-\tfrac{x}{j}-\bigl(1-\tfrac{x}{j}\bigr)^{j+1}\)\\ \(\bigl(1-\tfrac{x}{j}\bigr)^{j+1}\)}                                                                \\
        \(\bigl(\tfrac{q}{q+1},q\bigr),\quad q\in\{2,3,\ldots\}\) & tangent
                                                                  & \(x(1+x^q)\)                                                                                 & \(x(1-x^q)\)                                                 \\
    \end{tblr}
    \caption{Trigonometric and hyperbolic functions whose expansions at \(0\) have infinite radius of convergence. The three blocks list, in order, functions singular at \(0\), transcendental entire functions and polynomials. The formulas hold for \(0<x<A_{a,b}\) in the trigonometric column and for \(0<x<A_{a^*,b}\) in the hyperbolic column, and here \(j,n\in\{1,2,\ldots\}\).}
    \label{tab:named-entire}
\end{table}

We have determined the radius of convergence for each of the twelve functions, with the cases of infinite radius listed in \cref{tab:named-entire}. When \(R_{a,b,\varepsilon,d}<\infty\), we now determine where on \(\lvert x\rvert=R_{a,b,\varepsilon,d}\) the expansion at \(0\) converges absolutely, converges conditionally or diverges. We first consider \(p<0\) or \(p>2\) in \cref{tab:named-boundary}, and then \(0<p\leq2\) in \cref{tab:named-boundary-positive}.

Write \(x=R_{a,b,\varepsilon,d}e^{i\theta}\), with \(\theta\in\mathbb R\) the chosen argument in \(x^q=\lvert x\rvert^q e^{iq\theta}\). For noninteger \(q\), the choice of argument matters. By \cref{tab:model-family}, we apply \cref{thm:boundary-convergence} to the series of \(G_{a,b,\varepsilon,d}\) at \(x^q\) for the trigonometric function and at \(-x^q\) for its hyperbolic partner. The factor \(x^\varepsilon\) has constant nonzero modulus on the circle.

Suppose first that \(p<0\) or \(p>2\). In each range, \(A_{a,b}\) is the unique minimum in every row of \cref{tab:named-radii}. The corresponding row of \cref{tab:boundary-exponents} gives \(k=0\) for sine and cosecant, \(1/(p-1)\) for cosine and cotangent, and \(-1/(p-1)\) for tangent and secant. Since \(\lvert 1/(p-1)\rvert<1\), the sign of \(k\) gives the classification in \cref{tab:named-boundary} for every \(q>0\).

\begin{table}[!htb]
    \centering
    \begin{tblr}{width=\linewidth,colspec={|l|X[c]|X[c]|}}
        Functions                                  & \(p<0,\ q>0\)         & \(p>2,\ q>0\)         \\
        \(\sin_{p,q},\ \sinh_{p,q}\)               & Absolute everywhere   & Absolute everywhere   \\
        \(\cos_{p,q},\ \cosh_{p,q}\)               & Conditional elsewhere & Absolute everywhere   \\
        \(\tan_{p,q},\ \tanh_{p,q}\)               & Absolute everywhere   & Conditional elsewhere \\
        \(\sec_{p,q},\ \operatorname{sech}_{p,q}\) & Absolute everywhere   & Conditional elsewhere \\
        \(\cot_{p,q},\ \coth_{p,q}\)               & Conditional elsewhere & Absolute everywhere   \\
        \(\csc_{p,q},\ \operatorname{csch}_{p,q}\) & Absolute everywhere   & Absolute everywhere   \\
    \end{tblr}
    \caption{Convergence at \(x=R_{a,b,\varepsilon,d}e^{i\theta}\) for \(p<0\) or \(p>2\). In the entries marked \emph{conditional elsewhere}, the trigonometric series diverges at \(x\) exactly when \(e^{iq\theta}=1\) and the hyperbolic series diverges at \(x\) exactly when \(e^{iq\theta}=-1\).}
    \label{tab:named-boundary}
\end{table}

We next consider \(0<p\leq2\). For cosine, tangent, secant, cotangent, cosecant and their hyperbolic partners, the series either converges absolutely and uniformly on the whole circle or diverges everywhere, since \(k\leq-1\) at every point of \(\mathcal B_{a,b,\varepsilon,d}\). Only the sine and hyperbolic sine series can converge conditionally in this range. Both converge absolutely and uniformly if \(q\leq p\). For \(q>p\), only the distance \(A_{a^*,b}\) can give \(k<0\) for sine, with \(k=-p/(q-p)\). If \(A_{a^*,b}=R_{p,q}\) and \(q>2p\), then \(-1<k<0\). In this case, fix a point \(x=R_{p,q}e^{i\theta}\) with chosen argument \(\theta\). The sine series diverges at \(x\) exactly when \(e^{iq\theta}=-1\), and the hyperbolic sine series diverges at \(x\) exactly when \(e^{iq\theta}=1\). Each series converges conditionally at \(x\) if its condition for divergence fails.
For \cref{tab:named-boundary-positive}, we write
\begin{equation}\label{eq:named-boundary-parameters}
    u_q=\frac{2q}{q+1},\qquad v_q=\frac{6q}{q+6},\qquad E=\{1+1/j:j\in\mathbb N\}.
\end{equation}
The integer conditions involving \(\alpha=p/(q-p)\) or \(\beta=pq/(q-p)\) apply only for \(q>p\). Substituting \(a=1/p\) and \(b=1/q\) in \cref{tab:named-radii,tab:radius-candidate-order} gives the conditions in each row. For a given pair of functions, the last column applies when \((p,q)\) satisfies the range and every additional condition in its row. If no row for that pair applies, both series converge absolutely and uniformly on the whole circle.

\begin{table}[!htb]
    \centering
    \begin{tblr}{width=\linewidth,colspec={|l|c|X[c]|X[c]|},rows={valign=m}}
        Functions                                  & Range                                                                                                                     & Conditions (all required)                                          & Behaviour at \(x\)    \\
        \SetCell[r=2]{l,m} \(\sin_{p,q},\ \sinh_{p,q}\)
                                                   & \(p<q\leq2p\)                                                                                                             & {\(p\leq u_q\) or \(p\in E\)\\ \(p\leq v_q\) or \(q\in\mathbb N\)} & Divergence everywhere \\
                                                   & \(q>2p\)                                                                                                                  & \(p\leq u_q\) or \(p\in E\)
                                                   & {\(\sin_{p,q}\) diverges if \(e^{iq\theta}=-1\)\\ \(\sinh_{p,q}\) diverges if \(e^{iq\theta}=1\)\\ Conditional elsewhere}                                                                                              \\
        \(\cos_{p,q},\ \cosh_{p,q}\)               & \(p<q\)
                                                   & {\(p\leq u_q\) or \(p\in E\)\\ \(p\leq v_q\) or \(q\in\mathbb N\)}                                                        & Divergence everywhere                                                                      \\
        \(\tan_{p,q},\ \tanh_{p,q}\)               & \(1<p\leq2\)
                                                   & {\(p\geq6/5\) or \(q\in\mathbb N\)\\ \(p\geq u_q\) or \(\beta\in\mathbb N\)}                                              & Divergence everywhere                                                                      \\
        \(\sec_{p,q},\ \operatorname{sech}_{p,q}\) & \(1<p\leq2\)
                                                   & {\(p\geq6/5\) or \(q\in\mathbb N\)\\ \(p\geq u_q\) or \((\alpha,\beta)\in\mathbb N^2\)}                                   & Divergence everywhere                                                                      \\
        \(\cot_{p,q},\ \coth_{p,q}\)               & \(0<p\leq2\)
                                                   & \(p\leq\max\{6/5,u_q\}\) or \(p\in E\)                                                                                    & Divergence everywhere                                                                      \\
        \(\csc_{p,q},\ \operatorname{csch}_{p,q}\) & \(0<p\leq2\)
                                                   & {\(p\leq6/5\) or \(p\in E\)\\ \(p\geq v_q\) or \((\alpha,\beta)\in\mathbb N^2\)}                                          & Divergence everywhere                                                                      \\
    \end{tblr}
    \caption{Convergence at \(x=R_{a,b,\varepsilon,d}e^{i\theta}\) for \(0<p\leq2\) and finite \(R_{a,b,\varepsilon,d}\), with \(u_q,v_q,E\) as in \cref{eq:named-boundary-parameters}. Outside the cases listed, convergence is absolute and uniform on the whole circle.}
    \label{tab:named-boundary-positive}
\end{table}

For example, when \((p,q)=(8/5,4)\), we have \(q>2p\) and \(p=u_4\), so the second sine row of \cref{tab:named-boundary-positive} applies. For sine, \(e^{4i\theta}=-1\) gives \(4\theta=\pi+2\pi j\), and for hyperbolic sine, \(e^{4i\theta}=1\) gives \(4\theta=2\pi j\), with \(j\in\mathbb Z\). Substituting these angles into \(x=R_{8/5,4}e^{i\theta}\) gives the four points of divergence \(x=R_{8/5,4}e^{i(\pi/4+j\pi/2)}\) for sine and \(x=R_{8/5,4}e^{ij\pi/2}\) for hyperbolic sine, with \(j=0,1,2,3\). Each series converges conditionally at every other point of the circle. For the same parameters, the cosine, tangent, secant and cotangent pairs diverge on their whole circles and the cosecant pair converges absolutely on its circle. On the diagonal \(p=q>1\), \cref{tab:named-boundary,tab:named-boundary-positive} give absolute convergence of the sine series on \(\lvert x\rvert=R_p\) whenever \(R_p<\infty\).

\begin{remark}\label{rem:sine-boundary-limits}
    Let \(q\to\infty\) with \(p=p(q)\geq p_0>2\), and take \(x=(\pi_{p,q}/2)e^{i\theta}\). By \cref{tab:model-family,prop:large-q-limits}, the sums of the sine and cosecant expansions at \(x\) tend uniformly in \(\theta\) to \(e^{i\theta}\) and \(e^{-i\theta}\), respectively, with error \(O_{p_0}(q^{-1})\). The second conjecture in~\cite[Figure~3]{girg-kotrla2015} concerns the real and imaginary parts of the sum of the sine series as \(p=q\to\infty\) through the integers. Since \(e^{i\theta}=\cos\theta+i\sin\theta\), the estimate gives uniform convergence to \(\cos\theta\) and \(\sin\theta\), respectively, with error \(O(p^{-1})\).

    Replacing \(\theta\) by \(\theta+\pi/q\) and multiplying by \(e^{-i\varepsilon\pi/q}\) gives the same estimates for their hyperbolic partners. For cosine, cotangent and their hyperbolic partners, \(d=a>0\), so the series converge absolutely at every angle for each \(q\) and their sums have no uniform limit as \(q\to\infty\). The tangent and secant series diverge precisely when \(e^{iq\theta}=1\), and their hyperbolic partners precisely when \(e^{iq\theta}=-1\), by \cref{tab:named-boundary}.
\end{remark}

Each function is initially defined for \(0<x<X\), where \(X=A_{a,b}\) for a trigonometric function and \(X=A_{a^*,b}\) for its hyperbolic partner. Its expansion centred at \(0\) agrees with the function for \(0<x<\min\{R_{a,b,\varepsilon,d},X\}\). If \(R_{a,b,\varepsilon,d}<X\), the function is still defined for \(R_{a,b,\varepsilon,d}<x<X\), although the expansion diverges there. When \(X<\infty\), we ask whether the expansion converges at \(X\) itself. It converges absolutely at \(X\) if \(X<R_{a,b,\varepsilon,d}\) and diverges there if \(X>R_{a,b,\varepsilon,d}\). If \(X=R_{a,b,\varepsilon,d}\), we take \(\theta=0\) in \cref{tab:named-boundary,tab:named-boundary-positive} to determine whether the expansion converges absolutely, converges conditionally or diverges at \(X\). Using the radii in \cref{tab:named-radii} for these comparisons gives \cref{tab:named-real-convergence}. Whenever the expansion converges at \(X\), its sum equals the limit of the function as \(x\uparrow X\), by Abel's theorem. This sum is \(1\) for \(\sin_{p,q}\) and \(\csc_{p,q}\), and \(0\) in every other case of convergence. Parity gives the same type of convergence at \(-X\).

\begin{table}[!htb]
    \centering
    \begin{tblr}{width=\linewidth,colspec={|l|c|X[c]|X[c]|},rows={valign=m},row{2}={bg=black!6,font=\bfseries\boldmath}}
        \SetCell[r=2]{l,m} Functions               & \SetCell[c=2]{c} Trigonometric at \(X=A_{a,b}\) &                                            & Hyperbolic at \(X=A_{a^*,b}\)                  \\
                                                   & \(p<0\)                                         & \(p>1\)                                    & \(0<p<q\)                                      \\
        \(\sin_{p,q},\ \sinh_{p,q}\)               & Always                                          & \(q=1\) or \((p\geq6/5\text{ and }p>u_q)\) & Never                                          \\
        \(\cos_{p,q},\ \cosh_{p,q}\)               & Never                                           & \(q=1\) or \((p\geq6/5\text{ and }p>u_q)\) & Never                                          \\
        \(\tan_{p,q},\ \tanh_{p,q}\)               & Always                                          & Never                                      & \(q=1\) or \((p<u_q\text{ and }p\leq v_q)\)    \\
        \(\sec_{p,q},\ \operatorname{sech}_{p,q}\) & Always                                          & Never                                      & \(q=1\) or \((p<u_q\text{ and }p\leq v_q)\)    \\
        \(\cot_{p,q},\ \coth_{p,q}\)               & Never                                           & \(p>\max\{6/5,u_q\}\)                      & Never                                          \\
        \(\csc_{p,q},\ \operatorname{csch}_{p,q}\) & Always                                          & \(p>6/5\) and \(p\geq u_q\)                & \(p<v_q\) and \((p\leq u_q\text{ or }p\in E)\) \\
    \end{tblr}
    \caption{Conditions for absolute convergence at \(X\) of the expansion centred at \(0\), when \(X\) is finite. Here \(u_q,v_q,E\) are as in \cref{eq:named-boundary-parameters}. For \(\sin_{p,q}\), convergence at \(X\) is conditional when \(p=u_q\) and \(q>3\). In every remaining case the expansion diverges at \(X\).}
    \label{tab:named-real-convergence}
\end{table}

For example, take \(p=u_q\) with \(q>1\). By \cref{tab:named-real-convergence}, the sine series converges at the first maximum \(X=\pi_{p,q}/2\) of \(\sin_{p,q}\) precisely when \(q>3\). Thus for \((p,q)=(3/2,3)\) it diverges at \(X\). For \((p,q)=(8/5,4)\) it converges conditionally to \(1\) at \(X\) and, by oddness, to \(-1\) at \(-X\). On the diagonal \(p=q>1\), we have \(u_p=2p/(p+1)<p\). Hence the sine series converges absolutely at \(x=\pm\pi_p/2\) for \(p\geq6/5\) and diverges at both points for \(1<p<6/5\). This answers the question of Girg and Kotrla~\cite[Open Problem~6.4]{girg-kotrla2014}.

We have determined whether the expansion centred at \(0\) converges at \(X\). We now take \(X\) itself as the centre when \(X<\infty\). Put \((X,Y)=(A_{a,b},A_{a^*,b})\) for a trigonometric function and \((X,Y)=(A_{a^*,b},A_{a,b})\) for its hyperbolic partner.
Applying \cref{prop:endpoint-taylor,rem:reflected-centre-taylor} with the parameters in \cref{tab:model-family} gives \cref{tab:named-endpoint-taylor} for the expansion from the left in real powers of \(X-x\). For \(X=A_{a,b}\), the candidates in the last two rows of \cref{tab:endpoint-radius-candidates} satisfy, in their respective parameter ranges,
\[
    \begin{aligned}
        bm\,A_{a^*,\,1-a} & = bB(1-a,a-b)=\lvert X-Ye^{i\pi/q}\rvert,      \\
        bm\,L_{1-b,\,1-a} & = 2bm\,A_{1-b,\,1-a}\sin(\pi b)=2X\sin(\pi/q).
    \end{aligned}
\]
The first identity follows by integrating \cref{eq:model-real-axis-tangents} over \((1,\infty)\), and the second follows from \cref{eq:radius-sine-relations}. For \(X=A_{a^*,b}\) the same identities hold with \(a^*\) in place of \(a\) and \(\beta\) in place of \(m\).
In \cref{tab:named-endpoint-taylor,tab:named-interior-radii}, take the least distance for which both the column and row conditions hold, with \(\min\varnothing=+\infty\). For \(p>1\) and integer \(q>1\), the sine row at \(X=\pi_{p,q}/2\) recovers~\cite[Theorem~1.1]{ding2023}.

\begin{table}[!htb]
    \centering
    \begin{tblr}{width=\linewidth,colspec={|l|c|X[c]|c|c|},hline{7}={0.8pt}}
        Functions                     & \(X\)
                                      & {\(2X\sin(\pi/q)\), \(q\geq2\)\\ \(\tfrac1p\leq\tfrac12+\tfrac1q\) (trigonometric)\\ \(p\leq2\) (hyperbolic)}
                                      & {\(\lvert X-Ye^{i\pi/q}\rvert\)\\ \(Y<\infty\)}                                                               & {Ordinary Taylor\\series at \(X\)}                                                                           \\
        \(\sin_{p,q},\ \cos_{p,q}\)   & \(q\notin\mathbb N\)                                                                                          & \(m\notin\mathbb N\)                & always                              & \(m\in\mathbb N\)                \\
        \(\tan_{p,q}\)                & \(q\notin\mathbb N\)                                                                                          & always                              & \(\beta\notin\mathbb N\)            & never                            \\
        \(\sec_{p,q}\)                & \(q\notin\mathbb N\)                                                                                          & always                              & \((\alpha,\beta)\notin\mathbb N^2\) & never                            \\
        \(\cot_{p,q}\)                & always                                                                                                        & \(m\notin\mathbb N\)                & always                              & \(m\in\mathbb N\)                \\
        \(\csc_{p,q}\)                & always                                                                                                        & \(m\notin\mathbb N\)                & \((\alpha,\beta)\notin\mathbb N^2\) & \(m\in\mathbb N\)                \\
        \(\sinh_{p,q},\ \cosh_{p,q}\) & \(q\notin\mathbb N\)                                                                                          & always                              & \(m\notin\mathbb N\)                & never                            \\
        \(\tanh_{p,q}\)               & \(q\notin\mathbb N\)                                                                                          & \(\beta\notin\mathbb N\)            & always                              & \(\beta\in\mathbb N\)            \\
        \(\operatorname{sech}_{p,q}\) & \(q\notin\mathbb N\)                                                                                          & \((\alpha,\beta)\notin\mathbb N^2\) & always                              & \((\alpha,\beta)\in\mathbb N^2\) \\
        \(\coth_{p,q}\)               & always                                                                                                        & always                              & \(m\notin\mathbb N\)                & never                            \\
        \(\operatorname{csch}_{p,q}\) & always                                                                                                        & \((\alpha,\beta)\notin\mathbb N^2\) & \(m\notin\mathbb N\)                & \((\alpha,\beta)\in\mathbb N^2\) \\
    \end{tblr}
    \caption{Radius of convergence of the expansion in real powers of \(X-x\) centred at finite \(X\). Here \(m=p/(p-1)\) at finite \(A_{a,b}\) (\(p<0\) or \(p>1\)), and \(\alpha=p/(q-p)\), \(\beta=pq/(q-p)\) at finite \(A_{a^*,b}\) (\(0<p<q\)).}
    \label{tab:named-endpoint-taylor}
\end{table}

For \((p,q)=(6/5,3/2)\), \cref{tab:named-real-convergence} shows that the expansion of \(\sin_{p,q}\) centred at \(0\) diverges at \(X=\pi_{p,q}/2\). Here \(m=6\) and \(a=a^*=5/6\), so \(Y=X\). By \cref{tab:named-endpoint-taylor}, the Taylor series centred at \(X\) has radius of convergence \(\min\{X,\lvert X-Xe^{2\pi i/3}\rvert\}=\min\{X,\sqrt3\,X\}=X\).

We now take \(0<x_0<X\) as the centre of expansion. Each function has an ordinary Taylor series there. Substituting the conditions of \cref{tab:named-radii} in \cref{thm:positive-centre-radius}, using \cref{eq:model-duality} for the hyperbolic functions, gives the radii of convergence in \cref{tab:named-interior-radii}.

\begin{table}[!htb]
    \centering
    \begin{tblr}{width=\linewidth,colspec={|l|X[c]|X[c]|X[c]|},hline{7}={0.8pt}}
        Functions                     & \(x_0\)              & {\(X-x_0\)\\ \(X<\infty\)}          & {\(\lvert x_0-Ye^{i\pi/q}\rvert\)\\ \(Y<\infty,\ q\geq1\)} \\
        \(\sin_{p,q},\ \cos_{p,q}\)   & \(q\notin\mathbb N\) & \(m\notin\mathbb N\)                & always                                                     \\
        \(\tan_{p,q}\)                & \(q\notin\mathbb N\) & always                              & \(\beta\notin\mathbb N\)                                   \\
        \(\sec_{p,q}\)                & \(q\notin\mathbb N\) & always                              & \((\alpha,\beta)\notin\mathbb N^2\)                        \\
        \(\cot_{p,q}\)                & always               & \(m\notin\mathbb N\)                & always                                                     \\
        \(\csc_{p,q}\)                & always               & \(m\notin\mathbb N\)                & \((\alpha,\beta)\notin\mathbb N^2\)                        \\
        \(\sinh_{p,q},\ \cosh_{p,q}\) & \(q\notin\mathbb N\) & always                              & \(m\notin\mathbb N\)                                       \\
        \(\tanh_{p,q}\)               & \(q\notin\mathbb N\) & \(\beta\notin\mathbb N\)            & always                                                     \\
        \(\operatorname{sech}_{p,q}\) & \(q\notin\mathbb N\) & \((\alpha,\beta)\notin\mathbb N^2\) & always                                                     \\
        \(\coth_{p,q}\)               & always               & always                              & \(m\notin\mathbb N\)                                       \\
        \(\operatorname{csch}_{p,q}\) & always               & \((\alpha,\beta)\notin\mathbb N^2\) & \(m\notin\mathbb N\)                                       \\
    \end{tblr}
    \caption{Radius of convergence of the Taylor series centred at \(0<x_0<X\), with \(m,\alpha,\beta\) as in \cref{tab:named-endpoint-taylor}. Take the minimum of the column values whose conditions hold in both the heading and the function's row, with \(\min\varnothing=+\infty\).}
    \label{tab:named-interior-radii}
\end{table}

For \(p=q=2\), the radii of convergence at \(0\) are given by the \(p=2\) row of \cref{tab:named-diagonal-radii}. At \(X=\pi/2\), \cref{tab:named-endpoint-taylor} gives infinite radius of convergence for the Taylor series of \(\sin\) and \(\cos\), and radius of convergence \(\pi/2\) for those of \(\cot\) and \(\csc\). Both \(\tan\) and \(\sec\) have poles at \(X\). For \(0<x_0<\pi/2\), the nearest poles to \(x_0\) are \(\pi/2\) for \(\tan\) and \(\pm i\pi/2\) for \(\tanh\), so \cref{tab:named-interior-radii} gives the respective radii of convergence
\begin{equation}\label{subsec:classical-cases}
    \left|x_0-\frac{\pi}{2}\right|=\frac{\pi}{2}-x_0,\qquad
    \left|x_0-\frac{i\pi}{2}\right|=\sqrt{x_0^2+\frac{\pi^2}{4}}.
\end{equation}

For a trigonometric function \(f\) with \(A_{a,b}<\infty\), put \(t=\operatorname{dist}(x_0,\pi_{p,q}\mathbb Z)\). If \(0<t<A_{a,b}\), periodicity and reflection give \(f(x_0+s)=\pm f(t\pm s)\) for all sufficiently small real \(s\), with fixed signs. Hence the Taylor series at \(x_0\) has the radius of convergence given by \cref{tab:named-interior-radii} at \(t\). By parity, the same table applies with \(t=|x_0|\) for trigonometric functions when \(A_{a,b}=\infty\) and \(x_0\ne0\), and for hyperbolic functions when \(0<|x_0|<M_{p,q}\). If \(M_{p,q}<\infty\), reflecting the expansion from the left at \(M_{p,q}\) in \cref{tab:named-endpoint-taylor} gives the expansion from the right at \(-M_{p,q}\) with the same radius of convergence.

At a point where a real function is defined by reflection, we ask when a single Taylor series represents it on both sides. For example, at \(X=\pi_{p,q}/2<\infty\) the expansion of \(\sin_{p,q}\) from the left is a Taylor series precisely when \(m=p/(p-1)\in\mathbb N\), by \cref{tab:named-endpoint-taylor}. Since \(\sin_{p,q}(X+t)=\sin_{p,q}(X-t)\) for \(0<t<X\), this series agrees with \(\sin_{p,q}\) on the right precisely when it is even in \(x-X\).

\begin{proposition}\label{cor:periodic-analyticity}
    Let \(p\ne0\) and \(q>0\).
    \begin{enumerate}[label=\normalfont(\roman*)]
        \item At \(0\), each of \(\sin_{p,q},\cos_{p,q},\tan_{p,q},\sec_{p,q}\) and their four hyperbolic partners is real analytic if and only if \(q\in2\mathbb N\). Cotangent, cosecant and their hyperbolic partners are unbounded there. If \(A_{a,b}<\infty\), the same conclusions hold for the six trigonometric functions at every \(k\pi_{p,q}\), \(k\in\mathbb Z\).
        \item Suppose \(A_{a,b}<\infty\) and put \(m=p/(p-1)\). At every \((2k+1)\pi_{p,q}/2\), \(k\in\mathbb Z\), sine, cosine, cotangent and cosecant are real analytic if and only if \(m\in2\mathbb N\). Tangent and secant are unbounded there for \(p>1\). For \(p<0\), both tend to \(0\) there and neither admits a real analytic extension.
    \end{enumerate}
    Whenever the function is real analytic at one of these centres, the radius of convergence of its Taylor series is given by \cref{tab:named-radii} in \textup{(i)} and by \cref{tab:named-endpoint-taylor} in \textup{(ii)}.
\end{proposition}
\begin{proof}
    By oddness and \cref{tab:model-family,lem:model-taylor-coefficients}, as \(x\to0\) we have
    \[
        \sin_{p,q}(x)=x-\frac{a}{q+1}x|x|^q+O(|x|^{2q+1}),\qquad
        \tan_{p,q}(x)=x+\frac{aq}{q+1}x|x|^q+O(|x|^{2q+1}).
    \]
    For \(\sinh_{p,q}\) and \(\tanh_{p,q}\) the coefficients of \(x|x|^q\) have the opposite signs, since their normalised series are evaluated at \(-|x|^q\). As \(a\ne0\), the first correction has degree \(q+1\). An odd Taylor series has only odd integer degrees, so \(q\in2\mathbb N\) is necessary. Conversely, for \(q\in2\mathbb N\) we have \(|x|^q=x^q\), and all four expansions are convergent odd power series in \(x\). In both families the cosine is the derivative of the sine and equals \(1\) at \(0\). Differentiation and integration give the same criterion for cosine, and taking its reciprocal gives the criterion for secant. Cotangent and cosecant in both families are asymptotic to \(1/x\) as \(x\to0\).

    At \(X=A_{a,b}<\infty\), \cref{eq:endpoint-series-h,lem:model-taylor-coefficients} with \((\varepsilon,d)=(1,0)\) and reflection give a convergent series in \(|t|^m\) for real \(t\) near \(0\), beginning with
    \[
        \sin_{p,q}(X+t)=1-\frac{q^{m-1}}{m^m}|t|^m+O(|t|^{2m}),\qquad t\to0.
    \]
    If the sine is real analytic at \(X\), its first nonconstant term must have even integer degree, since the sine is even about \(X\). This degree is \(m\), since \(q^{m-1}/m^m\ne0\). Conversely, for \(m\in2\mathbb N\) the series in \(|t|^m\) is an even power series in \(t\). Since \(\sin_{p,q}(X)=1\), its reciprocal has the same analyticity criterion. On either side of \(X\), \(\cos_{p,q}=\sin_{p,q}'\) and \(\cot_{p,q}=(\log\sin_{p,q})'\), so differentiation and integration give the criterion for cosine and cotangent as well. For \(p>1\), \(\cos_{p,q}(X)=0\), so tangent and secant are unbounded at \(X\). For \(p<0\), differentiating the series on the left gives \(\tan_{p,q}(X-t)\sim\sec_{p,q}(X-t)\sim(qt/m)^{1-m}\) as \(t\downarrow0\). By reflection both functions tend to \(0\) from either side, and \(0<1-m<1\) excludes a Taylor series at \(X\). In each real analytic case, the series obtained from the initial interval is the Taylor series at \(0\) or \(X\), by uniqueness. Translation and reflection preserve its radius of convergence at the corresponding periodic centres.
\end{proof}

We end this work with a few further connections between our results and the literature on generalised trigonometric and hyperbolic functions. For every integer \(n\geq2\), the expansion of the area sine \(\sin_{n/(n-1),n}\) at \(0\) from \(x>0\) has nonzero coefficients exactly at degrees \(1,n+1,2n+1,\ldots\)~\cite[Theorem~2.6 and (3.2)--(3.3)]{van-lith2025}. The conjecture in~\cite[Conjecture~16]{chebolu-et-al-p-norm} asks whether the periodic area sine has derivatives of every order at \(0\), with nonzero derivatives at exactly these orders. For even \(n\), \cref{cor:periodic-analyticity} shows that this expansion is the Taylor series of the periodic area sine at \(0\), confirming the conjecture. For odd \(n\geq3\), the conjecture fails already at order \(n+1\). It predicts a nonzero derivative of that order, whereas the term \(x\lvert x\rvert^n\) in \cref{eq:intro-sine-expansion} shows that this derivative does not exist.

For the tangent associated with the area sine (in our notation, \(\sinh_{n/2,n}\) on the initial positive interval), it is suggested in~\cite[\S~11.3, p.~110]{PoodiackWood2022} that the series at \(0\) converges for all real \(x\) with \(\lvert x\rvert<\pi_{n/(n-1),n}/2\). By \cref{thm:named-radii}, the radius of convergence is \(\pi_{n/(n-1),n}/2\) for \(n=3,4\), confirming convergence throughout this interval. For every integer \(n\geq5\), the radius of convergence is \(\pi_{n/(n-1),n}/(4\cos(\pi/n))\), which is strictly smaller.

For \(p=1/m\) with integers \(m,q\geq1\) and \(mq>1\), results on increasing trees show that the expansion of \(\sinh_{p,q}\) at \(0\) has radius of convergence \(A_{a^*,b}\)~\cite[Lemma~1]{bergeron-flajolet-salvy1992}. For \(p=r/(r-1)\) with integers \(r,q\geq2\) and \(1/r+1/q<1\), the same formula follows from urn models~\cite[(20) and Theorem~2]{flajolet-gabarro-pekari2005}. \Cref{thm:named-radii} recovers both cases.

For simplicity, the tables in this section cover the twelve standard \((p,q)\)-trigonometric and hyperbolic functions. The model family \(h_{a,b,\varepsilon,d}\) also applies to the periodic and hyperbolic Ateb functions~\cite{rosenberg1963,senik1968,senik1969}. For the periodic Ateb sine and cosine, expansions at \(0\) are known for odd positive integers \(n\)~\cite[Theorems~1 and~2]{drohomyretska2011}. For their hyperbolic counterparts, we determine which powers occur when the exponents are fractional and find the radius of convergence of the resulting series, answering the question raised in~\cite[\S~7]{drohomyretska-drozdz-dronyuk2026}.

Let \(m,n\) be positive ratios of odd integers with \(mn\geq1\), and put \(q=n+1\), \(p=(m+1)/m\) and \(x=2\omega/q\). On the initial positive interval, the defining identities~\cite[(6) and (10)]{drohomyretska-drozdz-dronyuk2026} give
\[
    \operatorname{sha}(n,m,\omega)=\sinh_{p,q}(x),\qquad
    \operatorname{cha}(m,n,\omega)=\cosh_{p,q}(x)^{p-1}.
\]
By \cref{lem:model-taylor-coefficients}, their expansions at \(0\) are in powers of \(\omega^{1+kq}\) and \(\omega^{kq}\), respectively, for \(k\in\mathbb N_0\). In each series the coefficient for \(k=1\) is nonzero. For \(a=1/p\) and \(b=1/q\), the pairs \((\varepsilon,d)=(1,0)\) and \((0,1-a)\) retain the same values in \cref{eq:radius-retained-distances}. By \cref{thm:main}, both series converge absolutely for \(0<\lvert x\rvert<R_{p,q}\) and diverge for \(\lvert x\rvert>R_{p,q}\). Thus both expansions have radius of convergence \((q/2)R_{p,q}\) in the variable \(\omega\), and they are ordinary Taylor series precisely when \(n\) is an integer.

%% file: 99-bibliography.bib
@book {ahlfors1979,
    AUTHOR = {Ahlfors, Lars V.},
     TITLE = {Complex analysis},
    SERIES = {International Series in Pure and Applied Mathematics},
   EDITION = {Third},
      NOTE = {An introduction to the theory of analytic functions of one
              complex variable},
 PUBLISHER = {McGraw-Hill Book Co., New York},
      YEAR = {1978},
     PAGES = {xi+331},
      ISBN = {0-07-000657-1},
   MRCLASS = {30-01},
  MRNUMBER = {510197},
       URL = {https://lccn.loc.gov/78017078},
}

@book {remmert1991,
    AUTHOR = {Remmert, Reinhold},
     TITLE = {Theory of complex functions},
    SERIES = {Graduate Texts in Mathematics},
    VOLUME = {122},
   EDITION = {German},
      NOTE = {Readings in Mathematics},
 PUBLISHER = {Springer-Verlag, New York},
      YEAR = {1991},
     PAGES = {xx+453},
      ISBN = {0-387-97195-5},
   MRCLASS = {30-01},
  MRNUMBER = {1084167},
MRREVIEWER = {M.\ H.\ Heins},
       DOI = {10.1007/978-1-4612-0939-3},
       URL = {https://doi.org/10.1007/978-1-4612-0939-3},
}

@article {mueller-strohmaier2014,
    AUTHOR = {M\"uller, J\"orn and Strohmaier, Alexander},
     TITLE = {The theory of {H}ahn-meromorphic functions, a holomorphic
              {F}redholm theorem, and its applications},
   JOURNAL = {Anal. PDE},
  FJOURNAL = {Analysis \& PDE},
    VOLUME = {7},
      YEAR = {2014},
    NUMBER = {3},
     PAGES = {745--770},
      ISSN = {2157-5045,1948-206X},
   MRCLASS = {47A56 (30D30 58J50)},
  MRNUMBER = {3227433},
MRREVIEWER = {Alberto\ Lastra},
       DOI = {10.2140/apde.2014.7.745},
       URL = {https://doi.org/10.2140/apde.2014.7.745},
}

@article {lyness-lottes2009,
    AUTHOR = {Lyness, James N. and Lottes, James W.},
     TITLE = {Asymptotic expansions for oscillatory integrals using inverse
              functions},
   JOURNAL = {BIT},
  FJOURNAL = {BIT. Numerical Mathematics},
    VOLUME = {49},
      YEAR = {2009},
    NUMBER = {2},
     PAGES = {397--417},
      ISSN = {0006-3835,1572-9125},
   MRCLASS = {65D30 (30E15 30E20 41A60 42A16)},
  MRNUMBER = {2507608},
MRREVIEWER = {Vito\ Lampret},
       DOI = {10.1007/s10543-009-0223-2},
       URL = {https://doi.org/10.1007/s10543-009-0223-2},
}

@online {nist-dlmf,
 SHORTHAND = {DLMF},
     TITLE = {{NIST Digital Library of Mathematical Functions}},
    EDITOR = {Olver, F. W. J. and {Olde Daalhuis}, A. B. and Lozier, D. W. and
              Schneider, B. I. and Boisvert, R. F. and Clark, C. W. and Miller,
              B. R. and Saunders, B. V. and Cohl, H. S. and McClain, M. A.},
   VERSION = {1.2.8},
ORGANIZATION = {National Institute of Standards and Technology},
      DATE = {2026-09-15},
       URL = {https://dlmf.nist.gov/1.10.vii},
}

@book {flajolet-sedgewick2009,
    AUTHOR = {Flajolet, Philippe and Sedgewick, Robert},
     TITLE = {Analytic combinatorics},
 PUBLISHER = {Cambridge University Press, Cambridge},
      YEAR = {2009},
     PAGES = {xiv+810},
      ISBN = {978-0-521-89806-5},
   MRCLASS = {05-02 (05A15 05A16 60C05 60E10 82-01)},
  MRNUMBER = {2483235},
       DOI = {10.1017/CBO9780511801655},
       URL = {https://doi.org/10.1017/CBO9780511801655},
}

@article {borza2022,
    AUTHOR = {Borza, Samu\"el},
     TITLE = {Distortion coefficients of the {$\alpha$}-{G}rushin plane},
   JOURNAL = {J. Geom. Anal.},
  FJOURNAL = {Journal of Geometric Analysis},
    VOLUME = {32},
      YEAR = {2022},
    NUMBER = {3},
     PAGES = {Paper No. 78, 28},
      ISSN = {1050-6926,1559-002X},
   MRCLASS = {53C17 (28A75 28C10 51F99 53B99)},
  MRNUMBER = {4363751},
MRREVIEWER = {Luca\ Rizzi},
       DOI = {10.1007/s12220-021-00736-8},
       URL = {https://doi.org/10.1007/s12220-021-00736-8},
}

@article {edmunds2012,
    AUTHOR = {Edmunds, David E. and Gurka, Petr and Lang, Jan},
     TITLE = {Properties of generalized trigonometric functions},
   JOURNAL = {J. Approx. Theory},
  FJOURNAL = {Journal of Approximation Theory},
    VOLUME = {164},
      YEAR = {2012},
    NUMBER = {1},
     PAGES = {47--56},
      ISSN = {0021-9045,1096-0430},
   MRCLASS = {33B10 (34L30 41A30)},
  MRNUMBER = {2855769},
MRREVIEWER = {Roberto\ S.\ Costas-Santos},
       DOI = {10.1016/j.jat.2011.09.004},
       URL = {https://doi.org/10.1016/j.jat.2011.09.004},
}

@article {lok,
    AUTHOR = {Lokutsievski\u i, L. V.},
     TITLE = {Convex trigonometry with applications to sub-{F}insler
              geometry},
   JOURNAL = {Mat. Sb.},
  FJOURNAL = {Matematicheski\u i\ Sbornik},
    VOLUME = {210},
      YEAR = {2019},
    NUMBER = {8},
     PAGES = {120--148},
      ISSN = {0368-8666,2305-2783},
   MRCLASS = {53B40 (33E99 49K15 52A10)},
  MRNUMBER = {3985730},
       DOI = {10.4213/sm9134},
       URL = {https://doi.org/10.4213/sm9134},
}

@article {lok2,
    AUTHOR = {Lokutsievskiy, L. V.},
     TITLE = {Explicit formulae for geodesics in left-invariant
              sub-{F}insler problems on {H}eisenberg groups via convex
              trigonometry},
   JOURNAL = {J. Dyn. Control Syst.},
  FJOURNAL = {Journal of Dynamical and Control Systems},
    VOLUME = {27},
      YEAR = {2021},
    NUMBER = {4},
     PAGES = {661--681},
      ISSN = {1079-2724,1573-8698},
   MRCLASS = {49K15 (53B40 53C17)},
  MRNUMBER = {4320510},
MRREVIEWER = {Mario\ Sigalotti},
       DOI = {10.1007/s10883-020-09516-z},
       URL = {https://doi.org/10.1007/s10883-020-09516-z},
}

@article {shelupsky1959,
    AUTHOR = {Shelupsky, David},
     TITLE = {A generalization of the trigonometric functions},
   JOURNAL = {Amer. Math. Monthly},
  FJOURNAL = {American Mathematical Monthly},
    VOLUME = {66},
      YEAR = {1959},
     PAGES = {879--884},
      ISSN = {0002-9890,1930-0972},
   MRCLASS = {33.00},
  MRNUMBER = {111861},
MRREVIEWER = {Brij\ Mohan},
       DOI = {10.2307/2309789},
       URL = {https://doi.org/10.2307/2309789},
}

@article {paredes-uchiyama,
    AUTHOR = {Paredes, Lorna I. and Uchiyama, Koichi},
     TITLE = {Analytic singularities of solutions to certain nonlinear
              ordinary differential equations associated with
              {$p$}-{L}aplacian},
   JOURNAL = {Tokyo J. Math.},
  FJOURNAL = {Tokyo Journal of Mathematics},
    VOLUME = {26},
      YEAR = {2003},
    NUMBER = {1},
     PAGES = {229--240},
      ISSN = {0387-3870},
   MRCLASS = {34M35},
  MRNUMBER = {1982007},
MRREVIEWER = {Tadie},
       DOI = {10.3836/tjm/1244208690},
       URL = {https://doi.org/10.3836/tjm/1244208690},
}

@inproceedings {girg-kotrla2014,
    AUTHOR = {Girg, Petr and Kotrla, Luk\'a\v s},
     TITLE = {Differentiability properties of {$p$}-trigonometric functions},
 BOOKTITLE = {Proceedings of the {V}ariational and {T}opological {M}ethods:
              {T}heory, {A}pplications, {N}umerical {S}imulations, and
              {O}pen {P}roblems},
    SERIES = {Electron. J. Differ. Equ. Conf.},
    VOLUME = {21},
     PAGES = {101--127},
 PUBLISHER = {Texas State Univ., San Marcos, TX},
      YEAR = {2014},
   MRCLASS = {33E30 (34B15)},
  MRNUMBER = {3344567},
       URL = {https://ejde.math.txstate.edu/conf-proc/21/g2/abstr.html},
}

@article {fagnano1718,
    AUTHOR = {Fagnano, Giulio Carlo},
     TITLE = {Metodo per misurare la lemniscata. {Schediasma II}},
   JOURNAL = {Giornale de' letterati d'Italia},
    VOLUME = {30},
      YEAR = {1718},
     PAGES = {87--111},
       URL = {https://archive.org/details/giornaledelette1718roya_0/page/87/},
}

@article {euler1761,
    AUTHOR = {Euler, Leonhard},
     TITLE = {Observationes de comparatione arcuum curvarum irrectificibilium},
   JOURNAL = {Novi Commentarii Academiae Scientiarum Imperialis Petropolitanae},
    VOLUME = {6},
      YEAR = {1761},
     PAGES = {58--84},
       URL = {https://scholarlycommons.pacific.edu/euler-works/252/},
}

@incollection {gauss-diary1901,
    AUTHOR = {Gau{\ss}, Carl Friedrich},
     TITLE = {{Gauss}' wissenschaftliches {Tagebuch} 1796--1814},
TITLEADDON = {Mit Anmerkungen herausgegeben von Felix Klein},
 BOOKTITLE = {Festschrift zur {Feier} des hundertf\"unfzigj\"ahrigen
              {Bestehens} der {K\"oniglichen Gesellschaft} der {Wissenschaften}
              zu {G\"ottingen}. {Beitr\"age} zur {Gelehrtengeschichte
              G\"ottingens}},
     PAGES = {1--44},
 PUBLISHER = {Weidmannsche Buchhandlung, Berlin},
      YEAR = {1901},
       URL = {https://archive.org/details/festschrift-zur-feier-des-150},
}

@article {dillner1873,
    AUTHOR = {Dillner, G\"oran},
     TITLE = {Trait\'e de calcul g\'eom\'etrique sup\'erieur. {Premi\`ere}
              partie},
   JOURNAL = {Nova Acta Regiae Societatis Scientiarum Upsaliensis (3)},
    VOLUME = {8},
      YEAR = {1873},
    NUMBER = {2},
     PAGES = {1--136},
       URL = {https://archive.org/details/novaactaregiaeso38kung/page/n590/},
}

@book {gunther1881,
    AUTHOR = {G\"unther, Siegmund},
     TITLE = {Die {Lehre} von den gew\"ohnlichen und verallgemeinerten
              {Hyperbelfunktionen}: theilweise auf {Grund} freier {Bearbeitung}
              von {Laisant}'s \emph{Essai sur les fonctions hyperboliques} und
              {Forti}'s \emph{Tavole logaritmiche}},
 PUBLISHER = {Louis Nebert, Halle a/S.},
      YEAR = {1881},
     PAGES = {x+440},
       DOI = {10.3931/e-rara-93148},
       URL = {https://doi.org/10.3931/e-rara-93148},
}

@article {grammel1948,
    AUTHOR = {Grammel, R.},
     TITLE = {Eine {V}erallgemeinerung der {K}reis- und
              {H}yperbelfunktionen},
   JOURNAL = {Ing.-Arch.},
  FJOURNAL = {Ingenieur-Archiv},
    VOLUME = {16},
      YEAR = {1948},
     PAGES = {188--200},
      ISSN = {0020-1154},
   MRCLASS = {33.0X},
  MRNUMBER = {25631},
MRREVIEWER = {A.\ Erd\'elyi},
       DOI = {10.1007/BF00548004},
}

@article {kaufman1960,
    AUTHOR = {Kaufman, H.},
     TITLE = {Remarks on a generalization of the trigonometric functions},
   JOURNAL = {Amer. Math. Monthly},
  FJOURNAL = {American Mathematical Monthly},
    VOLUME = {67},
      YEAR = {1960},
     PAGES = {753},
      ISSN = {0002-9890,1930-0972},
   MRCLASS = {26.21},
  MRNUMBER = {124444},
MRREVIEWER = {Brij\ Mohan},
       DOI = {10.2307/2308650},
       URL = {https://doi.org/10.2307/2308650},
}

@book {lundberg1879,
    AUTHOR = {Lundberg, Erik},
     TITLE = {Unders\"okningar om hypergoniometriska funktioner af komplexa
              variabla samt om temperaturangifvelser},
 PUBLISHER = {Published by the author, Stockholm},
      YEAR = {1879},
     PAGES = {40},
       URL = {https://libris.kb.se/8rk67srl0vf2zbd},
}

@article {levin1938,
    AUTHOR = {Levin, V.},
     TITLE = {Notes on inequalities. {II}. {On} a class of integral
              inequalities},
   JOURNAL = {Rec. Math. [Mat. Sbornik] N.S.},
    VOLUME = {4(46)},
      YEAR = {1938},
    NUMBER = {2},
     PAGES = {309--324},
       URL = {https://www.mathnet.ru/eng/sm5750},
}

@article {schmidt1940,
    AUTHOR = {Schmidt, Erhard},
     TITLE = {\"Uber die {U}ngleichung, welche die {I}ntegrale \"uber eine
              {P}otenz einer {F}unktion und \"uber eine andere {P}otenz
              ihrer {A}bleitung verbindet},
   JOURNAL = {Math. Ann.},
  FJOURNAL = {Mathematische Annalen},
    VOLUME = {117},
      YEAR = {1940},
     PAGES = {301--326},
      ISSN = {0025-5831,1432-1807},
   MRCLASS = {27.0X},
  MRNUMBER = {3430},
MRREVIEWER = {J.\ D.\ Tamarkin},
       DOI = {10.1007/BF01450021},
       URL = {https://doi.org/10.1007/BF01450021},
}

@article {rosenberg1963,
    AUTHOR = {Rosenberg, R. M.},
     TITLE = {The {$Ateb(h)$}-functions and their properties},
   JOURNAL = {Quart. Appl. Math.},
  FJOURNAL = {Quarterly of Applied Mathematics},
    VOLUME = {21},
      YEAR = {1963},
     PAGES = {37--47},
      ISSN = {0033-569X,1552-4485},
   MRCLASS = {33.15},
  MRNUMBER = {143948},
       DOI = {10.1090/qam/143948},
       URL = {https://doi.org/10.1090/qam/143948},
}

@article {senik1968,
    AUTHOR = {Senik, P. M.},
     TITLE = {Ateb-functions},
   JOURNAL = {Dopovīdī Akad. Nauk Ukra\"in. RSR Ser. A},
  FJOURNAL = {Dopovīdī Akademī\"i\ Nauk Ukra\"ins\cprime ko\"i\
              RSR. Seriya A},
    VOLUME = {1968},
      YEAR = {1968},
     PAGES = {23--27},
      ISSN = {0002-3531},
   MRCLASS = {33.15},
  MRNUMBER = {227473},
MRREVIEWER = {S.\ Fempl},
       URL = {https://zbmath.org/0164.08002},
}

@article {senik1969,
    AUTHOR = {Senik, P. M.},
     TITLE = {Inversions of the incomplete beta function},
   JOURNAL = {Ukrain. Mat. \v Z.},
  FJOURNAL = {Akademija Nauk Ukrainsko\u i\ SSR. Institut Matematiki.
              Ukrainski\u i\ Matemati\v ceski\u i\ \v Zurnal},
    VOLUME = {21},
      YEAR = {1969},
     PAGES = {325--333},
      ISSN = {0041-6053},
   MRCLASS = {33.15},
  MRNUMBER = {245844},
MRREVIEWER = {S.\ Fempl},
       URL = {https://mathscinet.ams.org/mathscinet-getitem?mr=245844},
}

@incollection {elbert1981,
    AUTHOR = {Elbert, \'A.},
     TITLE = {A half-linear second order differential equation},
 BOOKTITLE = {Qualitative theory of differential equations, {V}ol. {I}, {II}
              ({S}zeged, 1979)},
    SERIES = {Colloq. Math. Soc. J\'anos Bolyai},
    VOLUME = {30},
     PAGES = {153--180},
 PUBLISHER = {North-Holland, Amsterdam-New York},
      YEAR = {1981},
      ISBN = {0-444-86173-4},
   MRCLASS = {34A10 (34C10)},
  MRNUMBER = {680591},
MRREVIEWER = {B.\ G.\ Pachpatte},
       URL = {https://zbmath.org/0511.34006},
}

@article {otani1984,
    AUTHOR = {\^Otani, Mitsuharu},
     TITLE = {On certain second order ordinary differential equations
              associated with {S}obolev-{P}oincar\'e-type inequalities},
   JOURNAL = {Nonlinear Anal.},
  FJOURNAL = {Nonlinear Analysis. Theory, Methods \& Applications. An
              International Multidisciplinary Journal},
    VOLUME = {8},
      YEAR = {1984},
    NUMBER = {11},
     PAGES = {1255--1270},
      ISSN = {0362-546X,1873-5215},
   MRCLASS = {34B15 (35K65)},
  MRNUMBER = {764911},
MRREVIEWER = {P.\ W.\ Bates},
       DOI = {10.1016/0362-546X(84)90014-2},
       URL = {https://doi.org/10.1016/0362-546X(84)90014-2},
}

@article {del-pino-elgueta-manasevich1989,
    AUTHOR = {del Pino, Manuel and Elgueta, Manuel and Man\'asevich, Ra\'ul},
     TITLE = {A homotopic deformation along {$p$} of a {L}eray-{S}chauder
              degree result and existence for
              {$(|u'|^{p-2}u')'+f(t,u)=0,\;u(0)=u(T)=0,\;p>1$}},
   JOURNAL = {J. Differential Equations},
  FJOURNAL = {Journal of Differential Equations},
    VOLUME = {80},
      YEAR = {1989},
    NUMBER = {1},
     PAGES = {1--13},
      ISSN = {0022-0396,1090-2732},
   MRCLASS = {34B15 (47H11 47H15 58C30)},
  MRNUMBER = {1003248},
MRREVIEWER = {J.\ Dane\v s},
       DOI = {10.1016/0022-0396(89)90093-4},
       URL = {https://doi.org/10.1016/0022-0396(89)90093-4},
}

@article {peetre1994,
    AUTHOR = {Peetre, Jaak},
     TITLE = {The differential equation {$y^{\prime p}-y^p=\pm (p>0)$}},
   JOURNAL = {Ricerche Mat.},
  FJOURNAL = {Ricerche di Matematica},
    VOLUME = {43},
      YEAR = {1994},
    NUMBER = {1},
     PAGES = {91--128},
      ISSN = {0035-5038},
   MRCLASS = {34A34 (34A25)},
  MRNUMBER = {1324290},
       URL = {https://www.dma.unina.it/~ricerchedimatematica/Number43.html},
}

@article {lindqvist1995,
    AUTHOR = {Lindqvist, Peter},
     TITLE = {Some remarkable sine and cosine functions},
   JOURNAL = {Ricerche Mat.},
  FJOURNAL = {Ricerche di Matematica},
    VOLUME = {44},
      YEAR = {1995},
    NUMBER = {2},
     PAGES = {269--290},
      ISSN = {0035-5038},
   MRCLASS = {33B10},
  MRNUMBER = {1469702},
       URL = {https://www.dma.unina.it/~ricerchedimatematica/Number44.html},
}

@article {drabek-manasevich1999,
    AUTHOR = {Dr\'abek, Pavel and Man\'asevich, Ra\'ul},
     TITLE = {On the closed solution to some nonhomogeneous eigenvalue
              problems with {$p$}-{L}aplacian},
   JOURNAL = {Differential Integral Equations},
  FJOURNAL = {Differential and Integral Equations. An International Journal
              for Theory \& Applications},
    VOLUME = {12},
      YEAR = {1999},
    NUMBER = {6},
     PAGES = {773--788},
      ISSN = {0893-4983},
   MRCLASS = {34B15 (34C25 34L30 47J30)},
  MRNUMBER = {1728030},
MRREVIEWER = {Tetsutaro\ Shibata},
       DOI = {10.57262/die/1367241475},
}

@article {takeuchi2012,
    AUTHOR = {Takeuchi, Shingo},
     TITLE = {Generalized {J}acobian elliptic functions and their
              application to bifurcation problems associated with
              {$p$}-{L}aplacian},
   JOURNAL = {J. Math. Anal. Appl.},
  FJOURNAL = {Journal of Mathematical Analysis and Applications},
    VOLUME = {385},
      YEAR = {2012},
    NUMBER = {1},
     PAGES = {24--35},
      ISSN = {0022-247X,1096-0813},
   MRCLASS = {34C23 (33E05 34B15 35J92)},
  MRNUMBER = {2832071},
MRREVIEWER = {Philip\ Korman},
       DOI = {10.1016/j.jmaa.2011.06.063},
       URL = {https://doi.org/10.1016/j.jmaa.2011.06.063},
}

@article {takeuchi2014-basis,
    AUTHOR = {Takeuchi, Shingo},
     TITLE = {The basis property of generalized {J}acobian elliptic
              functions},
   JOURNAL = {Commun. Pure Appl. Anal.},
  FJOURNAL = {Communications on Pure and Applied Analysis},
    VOLUME = {13},
      YEAR = {2014},
    NUMBER = {6},
     PAGES = {2675--2692},
      ISSN = {1534-0392,1553-5258},
   MRCLASS = {33E05 (34L30 46A35)},
  MRNUMBER = {3248408},
MRREVIEWER = {Osman\ Y\"urekli},
       DOI = {10.3934/cpaa.2014.13.2675},
       URL = {https://doi.org/10.3934/cpaa.2014.13.2675},
}

@article {takeuchi-elliptic2016,
    AUTHOR = {Takeuchi, Shingo},
     TITLE = {A new form of the generalized complete elliptic integrals},
   JOURNAL = {Kodai Math. J.},
  FJOURNAL = {Kodai Mathematical Journal},
    VOLUME = {39},
      YEAR = {2016},
    NUMBER = {1},
     PAGES = {202--226},
      ISSN = {0386-5991,1881-5472},
   MRCLASS = {33E05 (11Z05 33C75)},
  MRNUMBER = {3478279},
MRREVIEWER = {Nikolaos\ Dimitrios\ Bagis},
       DOI = {10.2996/kmj/1458651700},
       URL = {https://doi.org/10.2996/kmj/1458651700},
}

@article {klen-vuorinen-zhang2014,
    AUTHOR = {Kl\'en, Riku and Vuorinen, Matti and Zhang, Xiaohui},
     TITLE = {Inequalities for the generalized trigonometric and hyperbolic
              functions},
   JOURNAL = {J. Math. Anal. Appl.},
  FJOURNAL = {Journal of Mathematical Analysis and Applications},
    VOLUME = {409},
      YEAR = {2014},
    NUMBER = {1},
     PAGES = {521--529},
      ISSN = {0022-247X,1096-0813},
   MRCLASS = {33C20},
  MRNUMBER = {3095059},
MRREVIEWER = {Roberto\ S.\ Costas-Santos},
       DOI = {10.1016/j.jmaa.2013.07.021},
       URL = {https://doi.org/10.1016/j.jmaa.2013.07.021},
}

@article {wang-et-al2020,
    AUTHOR = {Wang, Miao-Kun and Hong, Miao-Ying and Xu, Yang-Fan and Shen,
              Zhong-Hua and Chu, Yu-Ming},
     TITLE = {Inequalities for generalized trigonometric and hyperbolic
              functions with one parameter},
   JOURNAL = {J. Math. Inequal.},
  FJOURNAL = {Journal of Mathematical Inequalities},
    VOLUME = {14},
      YEAR = {2020},
    NUMBER = {1},
     PAGES = {1--21},
      ISSN = {1846-579X,1848-9575},
   MRCLASS = {33B10 (26D05)},
  MRNUMBER = {4074357},
MRREVIEWER = {Yogesh\ J.\ Bagul},
       DOI = {10.7153/jmi-2020-14-01},
       URL = {https://doi.org/10.7153/jmi-2020-14-01},
}

@article {binding-et-al2006,
    AUTHOR = {Binding, Paul and Boulton, Lyonell and \v Cepi\v cka, Jan and
              Dr\'abek, Pavel and Girg, Petr},
     TITLE = {Basis properties of eigenfunctions of the {$p$}-{L}aplacian},
   JOURNAL = {Proc. Amer. Math. Soc.},
  FJOURNAL = {Proceedings of the American Mathematical Society},
    VOLUME = {134},
      YEAR = {2006},
    NUMBER = {12},
     PAGES = {3487--3494},
      ISSN = {0002-9939,1088-6826},
   MRCLASS = {34L30 (34L10 42A65 47E05)},
  MRNUMBER = {2240660},
MRREVIEWER = {Vassilis\ G.\ Papanicolaou},
       DOI = {10.1090/S0002-9939-06-08001-4},
       URL = {https://doi.org/10.1090/S0002-9939-06-08001-4},
}

@article {boulton-lord2015,
    AUTHOR = {Boulton, Lyonell and Lord, Gabriel J.},
     TITLE = {Basis properties of the {$p,q$}-sine functions},
   JOURNAL = {Proc. A},
  FJOURNAL = {Proceedings A},
    VOLUME = {471},
      YEAR = {2015},
    NUMBER = {2174},
     PAGES = {20140642, 24},
      ISSN = {1364-5021,1471-2946},
   MRCLASS = {42A65},
  MRNUMBER = {3328338},
       DOI = {10.1098/rspa.2014.0642},
       URL = {https://doi.org/10.1098/rspa.2014.0642},
}

@article {edmunds-lang2012,
    AUTHOR = {Edmunds, David E. and Lang, Jan},
     TITLE = {Coincidence and calculation of some strict {$s$}-numbers},
   JOURNAL = {Z. Anal. Anwend.},
  FJOURNAL = {Zeitschrift f\"ur Analysis und ihre Anwendungen. Journal of
              Analysis and its Applications},
    VOLUME = {31},
      YEAR = {2012},
    NUMBER = {2},
     PAGES = {161--181},
      ISSN = {0232-2064,1661-4534},
   MRCLASS = {47A05 (46E35)},
  MRNUMBER = {2914969},
MRREVIEWER = {Jos\'e\ Bonet},
       DOI = {10.4171/ZAA/1453},
       URL = {https://doi.org/10.4171/ZAA/1453},
}

@article {boulton-lang2023,
    AUTHOR = {Boulton, Lyonell and Lang, Jan},
     TITLE = {The eigenvalues and eigenfunctions of the non-linear equation
              associated to second order {S}obolev embeddings},
   JOURNAL = {Nonlinear Anal.},
  FJOURNAL = {Nonlinear Analysis. Theory, Methods \& Applications. An
              International Multidisciplinary Journal},
    VOLUME = {236},
      YEAR = {2023},
     PAGES = {Paper No. 113362, 26},
      ISSN = {0362-546X,1873-5215},
   MRCLASS = {46E35 (35P15)},
  MRNUMBER = {4631399},
       DOI = {10.1016/j.na.2023.113362},
       URL = {https://doi.org/10.1016/j.na.2023.113362},
}

@article {valtorta2012,
    AUTHOR = {Valtorta, Daniele},
     TITLE = {Sharp estimate on the first eigenvalue of the
              {$p$}-{L}aplacian},
   JOURNAL = {Nonlinear Anal.},
  FJOURNAL = {Nonlinear Analysis. Theory, Methods \& Applications. An
              International Multidisciplinary Journal},
    VOLUME = {75},
      YEAR = {2012},
    NUMBER = {13},
     PAGES = {4974--4994},
      ISSN = {0362-546X,1873-5215},
   MRCLASS = {58C40 (35J92 35P15 35R01)},
  MRNUMBER = {2927560},
       DOI = {10.1016/j.na.2012.04.012},
       URL = {https://doi.org/10.1016/j.na.2012.04.012},
}

@article {cavalletti-mondino2017,
    AUTHOR = {Cavalletti, Fabio and Mondino, Andrea},
     TITLE = {Sharp geometric and functional inequalities in metric measure
              spaces with lower {R}icci curvature bounds},
   JOURNAL = {Geom. Topol.},
  FJOURNAL = {Geometry \& Topology},
    VOLUME = {21},
      YEAR = {2017},
    NUMBER = {1},
     PAGES = {603--645},
      ISSN = {1465-3060,1364-0380},
   MRCLASS = {49Q20 (49J40 49J52 52A38 53C23)},
  MRNUMBER = {3608721},
       DOI = {10.2140/gt.2017.21.603},
       URL = {https://doi.org/10.2140/gt.2017.21.603},
}

@article {bhayo-vuorinen2012,
    AUTHOR = {Bhayo, Barkat Ali and Vuorinen, Matti},
     TITLE = {On generalized trigonometric functions with two parameters},
   JOURNAL = {J. Approx. Theory},
  FJOURNAL = {Journal of Approximation Theory},
    VOLUME = {164},
      YEAR = {2012},
    NUMBER = {10},
     PAGES = {1415--1426},
      ISSN = {0021-9045,1096-0430},
   MRCLASS = {33B10},
  MRNUMBER = {2961189},
MRREVIEWER = {\.Inci\ Ege},
       DOI = {10.1016/j.jat.2012.06.003},
       URL = {https://doi.org/10.1016/j.jat.2012.06.003},
}

@article {miyakawa-takeuchi2021,
    AUTHOR = {Miyakawa, Hiroki and Takeuchi, Shingo},
     TITLE = {Applications of a duality between generalized trigonometric
              and hyperbolic functions},
   JOURNAL = {J. Math. Anal. Appl.},
  FJOURNAL = {Journal of Mathematical Analysis and Applications},
    VOLUME = {502},
      YEAR = {2021},
    NUMBER = {1},
     PAGES = {Paper No. 125241, 17},
      ISSN = {0022-247X,1096-0813},
   MRCLASS = {33B10 (26D05 26D07 31C45 34A34)},
  MRNUMBER = {4247036},
MRREVIEWER = {Mehdi\ Hassani},
       DOI = {10.1016/j.jmaa.2021.125241},
       URL = {https://doi.org/10.1016/j.jmaa.2021.125241},
}

@article {miyakawa-takeuchi2022,
    AUTHOR = {Miyakawa, Hiroki and Takeuchi, Shingo},
     TITLE = {Applications of a duality between generalized trigonometric
              and hyperbolic functions {II}},
   JOURNAL = {J. Math. Inequal.},
  FJOURNAL = {Journal of Mathematical Inequalities},
    VOLUME = {16},
      YEAR = {2022},
    NUMBER = {4},
     PAGES = {1571--1585},
      ISSN = {1846-579X,1848-9575},
   MRCLASS = {33B10 (26D05 26D07 31C45 34A34)},
  MRNUMBER = {4532704},
       DOI = {10.7153/jmi-2022-16-102},
       URL = {https://doi.org/10.7153/jmi-2022-16-102},
}

@article {albert-borza-gordina,
    AUTHOR = {Albert, Michael and Borza, Samu\"el and Gordina, Maria},
     TITLE = {Geodesics on {G}rushin spaces},
   JOURNAL = {ESAIM Control Optim. Calc. Var.},
  FJOURNAL = {ESAIM. Control, Optimisation and Calculus of Variations},
    VOLUME = {32},
      YEAR = {2026},
     PAGES = {Paper No. 81},
      ISSN = {1292-8119,1262-3377},
   MRCLASS = {53 (28 51)},
  MRNUMBER = {5165388},
       DOI = {10.1051/cocv/2026061},
       URL = {https://doi.org/10.1051/cocv/2026061},
}

@article{borza-tashiro,
  author      = {Borza, Samuël and Tashiro, Kenshiro},
  title       = {Measure contraction property, curvature exponent and geodesic dimension of sub-{Finsler} \(\ell^p\)-{Heisenberg} groups},
  journal     = {Ann. Inst. Fourier (Grenoble)},
  year        = {2023},
  pubstate    = {forthcoming},
  eprinttype  = {arxiv},
  eprintclass = {math.MG},
  eprint      = {2305.16722}
}

@article {kotrla2018,
    AUTHOR = {Kotrla, Luk\'a\v s},
     TITLE = {Maclaurin series for {$\sin_p$} with {$p$} an integer greater
              than 2},
   JOURNAL = {Electron. J. Differential Equations},
  FJOURNAL = {Electronic Journal of Differential Equations},
      YEAR = {2018},
     PAGES = {Paper No. 135, 11},
      ISSN = {1072-6691},
   MRCLASS = {33E30 (33F05 34L10)},
  MRNUMBER = {3831881},
       URL = {https://ejde.math.txstate.edu/Volumes/2018/135/abstr.html},
}

@article {girg-kotrla2015,
    AUTHOR = {Girg, Petr and Kotrla, Luk\'a\v s},
     TITLE = {Generalized trigonometric functions in complex domain},
   JOURNAL = {Math. Bohem.},
  FJOURNAL = {Academy of Sciences of the Czech Republic. Mathematical
              Institute. Mathematica Bohemica},
    VOLUME = {140},
      YEAR = {2015},
    NUMBER = {2},
     PAGES = {223--239},
      ISSN = {0862-7959,2464-7136},
   MRCLASS = {33E20 (34M05)},
  MRNUMBER = {3368496},
MRREVIEWER = {\'Arp\'ad\ Baricz},
       DOI = {10.21136/MB.2015.144328},
}

@article {girg-kotrla2016,
    AUTHOR = {Girg, Petr and Kotrla, Luk\'a\v s},
     TITLE = {{$p$}-trigonometric and {$p$}-hyperbolic functions in complex
              domain},
   JOURNAL = {Abstr. Appl. Anal.},
  FJOURNAL = {Abstract and Applied Analysis},
      YEAR = {2016},
     PAGES = {Art. ID 3249439, 18},
      ISSN = {1085-3375,1687-0409},
   MRCLASS = {33B10 (34A05 34M05)},
  MRNUMBER = {3498048},
MRREVIEWER = {Mehdi\ Hassani},
       DOI = {10.1155/2016/3249439},
       URL = {https://doi.org/10.1155/2016/3249439},
}

@article {ding2023,
    AUTHOR = {Ding, Pisheng},
     TITLE = {Real-analyticity of generalized sine functions with two
              parameters},
   JOURNAL = {J. Anal.},
  FJOURNAL = {The Journal of Analysis},
    VOLUME = {31},
      YEAR = {2023},
    NUMBER = {2},
     PAGES = {1001--1009},
      ISSN = {0971-3611,2367-2501},
   MRCLASS = {26E05 (30B40 33E20)},
  MRNUMBER = {4581700},
MRREVIEWER = {M.\ Laczkovich},
       DOI = {10.1007/s41478-022-00493-z},
       URL = {https://doi.org/10.1007/s41478-022-00493-z},
}

@incollection {bognar2008,
    AUTHOR = {Bogn\'ar, Gabriella},
     TITLE = {Local analytic solutions to some nonhomogeneous problems with
              {$p$}-{L}aplacian},
 BOOKTITLE = {The 8th {C}olloquium on the {Q}ualitative {T}heory of
              {D}ifferential {E}quations},
    SERIES = {Proc. Colloq. Qual. Theory Differ. Equ.},
    VOLUME = {8},
     PAGES = {No. 4, 8},
 PUBLISHER = {Electron. J. Qual. Theory Differ. Equ., Szeged},
      YEAR = {2008},
   MRCLASS = {34A12 (34A25)},
  MRNUMBER = {2509163},
       DOI = {10.14232/ejqtde.2007.7.4},
}

@article {drohomyretska2011,
    AUTHOR = {Drohomyretska, Kh. T.},
     TITLE = {Taylor expansion of special {Ateb}-functions},
   JOURNAL = {Journal of National University ``Lvivska Politechnika''. Physical
              \& Mathematical Sciences},
      YEAR = {2011},
    NUMBER = {696},
     PAGES = {64--68},
       URL = {https://ena.lpnu.ua/handle/ntb/10346},
}

@article {melkonian-takeuchi2021,
    AUTHOR = {Melkonian, Houry and Takeuchi, Shingo},
     TITLE = {Remarkable properties of the {${\rm sinc}_{p,q}$} functions
              and related integrals},
   JOURNAL = {J. Math. Anal. Appl.},
  FJOURNAL = {Journal of Mathematical Analysis and Applications},
    VOLUME = {499},
      YEAR = {2021},
    NUMBER = {1},
     PAGES = {Paper No. 124981, 14},
      ISSN = {0022-247X,1096-0813},
   MRCLASS = {33E30 (26A42 33B10)},
  MRNUMBER = {4208024},
MRREVIEWER = {M.\ K.\ Bansal},
       DOI = {10.1016/j.jmaa.2021.124981},
       URL = {https://doi.org/10.1016/j.jmaa.2021.124981},
}

@article {drohomyretska-drozdz-dronyuk2026,
    AUTHOR = {Drohomyretska, Khrystyna and Dr\'o\.zd\.z, Hubert and Dronyuk,
              Ivanna},
     TITLE = {Investigating impact of parameters on hyperbolic function
              generalization},
   JOURNAL = {Symmetry},
    VOLUME = {18},
      YEAR = {2026},
    NUMBER = {6},
     PAGES = {Paper No. 905, 17},
      ISSN = {2073-8994},
       DOI = {10.3390/sym18060905},
       URL = {https://doi.org/10.3390/sym18060905},
}

@article {ding2022,
    AUTHOR = {Ding, Pisheng},
     TITLE = {Analytic continuation of generalized trigonometric functions},
   JOURNAL = {Proc. Amer. Math. Soc. Ser. B},
  FJOURNAL = {Proceedings of the American Mathematical Society. Series B},
    VOLUME = {9},
      YEAR = {2022},
     PAGES = {41--49},
      ISSN = {2330-1511},
   MRCLASS = {33E20 (30B40 30C20)},
  MRNUMBER = {4379986},
MRREVIEWER = {\.Ibrahim\ Akta\c s},
       DOI = {10.1090/bproc/119},
       URL = {https://doi.org/10.1090/bproc/119},
}

@article {ding-chebolu2023,
    AUTHOR = {Ding, Pisheng and Chebolu, Sunil K.},
     TITLE = {Generalized sine functions, complexified},
   JOURNAL = {Math. Mag.},
  FJOURNAL = {Mathematics Magazine},
    VOLUME = {96},
      YEAR = {2023},
    NUMBER = {5},
     PAGES = {498--507},
      ISSN = {0025-570X,1930-0980},
   MRCLASS = {30C99},
  MRNUMBER = {4678186},
MRREVIEWER = {Mehdi\ Hassani},
       DOI = {10.1080/0025570X.2023.2266329},
       URL = {https://doi.org/10.1080/0025570X.2023.2266329},
}

@article {chebolu-et-al-p-norm,
    AUTHOR = {Chebolu, Sunil and Hatfield, Andrew and Klette, Riley and Moore,
              Christopher and Warden, Elizabeth},
     TITLE = {Trigonometric functions in the {$p$}-norm},
   JOURNAL = {Ball State Undergraduate Mathematics Exchange},
    VOLUME = {16},
      YEAR = {2022},
    NUMBER = {1},
     PAGES = {2--22},
      ISSN = {1550-1736},
       DOI = {10.33043/Q5HyzDCBA8},
       URL = {https://doi.org/10.33043/Q5HyzDCBA8},
}

@online{van-lith2025,
  author      = {van Lith, Bart S.},
  title       = {Derivative polynomials and infinite series for squigonometric functions},
  year        = {2025},
  eprinttype  = {arxiv},
  eprintclass = {math.CA},
  eprint      = {2503.19624}
}

@incollection {bergeron-flajolet-salvy1992,
    AUTHOR = {Bergeron, Fran\c cois and Flajolet, Philippe and Salvy, Bruno},
     TITLE = {Varieties of increasing trees},
 BOOKTITLE = {C{AAP} '92 ({R}ennes, 1992)},
    SERIES = {Lecture Notes in Comput. Sci.},
    VOLUME = {581},
     PAGES = {24--48},
 PUBLISHER = {Springer, Berlin},
      YEAR = {1992},
      ISBN = {3-540-55251-0},
   MRCLASS = {68R05 (05C05 05C85 68R10)},
  MRNUMBER = {1251994},
       DOI = {10.1007/3-540-55251-0\_2},
       URL = {https://doi.org/10.1007/3-540-55251-0_2},
}

@article {flajolet-gabarro-pekari2005,
    AUTHOR = {Flajolet, Philippe and Gabarr\'o, Joaquim and Pekari, Helmut},
     TITLE = {Analytic urns},
   JOURNAL = {Ann. Probab.},
  FJOURNAL = {The Annals of Probability},
    VOLUME = {33},
      YEAR = {2005},
    NUMBER = {3},
     PAGES = {1200--1233},
      ISSN = {0091-1798,2168-894X},
   MRCLASS = {60C05 (05A05 60F10 60K99)},
  MRNUMBER = {2135318},
MRREVIEWER = {Hsien-Kuei\ Hwang},
       DOI = {10.1214/009117905000000026},
       URL = {https://doi.org/10.1214/009117905000000026},
}

@article {calin-chang2005,
    AUTHOR = {Calin, Ovidiu and Chang, Der-Chen},
     TITLE = {The geometry on a step 3 {G}rushin model},
   JOURNAL = {Appl. Anal.},
  FJOURNAL = {Applicable Analysis. An International Journal},
    VOLUME = {84},
      YEAR = {2005},
    NUMBER = {2},
     PAGES = {111--129},
      ISSN = {0003-6811,1563-504X},
   MRCLASS = {35H20 (53C17)},
  MRNUMBER = {2114558},
MRREVIEWER = {Fabio\ Nicola},
       DOI = {10.1080/000556810410001724382},
       URL = {https://doi.org/10.1080/000556810410001724382},
}

@article {chang-li2012,
    AUTHOR = {Chang, Der-Chen and Li, Yutian},
     TITLE = {Sub{R}iemannian geodesics in the {G}rushin plane},
   JOURNAL = {J. Geom. Anal.},
  FJOURNAL = {Journal of Geometric Analysis},
    VOLUME = {22},
      YEAR = {2012},
    NUMBER = {3},
     PAGES = {800--826},
      ISSN = {1050-6926,1559-002X},
   MRCLASS = {53C17},
  MRNUMBER = {2927679},
MRREVIEWER = {Thomas\ Bieske},
       DOI = {10.1007/s12220-011-9215-y},
       URL = {https://doi.org/10.1007/s12220-011-9215-y},
}

@article {chang-li2014,
    AUTHOR = {Chang, Der-Chen and Li, Yutian},
     TITLE = {Heat kernels for a family of {G}rushin operators},
   JOURNAL = {Methods Appl. Anal.},
  FJOURNAL = {Methods and Applications of Analysis},
    VOLUME = {21},
      YEAR = {2014},
    NUMBER = {3},
     PAGES = {291--311},
      ISSN = {1073-2772,1945-0001},
   MRCLASS = {53C17 (35H10 35H20 35K08 58J35)},
  MRNUMBER = {3286437},
MRREVIEWER = {Francesco\ Rossi},
       DOI = {10.4310/MAA.2014.v21.n3.a2},
       URL = {https://doi.org/10.4310/MAA.2014.v21.n3.a2},
}

@article {sachkov-sachkova2025,
    AUTHOR = {Sachkov, Yu. L. and Sachkova, E. F.},
     TITLE = {Optimal trajectories in the {G}rushin {$\alpha$}-plane},
      NOTE = {Translation of Differ. Uravn. {\bf 61} (2025), no. 1,
              139--144},
   JOURNAL = {Differ. Equ.},
  FJOURNAL = {Differential Equations},
    VOLUME = {61},
      YEAR = {2025},
    NUMBER = {1},
     PAGES = {133--138},
      ISSN = {0012-2661,1608-3083},
   MRCLASS = {49K15 (53C17 53C22)},
  MRNUMBER = {4931960},
MRREVIEWER = {Mar\'ia\ Barbero-Li\~n\'an},
       DOI = {10.1134/s0012266125010112},
       URL = {https://doi.org/10.1134/s0012266125010112},
}

@article {berestovskii1994,
    AUTHOR = {Berestovski\u i, V. N.},
     TITLE = {Geodesics of nonholonomic left-invariant inner metrics on the
              {H}eisenberg group and isoperimetrics of the {M}inkowski
              plane},
   JOURNAL = {Sibirsk. Mat. Zh.},
  FJOURNAL = {Rossi\u iskaya Akademiya Nauk. Sibirskoe Otdelenie. Institut
              Matematiki im. S. L. Soboleva. Sibirski\u i\ Matematicheski\u
              i\ Zhurnal},
    VOLUME = {35},
      YEAR = {1994},
    NUMBER = {1},
     PAGES = {3--11, i},
      ISSN = {0037-4474},
   MRCLASS = {53C22 (22E25 53C60 53C70)},
  MRNUMBER = {1290095},
MRREVIEWER = {Michael\ Podoksyonov},
       DOI = {10.1007/BF02104943},
       URL = {https://doi.org/10.1007/BF02104943},
}

@article {ardentov-lokutsievskiy-sachkov2021,
    AUTHOR = {Ardentov, A. A. and Lokutsievskiy, L. V. and Sachkov, Yu. L.},
     TITLE = {Extremals for a series of sub-{F}insler problems with
              2-dimensional control via convex trigonometry},
   JOURNAL = {ESAIM Control Optim. Calc. Var.},
  FJOURNAL = {ESAIM. Control, Optimisation and Calculus of Variations},
    VOLUME = {27},
      YEAR = {2021},
     PAGES = {Paper No. 32, 52},
      ISSN = {1292-8119,1262-3377},
   MRCLASS = {49K15 (53B40 53C17)},
  MRNUMBER = {4251315},
MRREVIEWER = {Ivan\ Beschastnyi},
       DOI = {10.1051/cocv/2021024},
       URL = {https://doi.org/10.1051/cocv/2021024},
}

@article {berestovskii-zubareva-engel,
    AUTHOR = {Berestovski\u i, V. N. and Zubareva, I. A.},
     TITLE = {Extremals of a left-invariant sub-{F}insler metric on the
              {E}ngel group},
   JOURNAL = {Sibirsk. Mat. Zh.},
  FJOURNAL = {Rossi\u iskaya Akademiya Nauk. Sibirskoe Otdelenie. Institut
              Matematiki im. S. L. Soboleva. Sibirski\u i\ Matematicheski\u
              i\ Zhurnal},
    VOLUME = {61},
      YEAR = {2020},
    NUMBER = {4},
     PAGES = {735--751},
      ISSN = {0037-4474},
   MRCLASS = {49N90 (49K15 53C17 53C60)},
  MRNUMBER = {4195240},
MRREVIEWER = {Alexey\ V.\ Podobryaev},
       DOI = {10.33048/smzh.2020.61.402},
       URL = {https://doi.org/10.33048/smzh.2020.61.402},
}

@online{berestovskii-zubareva-cartan,
  author      = {Berestovskii, V. N. and Zubareva, I. A.},
  title       = {Extremals of a left-invariant sub-{Finsler} quasimetric on the {Cartan} group},
  year        = {2020},
  eprinttype  = {arxiv},
  eprintclass = {math.DG},
  eprint      = {2006.05317}
}

@article {magnabosco-rossi2026,
    AUTHOR = {Magnabosco, Mattia and Rossi, Tommaso},
     TITLE = {Failure of the curvature-dimension condition in sub-{F}insler
              manifolds},
   JOURNAL = {J. Geom. Anal.},
  FJOURNAL = {Journal of Geometric Analysis},
    VOLUME = {36},
      YEAR = {2026},
    NUMBER = {8},
     PAGES = {Paper No. 276, 65},
      ISSN = {1050-6926,1559-002X},
   MRCLASS = {53C23 (49J52 49N60 53C17 53C60 58E10)},
  MRNUMBER = {5103508},
       DOI = {10.1007/s12220-026-02511-z},
       URL = {https://doi.org/10.1007/s12220-026-02511-z},
}

@article {myrikova2023,
    AUTHOR = {Myrikova, V. A.},
     TITLE = {An isoperimetric problem on the {L}obachevsky plane with a
              left-invariant {F}insler structure},
   JOURNAL = {Tr. Mat. Inst. Steklova},
  FJOURNAL = {Trudy Matematicheskogo Instituta Imeni V. A. Steklova},
    VOLUME = {321},
      YEAR = {2023},
     PAGES = {223--236},
      ISSN = {0371-9685,3034-1809},
   MRCLASS = {53C60},
  MRNUMBER = {4643643},
MRREVIEWER = {Gheorghe\ Munteanu},
       DOI = {10.4213/tm4325},
       URL = {https://doi.org/10.4213/tm4325},
}

@article {ladeishchikov-lokutsievskiy-prilepin2025,
    AUTHOR = {Ladeishchikov, E. A. and Lokutsievskiy, L. V. and Prilepin, N.
              V.},
     TITLE = {Explicit formulae for extremals in sub-{L}orentzian and
              {F}insler problems on 2{D} and 3{D} {L}ie groups},
   JOURNAL = {Mat. Sb.},
  FJOURNAL = {Matematicheski\u i\ Sbornik},
    VOLUME = {216},
      YEAR = {2025},
    NUMBER = {12},
     PAGES = {79--124},
      ISSN = {0368-8666,2305-2783},
   MRCLASS = {53B40 (22E30 33E99 49K15 53B30 53C17)},
  MRNUMBER = {5031465},
MRREVIEWER = {Vladimir\ Balan},
       DOI = {10.4213/sm10355},
       URL = {https://doi.org/10.4213/sm10355},
}

@article {petukhov-sachkov2026,
    AUTHOR = {Petukhov, V. S. and Sachkov, Yu. L.},
     TITLE = {Almost {L}orentzian problems in the {G}rushin
              {$\alpha$}-plane},
   JOURNAL = {Tr. Mat. Inst. Steklova},
  FJOURNAL = {Trudy Matematicheskogo Instituta Imeni V. A. Steklova},
    VOLUME = {332},
      YEAR = {2026},
     PAGES = {150--161},
      ISSN = {0371-9685,3034-1809},
   MRCLASS = {49J15 (49K15 53C17 53C50)},
  MRNUMBER = {5106201},
       DOI = {10.4213/tm4520},
       URL = {https://doi.org/10.4213/tm4520},
}

@incollection {borza-normal-forms,
    AUTHOR = {Borza, Samu\"el},
     TITLE = {Normal forms for the sub-{R}iemannian exponential map of
              {$\mathbb{G}_\alpha$}, {$\rm SU(2)$}, and {$\rm SL(2)$}},
 BOOKTITLE = {New trends in sub-{R}iemannian geometry},
    SERIES = {Contemp. Math.},
    VOLUME = {809},
     PAGES = {23--48},
 PUBLISHER = {Amer. Math. Soc., [Providence], RI},
      YEAR = {2025},
      ISBN = {978-1-4704-7301-3},
   MRCLASS = {53C17 (22E30 58C25)},
  MRNUMBER = {4846932},
MRREVIEWER = {E.\ Pozzoli},
       DOI = {10.1090/conm/809/16199},
       URL = {https://doi.org/10.1090/conm/809/16199},
}

@online{albert-borza2026,
  author      = {Albert, Michael and Borza, Samuël},
  title       = {The measure contraction property on {Grushin} spaces},
  year        = {2026},
  eprinttype  = {arxiv},
  eprintclass = {math.DG},
  eprint      = {2609.10208}
}

@online{bmrt-measure-contraction,
  author      = {Borza, Samuël and Magnabosco, Mattia and Rossi, Tommaso and Tashiro, Kenshiro},
  title       = {Measure contraction property and curvature-dimension condition on sub-{Finsler} {Heisenberg} groups},
  year        = {2024},
  eprinttype  = {arxiv},
  eprintclass = {math.MG},
  eprint      = {2402.14779}
}

@article {bmrt-curvature-exponent,
    AUTHOR = {Borza, Samu\"el and Magnabosco, Mattia and Rossi, Tommaso and
              Tashiro, Kenshiro},
     TITLE = {Curvature exponent of sub-{F}insler {H}eisenberg groups},
   JOURNAL = {SIAM J. Math. Anal.},
  FJOURNAL = {SIAM Journal on Mathematical Analysis},
    VOLUME = {57},
      YEAR = {2025},
    NUMBER = {4},
     PAGES = {3561--3586},
      ISSN = {0036-1410,1095-7154},
   MRCLASS = {53C17 (49Q22 53C23 53C60)},
  MRNUMBER = {4927105},
MRREVIEWER = {Layth\ M.\ Alabdulsada},
       DOI = {10.1137/24M1690692},
       URL = {https://doi.org/10.1137/24M1690692},
}

@online{RobinsonLemniscatic2019,
  author      = {P. L. Robinson},
  title       = {{The Lemniscatic Functions}},
  year        = {2019},
  eprinttype  = {arxiv},
  eprintclass = {math.CV},
  eprint      = {1902.08614}
}

@article {Dixon1890,
    AUTHOR = {Dixon, A. C.},
     TITLE = {On the doubly periodic functions arising out of the curve
              {$x^3+y^3-3\alpha xy=1$}},
   JOURNAL = {Quart. J. Pure Appl. Math.},
  FJOURNAL = {The Quarterly Journal of Pure and Applied Mathematics},
    VOLUME = {24},
      YEAR = {1890},
     PAGES = {167--233},
       URL = {https://gdz.sub.uni-goettingen.de/id/PPN600494829_0024?tify=%7B%22pages%22%3A%5B179%5D%7D},
}

@article {ConradFlajolet2006,
    AUTHOR = {van Fossen Conrad, Eric and Flajolet, Philippe},
     TITLE = {The {F}ermat cubic, elliptic functions, continued fractions,
              and a combinatorial excursion},
   JOURNAL = {S\'em. Lothar. Combin.},
  FJOURNAL = {S\'eminaire Lotharingien de Combinatoire},
    VOLUME = {54},
      YEAR = {2006},
     PAGES = {Art. B54g, 44},
      ISSN = {1286-4889},
   MRCLASS = {33E05 (05A15 30B70 60J80)},
  MRNUMBER = {2223029},
MRREVIEWER = {Kent\ E.\ Morrison},
       URL = {https://www.mat.univie.ac.at/~slc/wpapers/s54conflaj.html},
}

@online{RobinsonDixonian2019,
  author      = {P. L. Robinson},
  title       = {{The Dixonian elliptic functions}},
  year        = {2019},
  eprinttype  = {arxiv},
  eprintclass = {math.CV},
  eprint      = {1901.04296}
}

@article {RobinsonWeierstrass2024,
    AUTHOR = {Robinson, P. L.},
     TITLE = {Generalized sines: {W}eierstrassian forms},
   JOURNAL = {J. Math. Anal. Appl.},
  FJOURNAL = {Journal of Mathematical Analysis and Applications},
    VOLUME = {531},
      YEAR = {2024},
    NUMBER = {1, part 1},
     PAGES = {Paper No. 127779, 20},
      ISSN = {0022-247X,1096-0813},
   MRCLASS = {33B10 (30D30)},
  MRNUMBER = {4645637},
MRREVIEWER = {Shingo\ Takeuchi},
       DOI = {10.1016/j.jmaa.2023.127779},
       URL = {https://doi.org/10.1016/j.jmaa.2023.127779},
}

@book {PoodiackWood2022,
    AUTHOR = {Poodiack, Robert D. and Wood, William E.},
     TITLE = {Squigonometry: the study of imperfect circles},
    SERIES = {Springer Undergraduate Mathematics Series},
 PUBLISHER = {Springer, Cham},
      YEAR = {2022},
     PAGES = {xix+289},
      ISBN = {978-3-031-13782-2},
       DOI = {10.1007/978-3-031-13783-9},
       URL = {https://doi.org/10.1007/978-3-031-13783-9},
}

@online{RobinsonHigher2019,
  author      = {Robinson, P. L.},
  title       = {Higher Trigonometry: A Class of Nonlinear Systems},
  year        = {2019},
  eprinttype  = {arxiv},
  eprintclass = {math.CA},
  eprint      = {1907.05240}
}
